\documentclass[11pt,leqno,twoside]{amsart}
\usepackage[T1]{fontenc}
\usepackage[utf8]{inputenc}
\usepackage{amssymb,amsmath,amsthm,mathtools,mathrsfs}
\usepackage{a4,indentfirst,latexsym}
\usepackage{lmodern,microtype}
\usepackage{cite,enumitem}
\usepackage{graphicx,booktabs,placeins,float}
\usepackage{xcolor}
\usepackage{verbatim}
\newif\ifmarkrevisions
\markrevisionstrue
\definecolor{revisionblue}{RGB}{0,58,162}

\usepackage[colorlinks=true,urlcolor=blue,
citecolor=red,linkcolor=blue,linktocpage,pdfpagelabels,
bookmarksnumbered,bookmarksopen]{hyperref}
\usepackage[english]{babel}
\usepackage[left=2.61cm,right=2.61cm,top=2.72cm,bottom=2.72cm]{geometry}

\allowdisplaybreaks[2]
\numberwithin{equation}{section}
\newtheorem{theorem}{Theorem}[section]
\newtheorem{proposition}[theorem]{Proposition}
\newtheorem{lemma}[theorem]{Lemma}
\newtheorem{corollary}[theorem]{Corollary}
\theoremstyle{definition}

\newtheorem{remark}[theorem]{Remark}
\newtheorem{example}[theorem]{Example}

\DeclareMathOperator{\TV}{TV}
\DeclareMathOperator{\dist}{dist}

\setlist[enumerate]{leftmargin=*,itemsep=2pt,topsep=4pt}

\title{Inverse electromagnetic scattering in chiral media:\\ shape reconstruction, junction localization\\ and impedance identification}

\author[I. Arkoudis]{Ioannis Arkoudis}
\author[S. Zoi]{Stefania Zoi}

\address[I. Arkoudis]{\newline\indent
	{Institute of Mathematics,
		\newline\indent
		Polish Academy of Sciences,
		\newline\indent
		ul. \'Sniadeckich 8, 00-656 Warsaw, Poland
	}
}
\email{\href{mailto:jarkoudis@impan.pl}{jarkoudis@impan.pl}}

\address[S. Zoi]{\newline\indent
    {Mathematics Sector,
        \newline\indent
        Hellenic Naval Academy,
        \newline\indent
        Hadjikyriakou Avenue, 18539 Piraeus, Greece
    }
}
\email{\href{mailto:stefzoi@math.uoa.gr}{stefzoi@math.uoa.gr}}

\subjclass[2020]{Primary: 35R30; Secondary: 78A46, 65N80, 65N21, 49J45}
\keywords{inverse chiral scattering, mixed boundary conditions, variable impedance, bounded variation, cracks, method of fundamental solutions.}

\hypersetup{hidelinks}
\begin{document}
\begin{abstract}
We investigate the recovery of a partially coated Lipschitz
obstacle in a two-dimensional absorbing chiral medium from
near- or far-field data at a single frequency. For a known Lipschitz
obstacle, measurements of both scattered components on an enclosing
circle for one incident plane wave determine the conducting and
impedance parts, even when the impedance is unknown. With all incident
directions in both polarizations, the data determine the obstacle
and its partition uniquely, and the surface impedance almost everywhere.
Minimizing the continuous boundary residual gives energy-norm convergence
of the method of fundamental solutions for mixed obstacles and smooth open cracks.
We establish $\Gamma$-convergence of discretized total variation
regularized inverse functionals for impedances of bounded
variation and for obstacle reconstruction, as well as convergence results for compact families of open arcs. With full data, vanishing noise and an appropriate choice of regularization and discretization parameters, approximate global minimizers recover the impedance and the boundary
of the obstacle. Numerical experiments with noisy near-field
data illustrate junction localization, impedance recovery and the
reconstruction of obstacles and open arcs.
\end{abstract}
\maketitle

\section{Introduction}

We investigate inverse electromagnetic scattering by a partially
coated Lipschitz obstacle in a two-dimensional absorbing chiral
medium within a unified framework for near- and far-field
observations at a single frequency. The unknowns are the obstacle, the
junctions between its perfectly conducting and coated arcs, and the
surface impedance, which is of bounded variation \cite{AFP}
and may have jumps. We work throughout with weak solutions in the energy space, using the trace theory for Lipschitz domains \cite{RefMcLean2000}. This variational setting gives stability estimates that are uniform in the
impedance, and it allows us to prove that the reconstructions computed
with the method of fundamental solutions converge. The discretized
inverse functionals $\Gamma$-converge to the continuous one, with total
variation regularization for the impedance, for obstacles with corners
and for open cracks with one conducting and one coated face. We also
show that a single incident wave determines the junctions on a known
obstacle.

Following Lakhtakia et al.\ \cite{Ref6.1,Ref6.2}, we decompose the field in a homogeneous isotropic chiral medium into left and right Beltrami
fields with distinct wave numbers. Their Helmholtz equations are
coupled through the boundary conditions. Bohren \cite{Bohren1974}
used this decomposition for an optically active sphere. 

The method of fundamental solutions (MFS) goes back to Kupradze and
Aleksidze \cite{KupradzeAleksidze1964}. Buchukuri, Chkadua and
Natroshvili \cite{Ref3} proved completeness of boundary systems for
mixed and crack problems in elasticity; Alves and Antunes
\cite{RefAlvesAntunes} treated exterior Helmholtz problems.
Karageorghis and Lesnic \cite{RadialKarageorghisLesnic} reconstructed
acoustic obstacles by the MFS, and Karageorghis, Lesnic and Marin
\cite{KarageorghisLesnicMarin2018} studied shape and impedance
recovery in interior acoustics. In these reconstructions the boundary
is star-shaped, the sources lie on a fixed curve or on a contracted
copy of the unknown boundary \cite{KarageorghisLesnicMarin2013}, and
the radii and the source coefficients are computed together by
regularized nonlinear least squares. Earlier chiral MFS studies treated
mixed boundary conditions \cite{RefMixedMFS} and reconstructed
perfectly conducting obstacles \cite{Ref2,ArkoudisPEC2D}. The two-dimensional electromagnetic inverse scattering problem in chiral media was studied by Gerlach \cite{Ref3.4}. Partially
coated obstacles and cracks with one coated face were studied by
sampling methods in \cite{CCM2001,CakoniColton2003}. Direct and inverse electromagnetic scattering by mixed impedance screens in chiral media were studied in \cite{RefChiralScreenDirect,RefChiralScreenInverse}.

For the direct problem, the chiral MFS constructions in
\cite{Ref1.2,Ref2} approximate the field through its boundary data.
Here the starting point is the variational formulation. We write the
impedance condition so that the coefficient multiplies only Dirichlet
traces of the field. The resulting sesquilinear form is coercive after
a rotation, uniformly in the impedance, and a unique weak solution
exists for every admissible bounded measurable coating. We approximate outgoing weak solutions by source fields in the $H^1$ norm on the truncated exterior domain and minimize the boundary residual in the dual norm of the variational problem. This gives quasi-optimal convergence in the energy norm, and the residual bounds the error of the field. In addition to sources on a curve, we cluster sources at corners, junctions and crack tips, as in the lightning solvers of Gopal and Trefethen \cite{GopalTrefethen2019}, and select further sources from the boundary residual using a greedy projection rule,
cf.\ \cite{BCDDGreedy,Furukawa2025,OhZhuFu2019}. For the crack we complete the arc to a closed curve and use one source expansion on each side. At the tips we add local Green identities, averaged over the radius. They are bounded functionals of the residual, so the convergence is preserved.

On a known obstacle, one incident plane wave determines the partition
independently of the admissible impedance. Data for all incident
directions in both polarizations determine the obstacle, its partition
and the impedance almost everywhere. For obstacle uniqueness, we use the classical singular-source argument \cite{KirschKress1993,CakoniColton}. For related work on the numerical identification of piecewise constant Robin coefficients, see \cite{JinZou}. The reconstruction is posed as a variational problem for the unknown obstacle and coating alone. The source coefficients are not unknowns. For each trial configuration they are determined by minimizing the boundary residual, while the inverse functional is minimized with respect to the geometric and impedance parameters. For fixed geometry and partition the MFS approximation is uniform over admissible impedances with a common bound on their total variation. Consequently, discretizing both the field and the impedance
yields $\Gamma$-convergence to the continuous inverse functional
with a total variation penalty \cite{AcarVogel1994}, and every accumulation point of discrete minimizers is a minimizer of the continuous problem. We obtain analogous results for compact parametric families of obstacles, partitions and open arcs, and for radial boundaries with prescribed coating in a class that admits corners. In the radial case the sources may lie on a contracted copy of the trial boundary, as in \cite{KarageorghisLesnicMarin2013}. With full data and vanishing noise, approximate global minimizers converge to the impedance and to the obstacle. We also establish Fr\'echet differentiability of the data with respect to the impedance and give the adjoint representation of
the gradient.

In the direct tests, clustering poles near corners and junctions
improves the agreement with independent boundary element solutions for
the mixed obstacle by an order of magnitude, and sources selected from
the residual improve on fixed layouts with the same number of sources.
For the crack, averaged Green identities at the tips improve the near
fields at fixed pole locations, again by at least an order of
magnitude. In the inverse tests with prescribed geometry and impedance,
each single-incidence fit identified all six junctions. Separate fits
of the MFS fields to noisy data recovered a discontinuous impedance,
the shape, position and rotation of an obstacle with corners, a radial
boundary and the bend of an open crack.

\section{Weak formulations and well-posedness}
\label{sec:formulation}

\subsection{The chiral system and the boundary partition}

Let $D\subset\mathbb R^2$ be a bounded connected Lipschitz domain with
connected exterior. Write $U^i=(u_L^i,u_R^i)^T$ and
$U^s=(u_L^s,u_R^s)^T$ for the incident and scattered fields. The total field
is $U^{\rm tot}=U^i+U^s$. In the two-dimensional Beltrami reduction
\cite{Ref6.1,Ref6.2,Ref3.4} the components satisfy
\begin{equation}
 (\Delta+\gamma_A^2)u_A=0,\qquad A\in\{L,R\},
 \label{common field equation PIM}
\end{equation}
with the wave numbers $\gamma_L=\frac{k}{1-k\beta}$, $
 \gamma_R=\frac{k}{1+k\beta}$, $k=\omega\sqrt{\varepsilon\mu}$,
where $\varepsilon$ and $\mu$ are the permittivity and permeability of
the medium and $\beta$ is its chirality parameter.
Here $\omega>0$, $k\ne0$ and $1\pm k\beta\ne0$. We fix the determination
of the square root and assume throughout that
\begin{equation}
 \Re\gamma_A>0,\qquad b_A:=\Im\gamma_A>0,\qquad A=L,R.
 \label{complex wave numbers}
\end{equation}

For $\mathfrak p\in\mathfrak P=\{P,I,M\}$, let
$\Gamma_P^{(\mathfrak p)},\Gamma_I^{(\mathfrak p)}\subset\partial D$ be
disjoint relatively open sets whose closures cover $\partial D$, with
$\Gamma_I^{(P)}=\varnothing$, $\Gamma_P^{(I)}=\varnothing$ and both
nonempty for $\mathfrak p=M$. In the pure configurations, we take $\Gamma_P^{(P)}=\partial D$ and $\Gamma_I^{(I)}=\partial D$. For the mixed problem we assume
\begin{equation}
 \mathcal J_M:=\overline{\Gamma_P^{(M)}}\cap\overline{\Gamma_I^{(M)}}
 =\partial D\setminus(\Gamma_P^{(M)}\cup\Gamma_I^{(M)}),
 \qquad \mathcal H^1(\mathcal J_M)=0,
 \label{mixed junction measure}
\end{equation}
where $\mathcal H^1$ is arclength measure.

On every nonempty impedance part we impose the standing assumption
\begin{equation}
 z_s\in L^\infty(\Gamma_I^{(\mathfrak p)};\mathbb R),\qquad
 0<z_*\le z_s\le z^*<\infty\quad\text{a.e.},\qquad \lambda=i z_s.
 \label{BV admissible bounded coefficient}
\end{equation}
The constants $z_*,z^*$ are fixed. Terms on an empty boundary part are
omitted.

Let $\hat n$ point out of $D$, put $\partial_n=\hat n\cdot\nabla$, and set
\begin{equation}
 S=\operatorname{diag}(\gamma_L^{-1},\gamma_R^{-1}),\quad
 G=\operatorname{diag}(\gamma_L^2,\gamma_R^2),\quad
 N=\operatorname{diag}(\partial_n,\partial_n).
\end{equation}
For a field $U=(u_L,u_R)^T$ we use
\begin{equation}
 u_\Sigma=u_L+u_R,\quad u_\Delta=u_L-u_R,\qquad
 q_\Sigma=\gamma_L^{-1}\partial_nu_L+\gamma_R^{-1}\partial_nu_R,
 \quad q_\Delta=\gamma_L^{-1}\partial_nu_L-\gamma_R^{-1}\partial_nu_R.
 \label{sum difference variables}
\end{equation}
Up to constant factors, $u_\Sigma$ and $q_\Delta$ are the tangential
components of the electric field on $\partial D$, and $u_\Delta$ and
$q_\Sigma$ those of the magnetic field, see \cite{Ref1.2,Ref2}.
For $U^i$, $U^s$, $U^{\rm tot}$ and for test fields $\Phi$ we write
accordingly $u_\Sigma^i$, $u_\Sigma^s$, $u_\Sigma^{\rm tot}$,
$\phi_\Sigma$, and similarly for the other three quantities.

\emph{Exterior problem.} Fix $\mathfrak p\in\mathfrak P$ and an incident
field $U^i$ whose components satisfy \eqref{common field equation PIM}
in a neighbourhood of $\overline D$. Find $U^s$, with $H^1$ regularity
up to $\partial D$ on every bounded exterior truncation, such that
\begin{subequations}\label{eq:chiral-obstacle-exterior}
\begin{alignat}{3}
(\Delta+\gamma_A^2)u_A^s &= 0
  &&&\quad& \text{in }\mathbb R^2\setminus\overline D,\quad A=L,R,
  \label{eq:chiral-obstacle-exterior-pde}\\
u_\Sigma^{\rm tot} &= 0,
  &\quad q_\Delta^{\rm tot} &= 0
  &\quad& \text{on }\Gamma_P^{(\mathfrak p)},
  \label{eq:chiral-obstacle-pec}\\
q_\Delta^{\rm tot}+i z_s u_\Delta^{\rm tot} &= 0,
  &\quad q_\Sigma^{\rm tot}+i z_s^{-1}u_\Sigma^{\rm tot} &= 0
  &\quad& \text{on }\Gamma_I^{(\mathfrak p)},
  \label{eq:chiral-obstacle-is}\\
\sqrt r\,(\partial_r u_A^s-i\gamma_Au_A^s) &\longrightarrow 0
  &&&\quad& \text{as }r=|x|\to\infty,\quad A=L,R,
  \label{radiation condition}
\end{alignat}
\end{subequations}
uniformly in $x/|x|\in S^1$. For energy solutions
\eqref{eq:chiral-obstacle-pec}--\eqref{eq:chiral-obstacle-is} are
understood in the weak form \eqref{normalized obstacle conditions} with
the data \eqref{BV incident data}. Since $\Im\gamma_A>0$, an outgoing
field and its gradient decay exponentially \cite[\S10.17]{RefDLMF}.
Plane waves and point sources 
located outside $\overline D$ are
admissible incident fields. 
In vector form the impedance conditions read
\begin{equation}
 SNU^{\rm tot}+SBU^{\rm tot}=0
 \qquad\text{on }\Gamma_I^{(\mathfrak p)},
 \label{I SB positive matrix}
\end{equation}
where the matrix-valued functions $B$ and $\Lambda_s$ on
$\Gamma_I^{(\mathfrak p)}$ are defined pointwise a.e. by
\begin{equation}
 B:=iS^{-1}\Lambda_s,\qquad
 \Lambda_s:=\frac12\begin{pmatrix}
 z_s+z_s^{-1}&z_s^{-1}-z_s\\
 z_s^{-1}-z_s&z_s+z_s^{-1}
 \end{pmatrix}.
 \label{impedance matrix definition}
\end{equation}
The matrix $\Lambda_s$ is real symmetric with eigenvalues $z_s^{-1}$ and
$z_s$, hence positive definite almost everywhere, and
\begin{equation}
 (\Lambda_sU)\cdot\overline\Phi
 =\frac12\big(z_su_\Delta\overline{\phi_\Delta}
             +z_s^{-1}u_\Sigma\overline{\phi_\Sigma}\big).
 \label{BV impedance expanded form}
\end{equation}

\subsection{Traces, data and the weak obstacle problem}

Choose $R$ so that $\overline D\subset B_R$ and set
$D_R=B_R\setminus\overline D$. Let $\hat n_R$ point out of $B_R$ and
$N_R=\operatorname{diag}(\partial_{n_R},\partial_{n_R})$. For
$g\in H^{1/2}(\partial B_R)$ put $T_{\gamma_A}g=\partial_{n_R}v$, where
$v$ is the outgoing solution of $(\Delta+\gamma_A^2)v=0$ outside
$\overline{B_R}$ with $v=g$ on $\partial B_R$. The map
$T_{\gamma_A}:H^{1/2}(\partial B_R)\to H^{-1/2}(\partial B_R)$ is bounded: since $\Im\gamma_A>0$, this follows by lifting the Dirichlet
datum, rotating the exterior Helmholtz form by $i/\gamma_A$, and
applying the weak normal trace estimate of
Lemma~\ref{lem:normaltrace} below, cf.\ \cite[Chapter~5]{CakoniColton}
for real wave numbers. 

\emph{Truncated problem.} Set
$\mathcal T=\operatorname{diag}(T_{\gamma_L},T_{\gamma_R})$. The restriction of $U^s$ to $D_R$ belongs to
$[H^1(D_R)]^2$ and satisfies
\eqref{eq:chiral-obstacle-exterior-pde}--\eqref{eq:chiral-obstacle-is}
in $D_R$ together with
\begin{equation}
 N_RU^s=\mathcal T(U^s|_{\partial B_R})\qquad\text{on }\partial B_R .
 \label{eq:chiral-obstacle-truncated}
\end{equation}
Conversely, the outgoing extension of a solution from its trace on
$\partial B_R$ solves \eqref{eq:chiral-obstacle-exterior}, since
\eqref{eq:chiral-obstacle-truncated} matches the normal derivatives
across $\partial B_R$.

For a relatively open $\Upsilon\subset\partial D$, we use the restriction
space $H^{1/2}(\Upsilon)$ with its quotient norm and the supported space
$\widetilde H^{1/2}(\Upsilon)$, defined by closure of compactly supported
smooth traces in $H^{1/2}(\partial D)$. We set
\begin{equation}
 H^{-1/2}(\Upsilon)=(\widetilde H^{1/2}(\Upsilon))',\qquad
 \widetilde H^{-1/2}(\Upsilon)=(H^{1/2}(\Upsilon))'.
 \label{common open boundary spaces PIM}
\end{equation}
All duality pairings are bilinear. Complex conjugation of a test function
is written explicitly in sesquilinear expressions. On a Lipschitz boundary,
these spaces are understood in boundary charts, see \cite{RefMcLean2000}.

For general mixed partitions it is convenient to retain the global trace
constraint. Define
\begin{equation}
 \mathbb T_{\mathfrak p}
 =\{\eta\in H^{1/2}(\partial D):
               \eta|_{\Gamma_P^{(\mathfrak p)}}=0\},\qquad
 \widehat{\mathbb Y}_{\mathfrak p}
 =H^{1/2}(\Gamma_P^{(\mathfrak p)})
   \times H^{-1/2}(\partial D)\times\mathbb T_{\mathfrak p}'.
 \label{MFS compatible PIM exact data}
\end{equation}
We use the inherited norm on $\mathbb T_{\mathfrak p}$ and Hilbert product
norms. Empty factors are omitted. In particular
$\mathbb T_P=\{0\}$ and $\mathbb T_I=H^{1/2}(\partial D)$.
For a partition into finitely many regular arcs, restriction and zero
extension identify $\mathbb T_{\mathfrak p}$ with
$\widetilde H^{1/2}(\Gamma_I^{(\mathfrak p)})$. In this case, the last factor in \eqref{MFS compatible PIM exact data} is $H^{-1/2}(\Gamma_I^{(\mathfrak p)})$.

\begin{lemma}
\label{lem:normaltrace}
If $u\in H^1(D_R)$ solves $(\Delta+\gamma_A^2)u=0$, then
$\|\partial_n u\|_{H^{-1/2}(\partial D)}
\le C_R(1+|\gamma_A|^2)\|u\|_{H^1(D_R)}$, where $n$ points out of $D$.
The analogous bounds hold on $\partial B_R$ and for interior solutions
in $D$, with the corresponding normal orientations. 
\end{lemma}
\begin{proof}
On a bounded Lipschitz domain $\Omega$, the first Green identity and
a bounded trace lifting give
$\|\partial_\nu u\|_{H^{-1/2}(\partial\Omega)}
\le C_\Omega(\|u\|_{H^1(\Omega)}+\|\Delta u\|_{L^2(\Omega)})$
\cite[Lemma~4.3]{RefMcLean2000}. Use $\Delta u=-\gamma_A^2u$. For $\Omega=D_R$, restrict the normal
trace to $\partial D$ or $\partial B_R$. For the interior estimate,
take $\Omega=D$.
\end{proof}
For compatible boundary data
$\widehat F^{(\mathfrak p)}=(d,\rho,\sigma)
\in\widehat{\mathbb Y}_{\mathfrak p}$, the weak form of
\eqref{eq:chiral-obstacle-pec}--\eqref{eq:chiral-obstacle-is}
for the scattered field is
\begin{equation}
\begin{aligned}
  &u_\Sigma^s|_{\Gamma_P^{(\mathfrak p)}}=d,\\
 &\langle q_\Delta^s,\psi\rangle_{\partial D}
   +i\int_{\Gamma_I^{(\mathfrak p)}}z_su_\Delta^s\psi\,ds
       =\langle\rho,\psi\rangle_{\partial D},
       &&\psi\in H^{1/2}(\partial D),\\
 &\langle q_\Sigma^s,\eta\rangle_{\partial D}
   +i\int_{\Gamma_I^{(\mathfrak p)}}z_s^{-1}u_\Sigma^s\eta\,ds
       =\langle\sigma,\eta\rangle,
       &&\eta\in\mathbb T_{\mathfrak p}.
\end{aligned}
\label{normalized obstacle conditions}
\end{equation}
The products $z_su_\Delta^s$ and $z_s^{-1}u_\Sigma^s$ are in
$L^2(\Gamma_I^{(\mathfrak p)})$ and act by integration. This
normalization is needed even for piecewise constant $z_s$: a step
function is not a multiplier of $H^{\pm1/2}(\partial D)$, so the rows
$u_\Delta+\lambda^{-1}q_\Delta$ and $u_\Sigma-\lambda q_\Sigma$ of
\cite{Ref1.2,Ref2,RefMixedMFS} may be undefined for weak normal traces under the stated assumptions on $z_s$. The three left-hand sides define the bounded map
$\widehat{\mathcal B}_{\mathfrak p,z_s}$ from outgoing Helmholtz pairs with
$H^1(D_R)$ regularity into $\widehat{\mathbb Y}_{\mathfrak p}$.
Its boundedness follows from Lemma~\ref{lem:normaltrace} and the trace theorem, uniformly under \eqref{BV admissible bounded coefficient}.
The same boundary expressions also define
$\widehat{\mathcal B}_{\mathfrak p,z_s}U^i$
for incident fields satisfying the Helmholtz equations
in a neighbourhood of $\overline D$.
For an incident field smooth near $\overline D$, the scattered-field data are
\begin{equation}
\begin{aligned}
 d&=-u_\Sigma^i|_{\Gamma_P^{(\mathfrak p)}},\\
 \langle\rho,\psi\rangle_{\partial D}
 &=-\langle q_\Delta^i,\psi\rangle_{\partial D}
   -i\int_{\Gamma_I^{(\mathfrak p)}}z_su_\Delta^i\psi\,ds,\\
 \langle\sigma,\eta\rangle
 &=-\langle q_\Sigma^i,\eta\rangle_{\partial D}
   -i\int_{\Gamma_I^{(\mathfrak p)}}z_s^{-1}u_\Sigma^i\eta\,ds.
\end{aligned}
\label{BV incident data}
\end{equation}
They belong to the stated data space. In particular, $\rho$ is one global functional and is not obtained by gluing arbitrary negative-order data from separate arcs.

Let
\begin{equation}
 \mathcal V_f^{(\mathfrak p)}
 =\{V\in[H^1(D_R)]^2:v_\Sigma|_{\Gamma_P^{(\mathfrak p)}}=d\},\qquad
 \mathcal V_0^{(\mathfrak p)}
 =\{V\in[H^1(D_R)]^2:v_\Sigma|_{\Gamma_P^{(\mathfrak p)}}=0\}.
 \label{common variational spaces PIM}
\end{equation}
Choose a bounded linear lifting $U_f^{(\mathfrak p)}$ of $d$, with zero
outer trace, independently of $z_s$. Such a lifting follows by taking the
minimal-norm extension in the Hilbert restriction space and applying a
whole-boundary trace right inverse. It satisfies
\begin{equation}
 \|U_f^{(\mathfrak p)}\|_{[H^1(D_R)]^2}
       \le C\|d\|_{H^{1/2}(\Gamma_P^{(\mathfrak p)})}.
 \label{common lifting PIM}
\end{equation}
For the pure impedance problem it is zero.

Define
\begin{equation}
\begin{aligned}
 a_{z_s}^{(\mathfrak p)}(U,\Phi)
 ={}&\int_{D_R}\nabla(SU):\nabla\overline\Phi\,dx
       -\int_{D_R}(GSU)\cdot\overline\Phi\,dx
       -\langle\mathcal T(SU),\overline\Phi\rangle_{\partial B_R}\\
    &-\frac{i}{2}\int_{\Gamma_I^{(\mathfrak p)}}
       \big(z_su_\Delta\overline{\phi_\Delta}
             +z_s^{-1}u_\Sigma\overline{\phi_\Sigma}\big)\,ds.
\end{aligned}
\label{common sesquilinear form PIM}
\end{equation}
The equivalent matrix expression for the last term is
$-\int_{\Gamma_I^{(\mathfrak p)}}(SB(s)U)\cdot\overline\Phi\,ds$.
The weak problem is to find $U_0\in\mathcal V_0^{(\mathfrak p)}$ such that
\begin{equation}
 a_{z_s}^{(\mathfrak p)}(U_0,\Phi)
 =-\frac12\langle\rho,\overline{\phi_\Delta}\rangle
  -\frac12\langle\sigma,\overline{\phi_\Sigma}\rangle
  -a_{z_s}^{(\mathfrak p)}(U_f^{(\mathfrak p)},\Phi),
 \quad\Phi\in\mathcal V_0^{(\mathfrak p)},
 \label{common variational equation PIM}
\end{equation}
and set $U^s=U_0+U_f^{(\mathfrak p)}$.

\begin{theorem}
\label{thm:BV bounded wellposedness}
Under \eqref{complex wave numbers} and
\eqref{BV admissible bounded coefficient}, every datum
$\widehat F^{(\mathfrak p)}\in\widehat{\mathbb Y}_{\mathfrak p}$ has exactly
one outgoing solution of \eqref{common field equation PIM} and
\eqref{normalized obstacle conditions} with $H^1$ regularity on every
bounded exterior truncation. Denote this solution by
$U_{z_s}^{s,(\mathfrak p)}(\widehat F^{(\mathfrak p)})$. It is equivalently given by
\eqref{common variational equation PIM}. For fixed geometry, $R$, wave
numbers and $z_*,z^*$,
\begin{equation}
 \|U_{z_s}^{s,(\mathfrak p)}(\widehat F^{(\mathfrak p)})\|_{[H^1(D_R)]^2}
 \le C\|\widehat F^{(\mathfrak p)}\|_{\widehat{\mathbb Y}_{\mathfrak p}},
 \label{common stability estimate PIM}
\end{equation}
where $C$ is independent of the coefficient within this class. In particular, for every incident field $U^i$ as above, the exterior
problem \eqref{eq:chiral-obstacle-exterior} has a unique solution.
\end{theorem}
\begin{proof}
The trace theorem gives, uniformly in $z_s$,
\begin{equation}
 \left|\int_{\Gamma_I^{(\mathfrak p)}}
  (z_su_\Delta\overline{\phi_\Delta}
       +z_s^{-1}u_\Sigma\overline{\phi_\Sigma})\,ds\right|
 \le C(z^*+z_*^{-1})\|U\|_{H^1}\|\Phi\|_{H^1}.
 \label{BV boundary form boundedness}
\end{equation}
The other terms are bounded by Cauchy--Schwarz and the DtN estimate.
The right-hand side of \eqref{common variational equation PIM} is continuous
with norm bounded by $C\|\widehat F^{(\mathfrak p)}\|$.

For the outer-boundary term, let $\widetilde u_A$ be the outgoing
continuation of $u_A|_{\partial B_R}$. Its exponential decay and Green's
identity give
\begin{equation}
 -\langle T_{\gamma_A}u_A,\overline{u_A}\rangle_{\partial B_R}
 =\|\nabla\widetilde u_A\|_{L^2(\mathbb R^2\setminus\overline B_R)}^2
   -\gamma_A^2\|\widetilde u_A\|_{L^2(\mathbb R^2\setminus\overline B_R)}^2, \quad
 \Re\left\{-\frac{i}{\gamma_A}
       \langle T_{\gamma_A}u_A,\overline{u_A}\rangle\right\}\ge0.
\label{BV complex exterior calculation}
\end{equation}
Evaluating the real part in the second line of
\eqref{BV complex exterior calculation} gives 
$b_A|\gamma_A|^{-2}\|\nabla\widetilde u_A\|_2^2
 +b_A\|\widetilde u_A\|_2^2$.
Using \eqref{BV impedance expanded form}, we obtain
\begin{equation}
 \Re\{i a_{z_s}^{(\mathfrak p)}(U,U)\}
 \ge\sum_{A=L,R}\left(
 \frac{b_A}{|\gamma_A|^2}\|\nabla u_A\|_2^2+b_A\|u_A\|_2^2\right)
 \ge c_\gamma\|U\|_{[H^1(D_R)]^2}^2,
 \label{common complex coercivity PIM}
\end{equation}
where $c_\gamma=\min_{A=L,R}\{b_A|\gamma_A|^{-2},b_A\}>0$.
Lax--Milgram applied to the rotated form gives the unique $U_0$.
Together with \eqref{common lifting PIM}, this proves
\eqref{common stability estimate PIM} uniformly in the coefficient.

Conversely, tests supported in $D_R$ give the Helmholtz equations and
tests with zero inner trace give \eqref{eq:chiral-obstacle-truncated}.
Since the outward normal of $D_R$ on $\partial D$ is $-\hat n$, Green's
identity reduces the volume and outer terms of
$a_{z_s}^{(\mathfrak p)}(U^s,\Phi)$ to
$-\tfrac12\langle q_\Delta,\overline{\phi_\Delta}\rangle
 -\tfrac12\langle q_\Sigma,\overline{\phi_\Sigma}\rangle$. Given $\psi\in H^{1/2}(\partial D)$ and
$\eta\in\mathbb T_{\mathfrak p}$, the trace right inverse gives
a test field with $\overline{\phi_L}|_{\partial D}=(\eta+\psi)/2$
and $\overline{\phi_R}|_{\partial D}=(\eta-\psi)/2$. Their sum is
$\eta$, which vanishes on the PEC part, so the test field is
admissible. Adding the impedance term and taking $\eta=0$ and
$\psi=0$ in turn gives the last two lines of
\eqref{normalized obstacle conditions}. The outgoing extension from
$\partial B_R$ gives the solution in the exterior.
\end{proof}

\begin{proposition}
\label{thm:BV uniform stability}
Let $z_s,w_s$ satisfy \eqref{BV admissible bounded coefficient}
on the same fixed partition, and let
$\widehat F,\widehat G\in\widehat{\mathbb Y}_{\mathfrak p}$.
For every $1<q<\infty$,
\begin{equation}
 \|U_{z_s}^{s,(\mathfrak p)}(\widehat F)
      -U_{w_s}^{s,(\mathfrak p)}(\widehat G)\|_{[H^1(D_R)]^2}\le C_q\big(
  \|\widehat F-\widehat G\|_{\widehat{\mathbb Y}_{\mathfrak p}}
  +\|z_s-w_s\|_{L^q(\Gamma_I^{(\mathfrak p)})}
                         \|\widehat G\|_{\widehat{\mathbb Y}_{\mathfrak p}}\big),
\label{BV uniform difference estimate}
\end{equation}
where $C_q$ is independent of $z_s,w_s$. Consequently, if
$\widehat F=\widehat G$, or if $\widehat F$ and $\widehat G$ are the data
\eqref{BV incident data} of the same incident field for $z_s$ and $w_s$,
then for every $\theta\in(0,1)$,
\begin{equation*}
 \|U_{z_s}^{s,(\mathfrak p)}(\widehat F)
      -U_{w_s}^{s,(\mathfrak p)}(\widehat G)\|_{[H^1(D_R)]^2}
 \le C_\theta\|z_s-w_s\|_{L^1(\Gamma_I^{(\mathfrak p)})}^{\theta},
\end{equation*}
with $C_\theta$ independent of $z_s,w_s$.
\end{proposition}
\begin{proof}
Put $q'=q/(q-1)$. On the one-dimensional Lipschitz boundary the trace
embedding $H^{1/2}(\partial D)\hookrightarrow L^{2q'}(\partial D)$
is continuous. The bound
$|z_s^{-1}-w_s^{-1}|\le z_*^{-2}|z_s-w_s|$ and H\"older with
exponents $q,2q',2q'$ give
\begin{equation}
 |(a_{z_s}^{(\mathfrak p)}-a_{w_s}^{(\mathfrak p)})(U,\Phi)|
 \le C_q\|z_s-w_s\|_{L^q}\|U\|_{H^1}\|\Phi\|_{H^1}.
 \label{BV form operator norm continuity}
\end{equation}
For equal data the field difference has zero essential trace and satisfies
\begin{equation*}
 a_{z_s}^{(\mathfrak p)}(U_{z_s}(\widehat G)-U_{w_s}(\widehat G),\Phi)
 =(a_{w_s}^{(\mathfrak p)}-a_{z_s}^{(\mathfrak p)})
                         (U_{w_s}(\widehat G),\Phi).
\end{equation*}
Coercivity and \eqref{common stability estimate PIM} give the coefficient
term in \eqref{BV uniform difference estimate}. The data difference is
estimated by the same stability bound. Finally, the uniform coefficient
bounds imply
\begin{equation}
 \|z_s-w_s\|_{L^q}
 \le (2z^*)^{1-1/q}\|z_s-w_s\|_{L^1}^{1/q}.
 \label{BV L1 to L2 estimate}
\end{equation}
For a fixed incident field, the data in \eqref{BV incident data} are
uniformly bounded in the compatible data norm by the coefficient
bounds and the trace theorem. Only the impedance terms contribute
to $\widehat F-\widehat G$, whose data norm is bounded by a constant
times $\|z_s-w_s\|_{L^q}$ by H\"older's inequality and the same trace
embedding as above. Taking $q=1/\theta$ in
\eqref{BV uniform difference estimate} and using
\eqref{BV L1 to L2 estimate} gives the claimed H\"older bound.
\end{proof}

\subsection{The crack problem}
\label{sec:crack-forward}

Let $\Gamma$ be a smooth open simple arc. Choose a $C^{1,1}$ simple closed
curve $\partial D$ containing $\Gamma$, write $D$ for its bounded
interior, and suppose that
$\Gamma_0:=\partial D\setminus\overline\Gamma$ contains a nonempty open
arc. The curve $\Gamma_0$ is an artificial completion of the crack.
The outward normal $\hat n$ of $D$ fixes the normal on both faces of
$\Gamma$. The superscripts $+$ and $-$ denote the exterior and interior
restrictions. Thus $N$ uses the same normal on both sides, which is
inward relative to $D_R:=B_R\setminus\overline D$. The impedance on the
plus face satisfies
$z_s\in L^\infty(\Gamma;\mathbb R)$ and $z_*\le z_s\le z^*$ almost
everywhere. The impedance matrix $B$ is given by \eqref{impedance matrix definition} with this coefficient.

For the crack we work in the finite-energy class. Its restrictions
belong to $[H^1(D_R)]^2$ and $[H^1(D)]^2$ for every sufficiently large
$R$, and their traces agree on $\Gamma_0$. In particular, the endpoints
are included in the energy condition. The appropriate space is
\begin{equation}
 \mathcal X^{(C)}:=\{(V^+,V^-)\in[H^1(D_R)]^2\times[H^1(D)]^2:
                       V^+|_{\Gamma_0}=V^-|_{\Gamma_0}\},
 \label{C energy space}
\end{equation}
with the Hilbert product norm. Matching the two traces identifies this
space with $[H^1(B_R\setminus\overline\Gamma)]^2$: integration by parts
against a test function on the cut domain cancels the two interface
terms on $\Gamma_0$, so the distributional first derivatives are the
two $L^2$ derivatives. No pointwise endpoint value is prescribed.

The abstract face data are
\begin{equation}
 f_1^{(P)}\in H^{1/2}(\Gamma),\qquad
 f_2^{(P)}\in\widetilde H^{-1/2}(\Gamma),\qquad
 g_I\in[\widetilde H^{-1/2}(\Gamma)]^2.
 \label{C face data}
\end{equation}
The normalized face and matching conditions are
\begin{equation}\label{C normalized conditions}
\begin{aligned}
 &u_\Sigma^{s,-}=f_1^{(P)},\quad q_\Delta^{s,-}=f_2^{(P)},\quad
  SNU^{s,+}+SBU^{s,+}=g_I
 &&\text{on }\Gamma,\\
 &U^{s,+}=U^{s,-},\quad NU^{s,+}=NU^{s,-}
 &&\text{on }\Gamma_0.
\end{aligned}
\end{equation}
Each component satisfies its homogeneous Helmholtz equation on each
side, and the exterior field is outgoing. Products with $B$ act on
Dirichlet traces by integration. Arbitrary negative-order normal traces
are never multiplied by the coefficient. For an incident field smooth near
$\Gamma$, the physical scattered-field data are
\begin{equation}
 \begin{aligned}
 f_1^{(P)}=-u_\Sigma^i|_\Gamma,\qquad
 f_2^{(P)}=-q_\Delta^i|_\Gamma,\qquad
 g_I=-SNU^i|_\Gamma-SBU^i|_\Gamma.
 \end{aligned}
 \label{C physical incident data}
\end{equation}
The last two data are $L^2$ functions and hence belong to the spaces in
\eqref{C face data}.

Define the closed homogeneous test space and the affine trial space by
\begin{equation}
 \mathcal V_0^{(C)}:=\{V\in\mathcal X^{(C)}:v_\Sigma^-|_\Gamma=0\},
 \qquad
 \mathcal V_f^{(C)}:=\{V\in\mathcal X^{(C)}:v_\Sigma^-|_\Gamma=f_1^{(P)}\}.
 \label{C scattered spaces}
\end{equation}
With $\Omega_+=D_R$ and $\Omega_-=D$, set
\begin{equation}
 \begin{aligned}
 a_{z_s}^{(C)}(U,\Phi):={}&
 \sum_{\sigma=\pm}\left[
 \int_{\Omega_\sigma}\nabla(SU^\sigma):\nabla\overline{\Phi^\sigma}
 -\int_{\Omega_\sigma}(GSU^\sigma)\cdot\overline{\Phi^\sigma}
 \right]\\
 &-\langle\mathcal T(SU^+),\overline{\Phi^+}\rangle_{\partial B_R}
 -\int_\Gamma(SBU^+)\cdot\overline{\Phi^+}\,ds.
 \end{aligned}
 \label{C scattered sesquilinear form}
\end{equation}
Volume integrals are with respect to $dx$. This formula also defines a
bounded form on the full product
$[H^1(D_R)]^2\times[H^1(D)]^2$, without the matching constraint.
The variational problem is to find $U^s\in\mathcal V_f^{(C)}$ such that
\begin{equation}
 a_{z_s}^{(C)}(U^s,\Phi)
 =\langle f_2^{(P)},\overline{\phi_L^-}\rangle_\Gamma
   -\langle g_I,\overline{\Phi^+}\rangle_\Gamma,
 \qquad \Phi\in\mathcal V_0^{(C)}.
 \label{C scattered variational problem}
\end{equation}

\begin{theorem}
\label{thm:C added energy wellposedness}
For every datum in \eqref{C face data}, the crack problem has a unique
finite-energy outgoing solution. For fixed geometry, wave numbers and
$z_*,z^*$, its restrictions satisfy
\begin{equation}
 \begin{aligned}
 &\|U^{s,+}\|_{[H^1(D_R)]^2}+\|U^{s,-}\|_{[H^1(D)]^2}
 \le C\left(
 \|f_1^{(P)}\|_{H^{1/2}(\Gamma)}
 +\|f_2^{(P)}\|_{\widetilde H^{-1/2}(\Gamma)}
 +\|g_I\|_{[\widetilde H^{-1/2}(\Gamma)]^2}\right),
 \end{aligned}
 \label{C added physical stability}
\end{equation}
where $C$ is independent of the particular admissible coefficient.
\end{theorem}
\begin{proof}
In \eqref{C scattered sesquilinear form}, Cauchy--Schwarz bounds
the integrals over $D_R$ and $D$, and boundedness of $\mathcal T$
controls the pairing on $\partial B_R$. The trace theorem and
the bounds on $z_s$ and $z_s^{-1}$ control the integral on $\Gamma$.
The trace theorem also bounds both pairings on the right-hand side
of \eqref{C scattered variational problem}. The calculation leading to \eqref{common complex coercivity PIM}
applies to \eqref{C scattered sesquilinear form}. The volume
contributions now come from both $D_R$ and $D$, while the DtN and
impedance contributions still have nonnegative real parts after
multiplication by $i$. Thus
\begin{equation}
 \operatorname{Re}\{i a_{z_s}^{(C)}(U,U)\}
 \ge c_\gamma\bigl(\|U^+\|_{[H^1(D_R)]^2}^2
                 +\|U^-\|_{[H^1(D)]^2}^2\bigr),
 \label{C rotated coercivity}
\end{equation}
with the same $c_\gamma$. Choose $h\in H^{1/2}(\partial D)$ with $h|_\Gamma=f_1^{(P)}$
and $\|h\|_{H^{1/2}(\partial D)}
\le C\|f_1^{(P)}\|_{H^{1/2}(\Gamma)}$. Using bounded right inverses
of the trace maps on $D_R$ and $D$, choose $U_f^s$ with
\[
 U_f^{s,+}|_{\partial D}=U_f^{s,-}|_{\partial D}
 =\frac12\binom{h}{h},
 \qquad U_f^{s,+}|_{\partial B_R}=0.
\]
The traces agree on $\Gamma_0$, and the two components of
$U_f^{s,-}$ sum to $f_1^{(P)}$ on $\Gamma$. Hence
$U_f^s\in\mathcal V_f^{(C)}$ and
$\|U_f^s\|_{\mathcal X^{(C)}}
\le C\|f_1^{(P)}\|_{H^{1/2}(\Gamma)}$. Substituting $U^s=U_f^s+U_0^s$ in
\eqref{C scattered variational problem} and applying Lax--Milgram
to the rotated form on $\mathcal V_0^{(C)}$ gives a unique
$U_0^s$ and the estimate \eqref{C added physical stability}.

For this variational solution, tests compactly supported in $D_R$
or $D$ give the Helmholtz equations in the respective domains.
On $\partial D$, the outward normal of $D_R$ is $-\hat n$ and
that of $D$ is $\hat n$. With these normals, Green's identity gives
\begin{align*}
 a_{z_s}^{(C)}(U^s,\Phi)
 ={}&\langle S(N_RU^{s,+}-\mathcal TU^{s,+}),
                \overline{\Phi^+}\rangle_{\partial B_R}
 -\langle SNU^{s,+},\overline{\Phi^+}\rangle_{\partial D}
  +\langle SNU^{s,-},\overline{\Phi^-}\rangle_{\partial D}\\
 &-\int_\Gamma (SBU^{s,+})\cdot\overline{\Phi^+}\,ds.
\end{align*}
Take $\Phi^-=0$ and $\Phi^+|_{\partial D}=0$. The trace
$\Phi^+|_{\partial B_R}$ can still be chosen arbitrarily by the
trace right inverse on $D_R$. For these tests, the right-hand side of
\eqref{C scattered variational problem} vanishes, so Green's
identity gives $N_RU^{s,+}=\mathcal TU^{s,+}$ on $\partial B_R$, so the outgoing
extension matches both the field and its normal derivative there.

Write $\varphi^\pm=\Phi^\pm|_{\partial D}$. To recover the natural
conditions in \eqref{C normalized conditions}, use the following
inner traces in \eqref{C scattered variational problem}. First
take $(\varphi^+,\varphi^-)=(\psi,\psi)$ with
$\psi\in[C_c^\infty(\Gamma_0)]^2$. The two normal terms give
\[
 \langle S(NU^{s,-}-NU^{s,+}),\overline\psi\rangle_{\Gamma_0}=0.
\]
Next take $(\varphi^+,\varphi^-)=(\psi,0)$ with
$\psi\in[C_c^\infty(\Gamma)]^2$. The plus-side terms give
\[
 \langle SNU^{s,+}+SBU^{s,+}-g_I,\overline\psi\rangle_\Gamma=0.
\]
Finally, take $(\varphi^+,\varphi^-)=(0,(\eta,-\eta)^T)$ with
$\eta\in C_c^\infty(\Gamma)$. The minus-side normal term gives
\[
 \langle SNU^{s,-},(\overline\eta,-\overline\eta)^T\rangle_\Gamma
 =\langle q_\Delta^{s,-},\overline\eta\rangle_\Gamma
 =\langle f_2^{(P)},\overline\eta\rangle_\Gamma.
\]
Each of these trace pairs has a lifting in $\mathcal V_0^{(C)}$.
Since $\psi$ and $\eta$ are arbitrary on the indicated arcs,
the three identities give flux matching on $\Gamma_0$, the
impedance condition on the plus face, and the natural PEC condition
on the minus face. The essential conditions follow from
$U^s\in\mathcal V_f^{(C)}$. Thus the variational solution solves
the outgoing crack problem.

Conversely, let $U^s$ be a finite-energy outgoing Helmholtz pair
satisfying \eqref{C normalized conditions}. The outgoing condition
gives the DtN relation on $\partial B_R$. First take admissible
tests whose inner traces vanish near the crack tips. In Green's
identity, the normal terms cancel on $\Gamma_0$ because both the
fixed-normal fluxes and the test traces agree there. On $\Gamma$,
the plus-side terms give
$-\langle g_I,\overline{\varphi^+}\rangle_\Gamma$.
On the minus side, $\varphi_R^-=-\varphi_L^-$ gives
$\langle q_\Delta^{s,-},\overline{\varphi_L^-}\rangle_\Gamma
=\langle f_2^{(P)},\overline{\varphi_L^-}\rangle_\Gamma$.
This proves \eqref{C scattered variational problem} for these tests. For general admissible traces, set $J=\varphi^+-\varphi^-$ and write
\[
 \varphi^-=\frac12
 \binom{\varphi_\Sigma^-+\varphi_\Delta^-}
       {\varphi_\Sigma^--\varphi_\Delta^-},
 \qquad
 \varphi^+=\varphi^-+J.
\]
The constraints give $\operatorname{supp}J\subset\overline\Gamma$
and $\operatorname{supp}\varphi_\Sigma^-\subset\overline{\Gamma_0}$.
Approximate $J$ and $\varphi_\Sigma^-$ in $H^{1/2}(\partial D)$
by smooth functions compactly supported in their respective arcs,
by compressing each support slightly into its arc and then
mollifying in arclength. Smooth functions vanishing near the tips
are dense in $H^{1/2}(\partial D)$, since their annihilator would
consist of $H^{-1/2}(\partial D)$ distributions supported at the
tips, and no nonzero such distribution exists. Approximate
$\varphi_\Delta^-$ by these functions. The reconstruction preserves
both trace constraints, so continuity of the boundary pairings gives
\eqref{C scattered variational problem} for every admissible test.
Uniqueness of the variational solution then gives uniqueness of
the outgoing crack solution.
\end{proof}

\section{Approximation by fundamental solutions}
\label{sec:mfs}

For $A=L,R$, let
\begin{equation}
 \Phi_A(x,y)=\frac{i}{4}H_0^{(1)}(\gamma_A|x-y|),\qquad
 e_L=\binom10,\quad e_R=\binom01.
 \label{MFS fundamental solutions}
\end{equation}
With this normalization,
\begin{equation}
 (\Delta_x+\gamma_A^2)\Phi_A(x,y)=-\delta_y(x),\qquad
 \Phi_A(x,y)=-\frac1{2\pi}\log|x-y|+O(1)\quad(x\to y).
 \label{add:MFS fundamental distribution}
\end{equation}
The normal flux around the pole tends to $-1$. The kernel is outgoing and
smooth away from its pole. The Hankel identities used here can be found in
\cite[Sections 10.6, 10.7 and 10.17]{RefDLMF}.

\subsection{Scalar approximation}
Choose smooth simple closed curves $\Gamma_{\rm aux}^{\pm}$ with bounded
interiors $D_{\rm aux}^{\pm}$ such that $\overline{D_{\rm aux}^{-}}\subset D$
and $\overline D\subset D_{\rm aux}^{+}$. For each $A=L,R$, choose
$\{y_{A,n}^{+}\}_{n\ge1}\subset\Gamma_{\rm aux}^{-}$ and
$\{y_{A,n}^{-}\}_{n\ge1}\subset\Gamma_{\rm aux}^{+}$, each consisting
of pairwise distinct points dense on its respective curve.
The plus family generates an exterior field and the minus family an interior
field. For obstacle problems we also write $y_{A,n}=y_{A,n}^{+}$.
Different components may use the same source positions.

\begin{lemma}
\label{lem:C added scalar H1 density}
For each $A=L,R$, the span of
$\{\Phi_A(\cdot,y_{A,n}^{-})\}_{n\ge1}$ is dense in the space of
$H^1(D)$ solutions of $(\Delta+\gamma_A^2)u=0$, with its $H^1(D)$ norm.
The span of $\{\Phi_A(\cdot,y_{A,n}^{+})\}_{n\ge1}$ is dense, in
$H^1(D_R)$, in the space of restrictions to $D_R$ of outgoing exterior
solutions with $H^1$ regularity up to $\partial D$.
\end{lemma}
\begin{proof}
A continuous complex-linear functional on $H^1(\Omega)$, where
$\Omega=D$ or $D_R$, can be written
\begin{equation}
 \ell(v)=\int_\Omega\left(a_0v+\sum_{j=1}^2a_j\partial_jv\right)dx,
 \qquad a_j\in L^2(\Omega).
 \label{functional volume representation}
\end{equation}
To obtain this representation, embed $H^1(\Omega)$ isometrically in $[L^2(\Omega)]^3$ by its
function and first derivatives, extend by Hahn--Banach, and use the
$L^2$ representation theorem, absorbing the conjugates into $a_j$.
For $\zeta\in H^1(\mathbb R^2)$, set
$\langle F,\zeta\rangle:=\ell(\zeta|_\Omega)$.
Then $F\in H^{-1}(\mathbb R^2)$, $\operatorname{supp}F\subset\overline\Omega$,
and $F=a_0\mathbf1_\Omega-\sum_j\partial_j(a_j\mathbf1_\Omega)$. 
Let $W=\Phi_A(\cdot,0)*F$ be its outgoing potential. Away from $\overline\Omega$,
\begin{equation}
 W(y)=\langle F,\Phi_A(\cdot,y)\rangle
 =\int_\Omega\left(a_0(x)\Phi_A(x,y)
          +\sum_{j=1}^2a_j(x)\partial_{x_j}\Phi_A(x,y)\right)dx.
 \label{annihilator potential}
\end{equation}
In the pairing with $F$, the kernel is multiplied by a smooth
compactly supported cutoff equal to one near $\overline\Omega$
and zero near $y$. Moreover $W\in H^1(\mathbb R^2)$ and
$(\Delta+\gamma_A^2)W=-F$. To see the regularity directly, the Fourier
multiplier of the outgoing fundamental solution is
$(|\xi|^2-\gamma_A^2)^{-1}$. Since $\Im(\gamma_A^2)>0$, we have $ \big||\xi|^2-\gamma_A^2\big|\ge c_A(1+|\xi|^2)$,
which proves the $H^{-1}$ to $H^1$ bound. The fundamental solution is
locally integrable and decays exponentially, so this Fourier description
agrees with its distributional convolution with compactly supported $F$.
Elliptic regularity gives smoothness off $\operatorname{supp}F$.
Formula~\eqref{annihilator potential} and the outgoing asymptotics of
the kernel and its first $x$-derivatives give the outgoing condition
in the observation variable $y$, uniformly outside a disk containing
$\overline\Omega$.

Suppose first that $\Omega=D$ and $\ell$ annihilates the interior MFS
functions. Then $W(y_{A,n}^{-})=0$ for all $n$, hence $W=0$ on
$\Gamma_{\rm aux}^{+}$. Since $W\in H^1(\mathbb R^2)$ and $W=0$ on $\Gamma_{\rm aux}^{+}$,
its restriction to $\mathbb R^2\setminus\overline{D_{\rm aux}^{+}}$
belongs to $H_0^1$ on that domain. Testing the homogeneous Helmholtz
equation there with $\overline W$ gives
$\|\nabla W\|_2^2-\gamma_A^2\|W\|_2^2=0$, with both norms taken
over the exterior of $D_{\rm aux}^{+}$. Taking imaginary parts
and using $\Im(\gamma_A^2)>0$ gives $W=0$ in this exterior.
Unique continuation then gives $W=0$ throughout the connected
exterior of $\overline D$.
Thus $W|_D\in H_0^1(D)$. If $u\in H^1(D)$ is any target
solution and $\widetilde u\in H^1(\mathbb R^2)$ is an extension, then
\begin{equation}
 \ell(u)=\langle F,\widetilde u\rangle
 =\int_D(\nabla W\cdot\nabla u-\gamma_A^2Wu)\,dx=0.
\end{equation}
The last equality is the weak equation for $u$, tested with $W$.
Hahn--Banach proves the interior assertion.

For the exterior assertion, take $\Omega=D_R$ and suppose that
$\ell$ annihilates the exterior MFS functions. The potential $W$ is
homogeneous in $D$. Annihilation gives $W=0$ on $\Gamma_{\rm aux}^{-}$.
The homogeneous interior Dirichlet problem in $D_{\rm aux}^{-}$ is
unique: the imaginary part of
$\int|\nabla w|^2=\gamma_A^2\int|w|^2$ forces $w=0$.
Consequently unique continuation gives $W=0$ in $D$.
An outgoing target solution $u$ belongs to $H^1(E)$,
$E=\mathbb R^2\setminus\overline D$, by its exponential decay.
Choose a global $H^1$ extension $\widetilde u$ agreeing with $u$ on $E$.
Since $W|_E\in H_0^1(E)$,
\begin{equation}
 \ell(u|_{D_R})=\langle F,\widetilde u\rangle
 =\int_E(\nabla W\cdot\nabla u-\gamma_A^2Wu)\,dx=0.
\end{equation}
The weak equation extends to this test by density of $C_c^\infty(E)$ in
$H_0^1(E)$. This argument includes any distributional part of $F$ on
$\partial B_R$. Hahn--Banach proves exterior density.
\end{proof}

\begin{remark}
\label{rem:real wave numbers}
All results of this paper are proved under
\eqref{complex wave numbers}, which gives the coercivity estimate
\eqref{common complex coercivity PIM} with constants independent of
the impedance. For $\gamma_L,\gamma_R>0$ the obstacle and crack
problems remain well posed with the Sommerfeld radiation condition,
by the Fredholm alternative and Rellich's lemma, see
\cite{CakoniColton,CCM2001}. The interior density statement of
Lemma~\ref{lem:C added scalar H1 density} is unchanged. The exterior
density statement holds if $\gamma_A^2$ is not a Dirichlet eigenvalue
of $-\Delta$ in $D_{\rm aux}^-$, or if the sources are dense in an
open subset of $D$. 
\end{remark}

\subsection{A common boundary approximation argument}

\begin{theorem}
\label{thm:MFS field boundary transfer}
Let $X,Y$ be Hilbert spaces and $X_N\subset X$ nested finite-dimensional
spaces with dense union. Suppose $\mathcal B:X\to Y$ is a bounded surjective linear operator satisfying
\begin{equation}
 \|U\|_X\le C_s\|\mathcal BU\|_Y,\qquad U\in X.
 \label{MFS abstract boundary stability}
\end{equation}
Then $\bigcup_N\mathcal BX_N$ is dense in $Y$. For $F=\mathcal BU$ there
is a unique $U_N\in X_N$ minimizing $\|F-\mathcal BV\|_Y$ over $V\in X_N$,
and
\begin{equation}
 \|U-U_N\|_X
 \le C_s\inf_{V\in X_N}\|F-\mathcal BV\|_Y
 \le C_s\|\mathcal B\|\inf_{V\in X_N}\|U-V\|_X\longrightarrow0.
 \label{MFS abstract residual convergence}
\end{equation}
Any sequence whose residual tends to zero also converges to $U$ in $X$.
Coefficients of the minimizing field are unique in any linearly independent
basis of $X_N$.
\end{theorem}
\begin{proof}
For any $F\in Y$ choose its solution $U$. Density gives $V_N\in X_N$ with
$V_N\to U$, and boundedness gives $\mathcal BV_N\to F$. The estimate
\eqref{MFS abstract boundary stability} makes $\mathcal B$ injective.
Orthogonal projection of $F$ onto the finite-dimensional, hence closed,
space $\mathcal BX_N$ gives the unique minimizing field. Apply \eqref{MFS abstract boundary stability} to $U-U_N$, whose
image under $\mathcal B$ is $F-\mathcal BU_N$. Minimality of $U_N$,
boundedness of $\mathcal B$, and density give
\eqref{MFS abstract residual convergence}. The same stability estimate
gives convergence for any sequence with residual tending to zero.
\end{proof}

\subsection{The obstacle configurations}

Let $X$ be the restrictions to $D_R$ of outgoing Helmholtz pairs with
$H^1$ regularity up to $\partial D$. It is a Hilbert space with the inherited
$[H^1(D_R)]^2$ norm: the equations pass to the limit in distributions and
the outer DtN condition passes to the limit by Lemma~\ref{lem:normaltrace}.
Define
\begin{equation}
 E_{A,n}=e_A\Phi_A(\cdot,y_{A,n}),\qquad
 X_N=\operatorname{span}\{E_{A,n}:A=L,R,\ 1\le n\le N\}.
 \label{MFS unified elementary boundary functions}
\end{equation}
The approximation has the same form for all $\mathfrak p\in\mathfrak P$:
\begin{equation}
 U_N^s(x)=\sum_{A=L,R}\sum_{n=1}^Nc_{A,n}e_A\Phi_A(x,y_{A,n}),
 \qquad x\in\mathbb R^2\setminus\overline D.
 \label{MFS unified approximation PIM}
\end{equation}
For a fixed coefficient $z_s$, write
$\widehat\psi_{A,n}^{(\mathfrak p,z_s)}
 =\widehat{\mathcal B}_{\mathfrak p,z_s}E_{A,n}$.

\begin{theorem}
\label{thm:MFS compatible PIM approximation}
For each $\mathfrak p\in\{P,I,M\}$ and
each coefficient satisfying \eqref{BV admissible bounded coefficient},
\begin{equation}
 \overline{\operatorname{span}\{
 \widehat\psi_{A,n}^{(\mathfrak p,z_s)}:A=L,R,\ n\ge1\}}
 ^{\,\widehat{\mathbb Y}_{\mathfrak p}}
 =\widehat{\mathbb Y}_{\mathfrak p}.
 \label{MFS compatible PIM completeness identity}
\end{equation}
Every finite family of these vectors is linearly independent. For each datum $\widehat F$ and each $N$, minimizing the continuous residual
\begin{equation}
 \|\widehat F-\widehat{\mathcal B}_{\mathfrak p,z_s}U_N^s\|
                  _{\widehat{\mathbb Y}_{\mathfrak p}}
 \label{MFS compatible PIM residual approximation}
\end{equation}
over the coefficients $c_{A,n}$ yields a unique coefficient vector.
The corresponding MFS fields satisfy
$U_N^s\to U_{z_s}^{s,(\mathfrak p)}(\widehat F)$
in $[H^1(D_R)]^2$ as $N\to\infty$.
More generally every finite MFS field satisfies
\begin{equation}
 \|U_{z_s}^{s,(\mathfrak p)}(\widehat F)-U_N^s\|_{[H^1(D_R)]^2}
 \le C\|\widehat F-\widehat{\mathcal B}_{\mathfrak p,z_s}U_N^s\|
                  _{\widehat{\mathbb Y}_{\mathfrak p}},
 \label{MFS compatible PIM field approximation}
\end{equation}
where $C$ is uniform under the fixed coefficient bounds.
\end{theorem}
\begin{proof}
Applying Lemma~\ref{lem:C added scalar H1 density} to the components
$u_L,u_R$ of $U\in X$, gives density of
$\bigcup_N X_N$ in $X$. Different finite numbers of sources
are accommodated by zero coefficients. The map
$\widehat{\mathcal B}_{\mathfrak p,z_s}$ is bounded by the trace estimates,
surjective by Theorem~\ref{thm:BV bounded wellposedness}, and satisfies
\eqref{MFS abstract boundary stability} by
\eqref{common stability estimate PIM}. Theorem~\ref{thm:MFS field boundary transfer}, applied to
$\widehat{\mathcal B}_{\mathfrak p,z_s}$, proves completeness of
the boundary vectors in $\widehat{\mathbb Y}_{\mathfrak p}$,
as stated in \eqref{MFS compatible PIM completeness identity}.
It also gives uniqueness of the minimizing field for each $N$
and convergence as $N\to\infty$.
Applying forward stability to the error proves
\eqref{MFS compatible PIM field approximation}.

To prove independence, suppose a finite linear combination of the boundary vectors vanishes.
The MFS field with the same coefficients has zero compatible data
and hence vanishes in the exterior by uniqueness. For each channel
$A$, unique continuation gives $u_A=0$ in the plane away from its
poles. For a pole $y_{A,n}$, integrate the outward normal derivative
on a small circle around it. Then
\[
 0=\lim_{r\downarrow0}
   \int_{\partial B_r(y_{A,n})}\partial_r u_A\,ds
   =-c_{A,n}.
\]
The kernel at $y_{A,n}$ has limiting flux $-1$ by
\eqref{add:MFS fundamental distribution}, while the other kernels
in the same channel are smooth near $y_{A,n}$ and have flux tending
to zero. Thus every coefficient vanishes, proving linear independence
and uniqueness of the minimizing coefficient vector.
\end{proof}

\begin{remark}
For $P$, the compatible data are $(u_\Sigma,q_\Delta)$ on $\partial D$.
For $I$, they are the two impedance expressions
$q_\Delta+i z_su_\Delta$ and $q_\Sigma+i z_s^{-1}u_\Sigma$
on $\partial D$.
For the mixed configuration $M$, completeness in
\eqref{MFS compatible PIM completeness identity} means that the
MFS boundary data are dense in $\widehat{\mathbb Y}_M$.
In particular, the error in the second datum $\rho$ is measured
in $H^{-1/2}(\partial D)$ on the whole boundary, since $\rho$
carries both the PEC flux row and the first impedance row.
In the notation of \eqref{normalized obstacle conditions},
these are the two restrictions of $\rho$:
\[
 \rho|_{\Gamma_P^{(M)}}=q_\Delta^s|_{\Gamma_P^{(M)}},
 \qquad
 \rho|_{\Gamma_I^{(M)}}=
 (q_\Delta^s+i z_su_\Delta^s)|_{\Gamma_I^{(M)}}.
\]
The other two data are $d$, which prescribes $u_\Sigma^s$ on
$\Gamma_P^{(M)}$, and $\sigma$, which prescribes
$q_\Sigma^s+i z_s^{-1}u_\Sigma^s$ against traces vanishing on
$\Gamma_P^{(M)}$. The theorem applies to all impedance coefficients
satisfying \eqref{BV admissible bounded coefficient}, including
coefficients outside $BV$.
\end{remark}

\subsection{MFS approximation for the crack}
\label{sec:crack-mfs}

We use a two-domain MFS construction for the crack, as in \cite{Ref3}.
The two source families give the exterior field $U_N^{s,+}$ on
$\mathbb R^2\setminus\overline D$ and the interior field $U_N^{s,-}$
on $D$:
\begin{equation}
 \begin{aligned}
 U_N^{s,+}(x)=\sum_{A=L,R}\sum_{n=1}^N c_{A,n}^+ e_A\Phi_A(x,y_{A,n}^+),
 \qquad
 U_N^{s,-}(x)=\sum_{A=L,R}\sum_{n=1}^N c_{A,n}^- e_A\Phi_A(x,y_{A,n}^-).
 \end{aligned}
 \label{MFS crack approximations}
\end{equation}
The pair $(U_N^{s,+},U_N^{s,-})$ is a linear combination of the
following elementary pairs, with coefficients $c_{A,n}^\pm$:
\begin{equation*}
 E_{A,n}^{C,+}:=(e_A\Phi_A(\cdot,y_{A,n}^+),0),\qquad
 E_{A,n}^{C,-}:=(0,e_A\Phi_A(\cdot,y_{A,n}^-)).
\end{equation*}
The two MFS fields are constructed independently, so their traces
may differ on $\Gamma_0$. The residual therefore includes the jump
$(U_N^{s,+}-U_N^{s,-})|_{\Gamma_0}$.

Let $\mathcal H_C$ be the Hilbert space of pairs of outgoing exterior and
interior Helmholtz solutions, with norm
\begin{equation*}
 \|V\|_{\mathcal H_C}^2
 :=\|V^+\|_{[H^1(D_R)]^2}^2+\|V^-\|_{[H^1(D)]^2}^2.
\end{equation*}
No matching constraint is imposed in $\mathcal H_C$. To measure the
natural residual, introduce the closed trace space
\begin{equation}
 \begin{aligned}
 \mathbb T_C:=\{(\varphi^+,\varphi^-)
 \in[H^{1/2}(\partial D)]^2\times[H^{1/2}(\partial D)]^2:
 \varphi^+|_{\Gamma_0}=\varphi^-|_{\Gamma_0},\quad
                    (\varphi_L^-+\varphi_R^-)|_\Gamma=0\}.
 \end{aligned}
 \label{C added test trace space}
\end{equation}
Its norm is inherited from the whole-boundary product. Bounded trace
right inverses on $D$ and $D_R$ show that it is the inner-boundary
trace image of $\mathcal V_0^{(C)}$, with a bounded right inverse whose
exterior component has zero outer trace.

For $V\in\mathcal H_C$, define the bilinear functional
\begin{equation}
 \begin{aligned}
 \ell_{V,z_s}(\varphi^+,\varphi^-):={}&
 -\langle SNV^+,\varphi^+\rangle_{\partial D}
 +\langle SNV^-,\varphi^-\rangle_{\partial D}
-\int_\Gamma(SBV^+)\cdot\varphi^+\,ds.
 \end{aligned}
 \label{C added global natural functional}
\end{equation}
The whole-boundary normal traces are bounded by the field norms, so
$\ell_{V,z_s}\in\mathbb T_C'$. Green's identity gives
\begin{equation}
 a_{z_s}^{(C)}(V,\Phi)
 =\ell_{V,z_s}(\overline{\Phi^+|_{\partial D}},
                    \overline{\Phi^-|_{\partial D}}),
 \qquad \Phi\in\mathcal V_0^{(C)}.
 \label{C added general Green residual}
\end{equation}
This formula remains valid for nonmatching pairs. Define
\begin{equation}
 \begin{aligned}
 \mathbb Y_C^{\mathrm{comp}}
 :=[H^{1/2}(\Gamma_0)]^2\times H^{1/2}(\Gamma)\times\mathbb T_C',\qquad 
 \mathcal B_{C,z_s}^{\mathrm{comp}}V
 :=\bigl((V^+-V^-)|_{\Gamma_0},
                  (v_L^-+v_R^-)|_\Gamma,\ell_{V,z_s}\bigr),
 \end{aligned}
 \label{C added compatible data space}
\end{equation}
with the Hilbert product norm. For the physical solution the data are
$F_C^{\mathrm{comp}}:=(0,f_1^{(P)},\ell_C)$, where
\begin{equation}
 \ell_C(\varphi^+,\varphi^-)
 :=\langle f_2^{(P)},\varphi_L^-|_\Gamma\rangle_\Gamma
        -\langle g_I,\varphi^+|_\Gamma\rangle_\Gamma.
 \label{C added physical functional}
\end{equation}
The tilde spaces in \eqref{C face data} make these pairings continuous.
The natural residual $\ell_{V,z_s}-\ell_C$ is a single
functional on $\mathbb T_C$ rather than a product of
independently normed open-arc flux residuals.

\begin{proposition}
\label{thm:C added general boundary stability}
The map $\mathcal B_{C,z_s}^{\mathrm{comp}}:\mathcal H_C\to
\mathbb Y_C^{\mathrm{comp}}$ is a bounded isomorphism. Uniformly for
$z_*\le z_s\le z^*$,
\begin{equation}
 C^{-1}\|V\|_{\mathcal H_C}
 \le\|\mathcal B_{C,z_s}^{\mathrm{comp}}V\|_{\mathbb Y_C^{\mathrm{comp}}}
 \le C\|V\|_{\mathcal H_C}.
 \label{C added general boundary stability}
\end{equation}
\end{proposition}
\begin{proof}
The trace and weak normal-trace estimates, together with the
coefficient bounds, give the upper estimate in
\eqref{C added general boundary stability}. Given $(j,d,\ell)\in\mathbb Y_C^{\mathrm{comp}}$, choose bounded
extensions $\widetilde d\in H^{1/2}(\partial D)$ and
$\widetilde j\in[H^{1/2}(\partial D)]^2$ of $d$ and $j$,
respectively. Bounded trace right inverses on $D$ and $D_R$ give
a lifting $V_f$ with
\[
 V_f^-|_{\partial D}=\frac12\binom{\widetilde d}{\widetilde d},
 \qquad
 V_f^+|_{\partial D}=V_f^-|_{\partial D}+\widetilde j,
 \qquad
 V_f^+|_{\partial B_R}=0,
\]
and
\[
 \|V_f^+\|_{[H^1(D_R)]^2}+\|V_f^-\|_{[H^1(D)]^2}
 \le C\bigl(\|j\|_{[H^{1/2}(\Gamma_0)]^2}
             +\|d\|_{H^{1/2}(\Gamma)}\bigr).
\]
For any $V_0\in\mathcal V_0^{(C)}$, the field $V=V_f+V_0$
therefore satisfies
\[
 (V^+-V^-)|_{\Gamma_0}=j,\qquad
 (v_L^-+v_R^-)|_\Gamma=d.
\]

To impose the third datum $\ell$, choose $V_0\in\mathcal V_0^{(C)}$
to solve
\[
 a_{z_s}^{(C)}(V_0,\Phi)
 =\ell(\overline{\Phi^+|_{\partial D}},
       \overline{\Phi^-|_{\partial D}})
  -a_{z_s}^{(C)}(V_f,\Phi),
 \qquad \Phi\in\mathcal V_0^{(C)}.
\]
By \eqref{C rotated coercivity} and Lax--Milgram, this equation has
a unique solution. For tests with zero traces on $\partial D$,
the equation gives $a_{z_s}^{(C)}(V,\Phi)=0$. Interior tests yield
the Helmholtz equations, and arbitrary exterior test traces on
$\partial B_R$ give $N_RV^+=\mathcal TV^+$ there. Thus
$V\in\mathcal H_C$.

Given $(\Psi^+,\Psi^-)\in\mathbb T_C$, take
$\Phi\in\mathcal V_0^{(C)}$ with
$\overline{\Phi^\pm|_{\partial D}}=\Psi^\pm$. By
\eqref{C added general Green residual} and the equation for $V_0$,
\[
 \ell_{V,z_s}(\Psi^+,\Psi^-)
 =a_{z_s}^{(C)}(V,\Phi)
 =\ell(\Psi^+,\Psi^-).
\]
Hence $\mathcal B_{C,z_s}^{\mathrm{comp}}V=(j,d,\ell)$.
For injectivity, zero compatible data give $V\in\mathcal V_0^{(C)}$
and $a_{z_s}^{(C)}(V,V)=0$ by \eqref{C added general Green residual}.
Coercivity then gives $V=0$. The lifting estimate for $V_f$ and
the Lax--Milgram estimate for $V_0$ give the lower estimate in
\eqref{C added general boundary stability}.
\end{proof}

\begin{corollary}
\label{thm:C added unconditional MFS}
The boundary images of the elementary MFS pairs satisfy
\[
 \overline{\operatorname{span}
 \{\mathcal B_{C,z_s}^{\mathrm{comp}}E_{A,n}^{C,\pm}:
   A=L,R,\ n\ge1\}}^{\,\mathbb Y_C^{\mathrm{comp}}}
 =\mathbb Y_C^{\mathrm{comp}}.
\]
Every finite subfamily of these images is linearly independent.
The compatible residual minimizer over the first $N$ sources of
each family is unique and converges to the exact crack
solution $U^s$ in $\mathcal H_C$.
For any MFS pair $V_N$,
\begin{equation}
 \|U^s-V_N\|_{\mathcal H_C}
 \le C\|F_C^{\mathrm{comp}}
       -\mathcal B_{C,z_s}^{\mathrm{comp}}V_N\|_{\mathbb Y_C^{\mathrm{comp}}},
 \label{C added residual field estimate}
\end{equation}
so every sequence of MFS pairs with residual tending to zero
converges to $U^s$ in $\mathcal H_C$.
\end{corollary}

\begin{proof}
Lemma~\ref{lem:C added scalar H1 density}, applied independently to the
four scalar components, gives density of the nested finite MFS spans
in $\mathcal H_C$. Proposition~\ref{thm:C added general boundary stability}
and Theorem~\ref{thm:MFS field boundary transfer} then give completeness,
uniqueness of the minimizing field, and convergence. For linear independence, a finite combination of elementary pairs
with zero compatible data vanishes by
Proposition~\ref{thm:C added general boundary stability}.
Integrating the normal derivative of each scalar component around
its poles, as in the proof of
Theorem~\ref{thm:MFS compatible PIM approximation}, shows that
every coefficient is zero.
This also gives uniqueness of the minimizing coefficients.

Since $\mathcal B_{C,z_s}^{\mathrm{comp}}U^s=F_C^{\mathrm{comp}}$,
the residual satisfies $ 
 F_C^{\mathrm{comp}}-\mathcal B_{C,z_s}^{\mathrm{comp}}V_N
 =\mathcal B_{C,z_s}^{\mathrm{comp}}(U^s-V_N)$. 
Its first coordinate is $-(V_N^+-V_N^-)|_{\Gamma_0}$ because
$U^s$ has matching traces there. Applying the stability estimate
\eqref{C added general boundary stability} on $\mathcal H_C$ to
$U^s-V_N$ gives \eqref{C added residual field estimate}.
\end{proof}

\subsection{Adaptive pole selection from the compatible residual}
\label{sec:adaptive-poles}

We now use the compatible residual to choose additional MFS sources.
Fix an obstacle configuration $\mathfrak p\in\{P,I,M\}$ and its
impedance $z_s$. Write $Y=\widehat{\mathbb Y}_{\mathfrak p}$ and
$\mathcal B=\widehat{\mathcal B}_{\mathfrak p,z_s}:X\to Y$.
The trace estimates and forward well-posedness make $\mathcal B$
a bounded isomorphism. For the incident datum $f$ in
\eqref{BV incident data}, set $U^s=\mathcal B^{-1}f$.
We select sources by a greedy projection rule~\cite{BCDDGreedy}.
For $\xi=(A,y)\in\Xi:=\{L,R\}\times D$ put
$\psi_\xi=e_A\Phi_A(\cdot,y)$ and $a_\xi=\mathcal B\psi_\xi$. 
Let $Z_0\subset X$ be any finite-dimensional MFS space. At step $n$,
let $Z_n$ be the sum of $Z_0$ and the span of the source fields
selected in the first $n$ enrichment steps. Let $U_n^s$ minimize the unpenalized continuous least-squares functional $\|f-\mathcal BV\|_Y^2$ over $V\in Z_n$. Let $P_n$ be the orthogonal projection onto $\mathcal B Z_n$ and set
\begin{equation}
 r_n=f-\mathcal B U_n^s=(I-P_n)f,\qquad
 q_{n,\xi}=(I-P_n)a_\xi,\qquad
 \Delta_n(\xi)=
 \frac{|\langle r_n,q_{n,\xi}\rangle_Y|^2}{\|q_{n,\xi}\|_Y^2}.
 \label{eq:greedy-source-score}
\end{equation}
Thus $q_{n,\xi}$ is the part of the candidate's boundary data
orthogonal to the span of the current boundary data. We set $\Delta_n(\xi)=0$ if $q_{n,\xi}=0$.
Since $r_n\perp \mathcal B Z_n$, the numerator also equals
$|\langle r_n,a_\xi\rangle_Y|^2$.

\begin{proposition}
\label{prop:greedy-exact-decrease}
Let $U_{n,\xi}^s$ minimize the same squared residual over
$Z_n+\operatorname{span}\{\psi_\xi\}$. Then
\begin{equation}
 \|f-\mathcal B U_n^s\|_Y^2-\|f-\mathcal B U_{n,\xi}^s\|_Y^2=\Delta_n(\xi).
 \label{eq:greedy-exact-decrease}
\end{equation}
\end{proposition}
\begin{proof}
If $q_{n,\xi}\ne0$, the enlarged boundary space is the orthogonal sum
of $\mathcal B Z_n$ and $\operatorname{span}\{q_{n,\xi}\}$. Its residual is $
 r_n-\frac{\langle r_n,q_{n,\xi}\rangle_Y}{\|q_{n,\xi}\|_Y^2}
                     q_{n,\xi}.
$
The coefficient uses our convention
that the inner product is linear in its first argument.
If $q_{n,\xi}=0$, the space is unchanged.
\end{proof}

\begin{theorem}
\label{thm:greedy-mfs}
Fix $0<\theta<1$. If $r_n\ne0$, choose $\xi_n\in\Xi$ such that
\begin{equation}
 \Delta_n(\xi_n)\ge\theta\sup_{\xi\in\Xi}\Delta_n(\xi),
 \qquad Z_{n+1}=Z_n+\operatorname{span}\{\psi_{\xi_n}\},
 \label{eq:greedy-weak-selection}
\end{equation}
and refit all coefficients. Stop if the residual is zero.
Then the computed fields $U_n^s$ converge to $U^s$ in $X$.
\end{theorem}
\begin{proof}
Every score is at most $\|r_n\|_Y^2$. If all scores vanish,
$r_n$ is orthogonal to every $a_\xi$, whose span is dense in $Y$
by Theorem~\ref{thm:MFS compatible PIM approximation}.
Thus $r_n=0$. Whenever needed, a selection satisfying
\eqref{eq:greedy-weak-selection} therefore exists, even if the
supremum is not attained.

The spaces are nested. Orthogonality gives, for $n\ge m$,
$\|r_m-r_n\|_Y^2=\|r_m\|_Y^2-\|r_n\|_Y^2$.
The residual norms decrease, so $r_n$ converges strongly to a limit
$r_*$. If $r_*\ne0$, density gives a fixed $a_\xi$ with
$\langle r_*,a_\xi\rangle_Y\ne0$. Since
$\|q_{n,\xi}\|_Y\le\|a_\xi\|_Y$, its score stays bounded below
by a positive constant for all sufficiently large $n$.
The selection condition and Proposition~\ref{prop:greedy-exact-decrease}
would force the nonnegative residual energies to decrease by a fixed
positive amount at every later step, a contradiction. Hence $r_n\to0$.
Finally
$\|U^s-U_n^s\|_X\le\|\mathcal B^{-1}\|\|r_n\|_Y\to0$.
If the procedure stops, its last field is already $U^s$.
\end{proof}

For several incidences with independent coefficient vectors and fixed
positive weights $\omega_j$, let $Q$ have one column $q_{n,\xi}$
for each source $\xi$ in the candidate block. For the $j$th incidence
with datum $f_j$, set $r_{n,j}=(I-P_n)f_j$. Let
$P_{\operatorname{ran}Q}$ be the orthogonal projection onto the span
of the columns of $Q$. The decrease in the weighted squared residual
after refitting is
$\sum_j\omega_j\|P_{\operatorname{ran}Q}r_{n,j}\|_Y^2$.
The numerical rule below adds both channels at one location $y$,
so the two columns of $Q$ are $q_{n,(L,y)}$ and $q_{n,(R,y)}$.
Under weak maximization over all source locations, the proof of
Theorem~\ref{thm:greedy-mfs} extends to this rule. A nonzero limiting
residual for any incidence has nonzero correlation with at least
one channel at some location.

The projection formula also applies to sampled least squares with
fixed row weights and zero ridge when the refit is exact. For a fixed finite candidate pool, the trial spaces are contained in the sum of $Z_0$ and the span of the candidate fields. Boundary stability ensures convergence in $X$ whenever the continuous compatible residual tends to zero. In the continuous setting, the residual norm
$\|r_n\|_Y$ and the resulting field-error bound
$\|\mathcal B^{-1}\|\|r_n\|_Y$ decrease monotonically.

\section{Observations and parameter-to-data maps}
\label{sec:setting}

We retain the normalized rows, wave numbers and coefficient bounds of
Section~\ref{sec:formulation}. For inverse identification the nonempty
impedance part is a finite union of regular arcs or closed components,
unless a statement explicitly allows a more general partition.
Incident pairs are entire Helmholtz fields, or are smooth solutions
on a neighbourhood of the whole truncation. 

\subsection{The total-field weak problem}
For an incident pair define the load
\begin{equation}
 \ell_i(\Phi)=\sum_{A=L,R}\gamma_A^{-1}
 \left\langle\partial_{n_R}u_A^i-T_{\gamma_A}u_A^i,
                              \overline{\phi_A}\right\rangle_{\partial B_R}.
 \label{eq:outerload}
\end{equation}
The same physical problem can be written as
\begin{equation}
 U_{z_s}^{\rm tot}\in\mathcal V_0^{(\mathfrak p)},\qquad
 a_{z_s}^{(\mathfrak p)}(U_{z_s}^{\rm tot},\Phi)=\ell_i(\Phi),
                  \quad\Phi\in\mathcal V_0^{(\mathfrak p)}.
 \label{eq:total}
\end{equation}
Here $U_{z_s}^s=U_{z_s}^{\rm tot}-U^i$. The total-field load is
independent of $z_s$. 
For the scattered-field data in \eqref{BV incident data}, write
\begin{equation}
 \widehat F_{z_s}:=-\widehat{\mathcal B}_{\mathfrak p,z_s}U^i,
 \qquad
 \widehat{\mathcal B}_{\mathfrak p,z_s}U_{z_s}^s=\widehat F_{z_s}.
 \label{eq:physical-data}
\end{equation}

\begin{proposition}
\label{prop:forward}
On the outgoing space $X$ of Section~\ref{sec:mfs}, the map
$\widehat{\mathcal B}_{\mathfrak p,z_s}:X\to
\widehat{\mathbb Y}_{\mathfrak p}$ is an isomorphism and satisfies,
uniformly under \eqref{BV admissible bounded coefficient},
\begin{equation}
 C^{-1}\|V\|_X\le
 \|\widehat{\mathcal B}_{\mathfrak p,z_s}V\|_{\widehat{\mathbb Y}_{\mathfrak p}}
                 \le C\|V\|_X .
 \label{eq:Buniform}
\end{equation}
Let $z_s$ and $w_s$ be two coefficients satisfying
\eqref{BV admissible bounded coefficient} on the same fixed partition.
Then
\begin{equation}
\begin{aligned}
 \|\widehat{\mathcal B}_{\mathfrak p,z_s}
       -\widehat{\mathcal B}_{\mathfrak p,w_s}\|
                _{\mathcal L(X,\widehat{\mathbb Y}_{\mathfrak p})}
       &\le C\|z_s-w_s\|_{L^2},\\
 \|U_{z_s}^s-U_{w_s}^s\|_X
       &\le C_i\|z_s-w_s\|_{L^2}
        \le C_i(2z^*\|z_s-w_s\|_{L^1})^{1/2}.
\end{aligned}
\label{eq:coefficient-continuity}
\end{equation}
In the second line of \eqref{eq:coefficient-continuity},
$U_{z_s}^s$ and $U_{w_s}^s$ are the scattered fields corresponding
to the same incident field $U^i$.
\end{proposition}
\begin{proof}
Write $(d,\rho,\sigma)=\widehat{\mathcal B}_{\mathfrak p,z_s}V$.
The trace theorem, Lemma~\ref{lem:normaltrace}, and the bounds on
$z_s$ and $z_s^{-1}$ control the three rows in
\eqref{normalized obstacle conditions}. With the product norm of
\eqref{MFS compatible PIM exact data}, this gives
\[
 \|\widehat{\mathcal B}_{\mathfrak p,z_s}V\|_{\widehat{\mathbb Y}_{\mathfrak p}}^2
 =\|d\|_{H^{1/2}(\Gamma_P^{(\mathfrak p)})}^2
  +\|\rho\|_{H^{-1/2}(\partial D)}^2
  +\|\sigma\|_{\mathbb T_{\mathfrak p}'}^2
 \le C^2\|V\|_X^2.
\]
This proves the upper bound in \eqref{eq:Buniform}.
For every $\widehat F\in\widehat{\mathbb Y}_{\mathfrak p}$,
Theorem~\ref{thm:BV bounded wellposedness} gives a solution $U\in X$
with $\widehat{\mathcal B}_{\mathfrak p,z_s}U=\widehat F$,
so the boundary map is surjective.
Applying \eqref{common stability estimate PIM} to $V$ with datum
$\widehat{\mathcal B}_{\mathfrak p,z_s}V$ gives the lower bound in
\eqref{eq:Buniform}, which implies injectivity and boundedness of
the inverse. Thus $\widehat{\mathcal B}_{\mathfrak p,z_s}$ is an
isomorphism.

For the operator difference, apply both maps to the same $V\in X$.
Only the impedance terms in \eqref{normalized obstacle conditions}
remain. H\"older's inequality with exponents $2,4,4$, the trace
embedding into $L^4(\partial D)$, and
$|z_s^{-1}-w_s^{-1}|\le z_*^{-2}|z_s-w_s|$ give
\[
 \|(\widehat{\mathcal B}_{\mathfrak p,z_s}
    -\widehat{\mathcal B}_{\mathfrak p,w_s})V\|_{\widehat{\mathbb Y}_{\mathfrak p}}
 \le C\|z_s-w_s\|_{L^2}\|V\|_X.
\]
Taking the supremum over $\|V\|_X=1$ gives the operator bound in
\eqref{eq:coefficient-continuity}. For the same incident field,
\eqref{BV uniform difference estimate} with $q=2$ and the bounds on the incident data and on their difference in the proof of
Proposition~\ref{thm:BV uniform stability} give the $L^2$ field bound.
The final inequality follows from \eqref{BV L1 to L2 estimate}
with $q=2$.
\end{proof}

\begin{remark}
For every fixed $1<q<\infty$, the operator difference and, for a
fixed incident field $U^i$, the scattered-field difference in
\eqref{eq:coefficient-continuity} are bounded by
$C_q\|z_s-w_s\|_{L^q}$ and $C_{i,q}\|z_s-w_s\|_{L^q}$, respectively.
In particular, Proposition~\ref{thm:BV uniform stability} gives
the field bound $C_{i,\theta}\|z_s-w_s\|_{L^1}^\theta$ for every
fixed $\theta\in(0,1)$.
\end{remark}

\subsection{Separated observations}
Let $\partial B_R$ be the truncation circle. For observations on a
receiver circle $\partial B_{R_{\rm obs}}$, take $R_{\rm obs}>R$.
For $V\in[H^1(D_R)]^2$, continue its Dirichlet trace on $\partial B_R$
as an outgoing Helmholtz pair outside $B_R$ and observe the resulting
field. This defines a bounded linear map
\begin{equation}
 \mathcal O:[H^1(D_R)]^2\longrightarrow\mathcal Y_{\rm obs},
 \qquad \mathcal F(z_s):=\mathcal O U_{z_s}^s .
 \label{eq:observations}
\end{equation}
The Hilbert space $\mathcal Y_{\rm obs}$ depends on the observation.
For the two Dirichlet traces on the receiver circle, take
$\mathcal Y_{\rm obs}=[L^2(\partial B_{R_{\rm obs}})]^2$.
For point observations at $m$ receiver locations $x_1,\ldots,x_m$
outside $\overline{B_R}$, take $\mathcal Y_{\rm obs}=\mathbb C^{2m}$,
with one value for each field component at each location.
For far-field observations, define the coefficients by
\[
 u_A^s(r\hat x)=\frac{e^{i\gamma_A r}}{\sqrt r}
 \big((u_A^s)^\infty(\hat x)+O(r^{-1})\big),
 \qquad r\to\infty,
\]
uniformly in $\hat x\in S^1$, and take
$\mathcal Y_{\rm obs}=[L^2(S^1_{\hat x})]^2$.
The exterior Green representation and the trace estimates
ensure boundedness of the far-field map into $[C(S^1)]^2$.
On $X$, the outgoing continuation agrees with the physical field
outside $B_R$. 

For the inverse problem with a fixed finite set of incident waves,
the combined data space is the Hilbert product of the observation
spaces, with one factor per incident wave containing all the
scattered-field measurements for that wave.

For full far-field data, use the pure-channel incident fields
$U^{i;B,d}(x)=e_Be^{i\gamma_B d\cdot x}$,
$B\in\{L,R\}$, $d\in S^1$, with $e_B$ as in
\eqref{MFS fundamental solutions}. For each incident channel $B$ and
direction $d$, observe the scattered far-field coefficient
$(u_{A,z_s}^s)^\infty(\hat x;B,d)$ in each outgoing channel $A=L,R$.
The resulting data belong to
\begin{equation}
 \mathcal Y_{\rm full}
 =\prod_{A,B=L,R}L^2(S^1_{\hat x}\times S^1_d).
 \label{eq:fullY}
\end{equation}
We use counting measure on the channel indices and normalized
arclength in $d$. The incident fields depend continuously on $d$
in local Sobolev norms, and the forward estimates are uniform over
the compact incidence family. The compactness arguments below thus
apply jointly in $(z_s,B,d)$, and the field, observation, and derivative estimates extend to the integrated norms. Continuity of the far
fields in $(\hat x,d)$ implies that equality in $\mathcal Y_{\rm full}$
gives equality for every pair of directions.

For the same full incidence family, the uniqueness results in
Section~\ref{sec:inverse-uniqueness} also hold when both scattered
Dirichlet traces are observed on an entire enclosing circle.

\section{Inverse uniqueness for mixed obstacles and variable impedance}
\label{sec:inverse-uniqueness}

Consider two obstacle configurations, indexed by $j=1,2$, at the
same frequency and in the same exterior medium. Each consists of
an obstacle $D_j$, its PEC--impedance partition, and its impedance
$z_{s,j}$. The wave numbers satisfy \eqref{complex wave numbers},
and the impedances satisfy \eqref{BV admissible bounded coefficient}
on their respective impedance parts.

For the incident field $U^{i;B,d}(x)=e_Be^{i\gamma_B d\cdot x}$,
with $B\in\{L,R\}$ and $d\in S^1$, denote the scattered far-field
coefficient in channel $A$ for configuration $j$ by
$(u_{j,A}^s)^\infty(\hat x;B,d)$. Equality of the full far-field data
in \eqref{eq:fullY} is equivalent to
\begin{equation}
 (u_{1,A}^s)^\infty(\hat x;B,d)
 = (u_{2,A}^s)^\infty(\hat x;B,d),
 \qquad A,B\in\{L,R\},\quad \hat x,d\in S^1.
 \label{inv:fulldata}
\end{equation}

For a known obstacle, we first prove uniqueness of the PEC--impedance
partition and then use density of total traces to prove uniqueness
of the impedance. We next use point-source continuation to prove
uniqueness of the obstacle itself for bounded Lipschitz obstacles
with connected exteriors.

\begin{lemma}
\label{inv:cauchy}
Equality in \eqref{inv:fulldata} gives equality of the scattered fields
in the unbounded component of the common exterior. If a Helmholtz
component has local $H^1$ regularity up to a relatively open
Lipschitz boundary arc and has zero Dirichlet and weak normal traces
there, it vanishes in the connected exterior.
\end{lemma}

\begin{proof}
Fix an incidence $(B,d)$ and a channel $A$, and set
$w_A=u_{1,A}^s-u_{2,A}^s$. By \eqref{inv:fulldata}, $w_A^\infty=0$.
Choose $R_0$ so that $B_{R_0}$ contains both obstacles. For $r>R_0$,
the $n$th angular Fourier coefficient $w_{A,n}(r)$ of the outgoing
field is a multiple of $H_{|n|}^{(1)}(\gamma_A r)$. The Hankel
asymptotic determines this multiple from the $n$th Fourier
coefficient of $w_A^\infty$:
\[
 w_{A,n}(r)=
 \sqrt{\frac{\pi\gamma_A}{2}}\,
 e^{i(\pi|n|/2+\pi/4)}H_{|n|}^{(1)}(\gamma_A r)\,
 \frac{1}{2\pi}\int_0^{2\pi}
 w_A^\infty(\cos\theta,\sin\theta)e^{-in\theta}\,d\theta=0 .
\]
Thus all angular Fourier coefficients of $w_A(r,\cdot)$ vanish
for every $r>R_0$. Hence $w_A=0$ outside $\overline{B_{R_0}}$ and,
by unique continuation, in the unbounded component of the common
exterior. 

For the second assertion, let $E$ be the connected exterior and
choose a small connected coordinate neighbourhood $Q$ of a point
on the arc, with $Q\cap\partial E$ contained in that arc. Extend
$u$ by zero from $Q\cap E$ to $Q$, and denote the extension by
$\widetilde u$. Since the Dirichlet trace of $u$ vanishes on
$Q\cap\partial E$, we have $\widetilde u\in H^1(Q)$. For every $\varphi\in C_c^\infty(Q)$, Green's identity gives
\[
 \int_Q\bigl(\nabla\widetilde u\cdot\nabla\overline\varphi
       -\gamma_A^2\widetilde u\,\overline\varphi\bigr)\,dx
 =
 \int_{Q\cap E}\bigl(\nabla u\cdot\nabla\overline\varphi
       -\gamma_A^2u\,\overline\varphi\bigr)\,dx
 =0.
\]
The last equality follows because $\varphi$ vanishes near $\partial Q$
and the weak normal trace of $u$ vanishes on $Q\cap\partial E$.
Thus $\widetilde u$ solves the Helmholtz equation in $Q$. It vanishes
on the interior side of the arc, so unique continuation gives
$\widetilde u=0$ in $Q$. Applying unique continuation in $E$
then gives $u=0$ throughout $E$.
\end{proof}

\begin{lemma}
\label{inv:totaltracedensity}
Fix a mixed obstacle and an impedance $z_s$ satisfying
\eqref{BV admissible bounded coefficient}. Then
\begin{equation}
 \overline{\operatorname{span}
 \left\{U_{z_s}^{\rm tot;B,d}|_{\Gamma_I^{(\mathfrak p)}}:
          B=L,R,\ d\in S^1\right\}}
 ^{\,[L^2(\Gamma_I^{(\mathfrak p)})]^2}
 = [L^2(\Gamma_I^{(\mathfrak p)})]^2.
 \label{inv:totaltraces}
\end{equation}
\end{lemma}
\begin{proof}
In \eqref{common sesquilinear form PIM}, taking $\Phi=\overline U$
with $V$ in the first slot gives an expression bilinear in $V$ and
$U$. Its volume and impedance terms are symmetric in $V$ and $U$
because their matrices, including $SB=i\Lambda_s$, are symmetric
under transposition. On the outer circle, the bilinear pairing
couples Fourier modes $n$ and $-n$. Since the DtN multiplier
satisfies $t_n=t_{-n}$, we have
$\langle T_{\gamma_A}v_A,u_A\rangle_{\partial B_R}
 =\langle T_{\gamma_A}u_A,v_A\rangle_{\partial B_R}$
in each channel. Thus the form satisfies the bilinear reciprocity
identity
$a_{z_s}^{(\mathfrak p)}(V,\overline U)
 =a_{z_s}^{(\mathfrak p)}(U,\overline V)$.

Let $g\in[L^2(\Gamma_I^{(\mathfrak p)})]^2$ annihilate all the traces
in \eqref{inv:totaltraces} under the bilinear pairing.
The trace theorem and the rotated coercivity estimate
\eqref{common complex coercivity PIM} give, by Lax--Milgram,
a unique $V\in\mathcal V_0^{(\mathfrak p)}$ satisfying
\begin{equation}
 a_{z_s}^{(\mathfrak p)}(V,\Phi)
       =\int_{\Gamma_I^{(\mathfrak p)}}g\cdot\overline\Phi\,ds,
                  \qquad\Phi\in\mathcal V_0^{(\mathfrak p)}.
 \label{inv:annihilatorsolve}
\end{equation}
Interior tests give the Helmholtz equations, and tests with zero
trace on $\partial D$ give the DtN condition on $\partial B_R$.
Thus $V$ extends to an outgoing Helmholtz pair. Testing with
$\overline{U_{z_s}^{\rm tot;B,d}}$, using the reciprocity identity and the total-field weak equation \eqref{eq:total} yields
\begin{equation}
 0=\int_{\Gamma_I^{(\mathfrak p)}}g\cdot
                         U_{z_s}^{\rm tot;B,d}\,ds
     =\ell_i^{B,d}(\overline V).
 \label{inv:reciprocalzero}
\end{equation}
For the pure channel $B$, the load \eqref{eq:outerload} and
DtN transpose symmetry give
\begin{equation}
 \ell_i^{B,d}(\overline V)
  =\gamma_B^{-1}\int_{\partial B_R}
       \left(\partial_{n_R}e^{i\gamma_Bd\cdot x}\,v_B
                    -e^{i\gamma_Bd\cdot x}\partial_{n_R}v_B\right)ds
  =\gamma_B^{-1}\zeta_B^{-1}v_B^\infty(-d),
 \label{inv:farfieldpair}
\end{equation}
where $\zeta_B=e^{i\pi/4}/\sqrt{8\pi\gamma_B}$, with the principal
square root.
The last equality follows from the exterior Green representation
at $\hat x=-d$.
Since \eqref{inv:reciprocalzero} holds for both channels and every
$d\in S^1$, \eqref{inv:farfieldpair} gives $v_B^\infty=0$ on $S^1$
for $B=L,R$. The zero-far-field argument in the proof of Lemma~\ref{inv:cauchy}
gives $V=0$. Consequently, \eqref{inv:annihilatorsolve} shows that $g$ is
orthogonal to the traces on $\Gamma_I^{(\mathfrak p)}$ of all tests
in $\mathcal V_0^{(\mathfrak p)}$. These traces are dense in
$[L^2(\Gamma_I^{(\mathfrak p)})]^2$, since every smooth vector function
compactly supported on $\Gamma_I^{(\mathfrak p)}$ can be extended
by zero to $\partial D$ and lifted to such a test. Hence $g=0$,
and Hahn--Banach gives \eqref{inv:totaltraces}.
\end{proof}

\begin{theorem}
\label{inv:knownD}
Let the support $D$ be known and Lipschitz with connected exterior.
For each candidate assume the canonical relatively open partition
in \eqref{mixed junction measure}: its omitted set is precisely the intersection
of the two relative closures and has zero arclength.
Let $z_{s,1}$ and $z_{s,2}$ satisfy
\eqref{BV admissible bounded coefficient} on their respective
impedance parts. If \eqref{inv:fulldata} holds,
then
\begin{equation}
 \Gamma_{P,1}=\Gamma_{P,2},\qquad
 \Gamma_{I,1}=\Gamma_{I,2},\qquad
 z_{s,1}=z_{s,2}\quad\hbox{a.e. on the common impedance part}.
 \label{inv:knownDconclusion}
\end{equation}
\end{theorem}
\begin{proof}
By Lemma~\ref{inv:cauchy}, the scattered fields coincide, and so
do the total fields for the same incidence. In a canonical
partition, each part is the complement in $\partial D$ of the
closure of the other. If the partitions differ, after relabelling
there is a point in
$\Gamma_{P,1}\setminus\Gamma_{P,2}\subset\overline{\Gamma_{I,2}}$.
Since $\Gamma_{P,1}$ is relatively open, the intersection
$\Gamma_{P,1}\cap\Gamma_{I,2}$ contains a nonempty open arc.
On this arc the common total field satisfies both PEC and
impedance conditions, with $z_s=z_{s,2}$:
\begin{equation*}
 u_\Sigma=0,\quad q_\Delta=0,\qquad
 q_\Delta+i z_su_\Delta=0,\quad
 q_\Sigma+i z_s^{-1}u_\Sigma=0 .
\end{equation*}
The impedance conditions then give $q_\Sigma=0$ and $z_su_\Delta=0$.
Positivity of $z_s$ yields $u_\Delta=0$ almost everywhere. Hence
both components have zero Dirichlet and weak normal traces on the arc.
By Lemma~\ref{inv:cauchy}, the total field vanishes in the exterior
for every prescribed incidence. To obtain a contradiction, it suffices
to take one pure-channel plane wave $U^{i;B,d}$. For this incidence,
the scattered field would then be the
negative of the incident wave and would grow exponentially along
the backward ray $x=-rd$, where $|e^{-i\gamma_Br}|=e^{b_Br}$.
This contradicts outgoing decay, so the partitions coincide.

On the common impedance part subtract the first normalized natural
condition for the common total field:
\begin{equation}
 (z_{s,1}-z_{s,2})u_\Delta^{\rm tot;B,d}=0
                   \quad\hbox{a.e.},\qquad B=L,R,\ d\in S^1.
 \label{inv:coefficientdifference}
\end{equation}
The multiplication map
$(f_L,f_R)\mapsto(z_{s,1}-z_{s,2})(f_L-f_R)$ is bounded on
$[L^2(\Gamma_I)]^2$. It vanishes on the dense trace span of
Lemma~\ref{inv:totaltracedensity}, hence on the whole space.
Taking $f_L=1,f_R=0$ proves equality of the coefficients a.e.
\end{proof}

\begin{corollary}
\label{inv:oneincidence}
Let $D$ be as in Theorem~\ref{inv:knownD} and let
$\overline D\subset B_{R_{\rm obs}}$. For $j=1,2$, let
$(\Gamma_{P,j},\Gamma_{I,j})$ be canonical partitions of $\partial D$
and let $z_{s,j}$ satisfy \eqref{BV admissible bounded coefficient}
on $\Gamma_{I,j}$. Fix $B\in\{L,R\}$ and $d\in S^1$. If
\[
 U_1^s(\cdot;B,d)|_{\partial B_{R_{\rm obs}}}
 =U_2^s(\cdot;B,d)|_{\partial B_{R_{\rm obs}}},
\]
then $\Gamma_{P,1}=\Gamma_{P,2}$ and $\Gamma_{I,1}=\Gamma_{I,2}$.
No relation between $z_{s,1}$ and $z_{s,2}$ is assumed.
\end{corollary}
\begin{proof}
Set $W=U_1^s(\cdot;B,d)-U_2^s(\cdot;B,d)$. Each component of $W$ is
an outgoing solution in $\mathbb R^2\setminus\overline{B_{R_{\rm obs}}}$
with zero Dirichlet trace on $\partial B_{R_{\rm obs}}$. By
\eqref{complex wave numbers}, the energy identity used in the proof of
Lemma~\ref{lem:C added scalar H1 density} gives $W=0$ there. Unique
continuation in the connected set $\mathbb R^2\setminus\overline D$
gives $W=0$ up to $\partial D$. The two total fields for the incidence
$U^{i;B,d}$ therefore coincide. The first part of the proof of
Theorem~\ref{inv:knownD} uses this single incidence and gives
$\Gamma_{P,1}=\Gamma_{P,2}$, hence $\Gamma_{I,1}=\Gamma_{I,2}$.
\end{proof}

\subsection{Support uniqueness by point-source continuation}
The singular-source principle is classical in obstacle uniqueness
\cite{KirschKress1993}. Partially coated scalar obstacles were studied
in \cite{CCM2001}. We include the proof for the coupled chiral laws,
unknown bounded impedance and fixed absorbing wave numbers. 
\label{inv:singularroute}

\begin{lemma}
\label{inv:pointsources}
Suppose the two configurations have identical scattered far-field
data for all pure-channel plane-wave incidences, as in
\eqref{inv:fulldata}. Let $G$ be the unbounded component of the
common exterior. For any source point $y\in G$, consider the
incident field $U_y^i(x)=e_L\Phi_L(x,y)$. For $j=1,2$, let
$U_j^s(\cdot;y)$ be the outgoing scattered field defined by the
normalized incident boundary datum for configuration $j$. Then
\[
\begin{aligned}
 (u_{1,A}^s)^\infty(\hat x;y)
   &=(u_{2,A}^s)^\infty(\hat x;y),
   && A=L,R,\quad \hat x\in S^1,\\
 U_1^s(x;y)&=U_2^s(x;y),
   && x\in G.
\end{aligned}
\]
\end{lemma}
\begin{proof}
Choose $R$ so that $B_R$ contains both obstacles. For $|y|>R$,
the Fourier--Bessel expansion of $\Phi_L(\cdot,y)$ converges in
$C^1(\overline{B_R})$. With $x=r(\cos\theta,\sin\theta)$, each mode
is a superposition of plane waves by
\begin{equation}
 \frac1{2\pi}\int_0^{2\pi}
 e^{i\gamma_L r\cos(\theta-\varphi)}e^{in\varphi}\,d\varphi
 =i^nJ_n(\gamma_Lr)e^{in\theta},\qquad n\in\mathbb Z,
 \label{inv:planemode}
\end{equation}
where $J_n$ is the Bessel function of the first kind. This identity
follows from the Bessel generating function
\cite[Eq.~10.12.1]{RefDLMF}, valid for complex arguments.
Truncating the Fourier--Bessel expansion and approximating the
integrals for the retained modes by Riemann sums, we can approximate
the point-source incident field by finite sums of pure-$L$ plane waves,
uniformly on $\overline{B_R}$ together with its first $x$ derivatives.
By \eqref{inv:fulldata} and linearity, each finite sum gives the same
scattered far fields for the two configurations. The convergence of
the incident fields and their derivatives implies convergence of the
boundary data. By continuity of the forward and far-field maps, the
point-source far fields therefore agree for $|y|>R$.

To extend this equality to all source points $y\in G$, fix an
observation direction $\hat x$ and a channel $A$. The incident
boundary data are smooth in $y$ and satisfy the Helmholtz equation
with wave number $\gamma_L$, since the source kernel satisfies
this equation away from its pole and the boundary rows act in $x$.
By forward well-posedness and Green's representation on the outer
circle, the far field at $\hat x$ is a bounded linear functional
of these data. Hence
\[
 (\Delta_y+\gamma_L^2)(u_{j,A}^s)^\infty(\hat x;y)=0,
 \qquad y\in G,\quad j=1,2.
\]
Unique continuation in $y$ extends the equality from $|y|>R$ to
all of $G$. For each fixed $y$, the far-field continuation
argument of Lemma~\ref{inv:cauchy} then gives equality of the
scattered fields in $G$.
\end{proof}

\begin{lemma}
\label{inv:exposed}
Let $D_1,D_2$ be bounded Lipschitz domains with connected exteriors,
and let $G$ be the unbounded component of their common exterior.
If $D_1\ne D_2$, there is a nonempty relatively open arc on the
boundary of one obstacle, disjoint from the closure of the other,
whose local exterior side lies in $G$. If the junction set on
that boundary has zero arclength, the arc contains a smaller open arc lying entirely in the PEC or impedance part.
\end{lemma}
\begin{proof}
Let $E_j=\mathbb R^2\setminus\overline{D_j}$ be the exterior of
$D_j$. The boundary of $G$ is contained in
$\partial D_1\cup\partial D_2$. If it were contained in
$\partial D_1\cap\partial D_2$, then $G$ would be both relatively
open and closed in each connected exterior $E_j$. Thus
$G=E_1=E_2$. Since Lipschitz domains are the interiors of their
closures, this would give $D_1=D_2$.

Consequently, $\partial G$ contains a point on exactly one of the
two obstacle boundaries. Since $\partial G$ is disjoint from
$D_1\cup D_2$, this point lies outside the closure of the other
obstacle. Consider the case
$p\in\partial G\cap(\partial D_1\setminus\overline{D_2})$.
By the local Lipschitz description of $\partial D_1$, there is
a rectangular neighbourhood $Q$ of $p$, disjoint from
$\overline{D_2}$, such that $Q\cap E_1$ is connected and
$Q\cap\partial D_1$ is a relatively open arc. Since
$p\in\partial G$, the set $Q\cap E_1$ meets $G$. Moreover,
$Q\cap E_1\subset E_1\cap E_2$, so its connectedness implies
$Q\cap E_1\subset G$. Thus $Q\cap\partial D_1$ is the required arc.

If the junction set has zero arclength, the arc meets a relatively
open PEC or impedance part and can be shrunk to lie entirely in
that part. The case with the boundary point on $\partial D_2$
follows by interchanging the indices $1$ and $2$.
\end{proof}

\begin{lemma}
\label{inv:logsource}
Let $p$ lie on the Lipschitz boundary of $D_1$. Let the source point
$y_\delta$ approach $p$ along the axis of a local exterior cone,
with $|y_\delta-p|=\delta$. Choose a fixed cutoff
$\eta\in C_c^\infty(\mathbb R^2)$ supported near $p$ and equal to
$1$ in a neighbourhood of $p$. Set
$f_\delta(x)=\eta(x)\Phi_L(x,y_\delta)$ in $D_1$. Then, for all
sufficiently small $\delta>0$, there are constants $c,C>0$
independent of $\delta$ such that
\begin{equation}
\begin{aligned}
 \|\nabla f_\delta\|_{L^2(D_1)}^2
   &\ge c\log(1/\delta)-C,\qquad
 \|f_\delta\|_{L^2(D_1)}+\|f_\delta\|_{L^2(\partial D_1)}
   +\|(\Delta+\gamma_L^2)f_\delta\|_{L^2(D_1)}
   &\le C.
\end{aligned}
\label{inv:logsourcebounds}
\end{equation}
\end{lemma}
\begin{proof}
The Hankel estimates
\cite[Eqs.~10.6.3, 10.7.2 and 10.7.7]{RefDLMF} give
\[
 |\Phi_L(x,y_\delta)|\le C(1+|\log r|),
 \qquad
 |\nabla_x\Phi_L(x,y_\delta)|\ge \frac{c}{r},
\]
where $r=|x-y_\delta|$ is sufficiently small. Since $\eta=1$ near $p$, we have $\nabla f_\delta=\nabla_x\Phi_L(\cdot,y_\delta)$ in a fixed
interior cone at $p$ truncated at a sufficiently small radius
$r_0$. For $x$ in this cone with $t=|x-p|>2\delta$, the triangle
inequality gives $|x-y_\delta|\le t+\delta\le 3t/2$. Integrating
the gradient bound in polar coordinates about $p$ yields
\[
 \|\nabla f_\delta\|_{L^2(D_1)}^2
 \ge c\int_{2\delta}^{r_0}\frac{dt}{t}
 \ge c\log(1/\delta)-C.
\]
The volume $L^2$ bound follows from square integrability of the
logarithm on a disk of fixed radius centred at $y_\delta$. For the boundary bound, let $x(s)$ be a Lipschitz graph parametrization with
$x(0)=p$. The exterior cone gives $|x(s)-y_\delta|\ge c\delta$.
Since $|x(s)-p|\asymp |s|$, the triangle inequality then gives
$|x(s)-y_\delta|\asymp |s|+\delta$. Since the arclength element is bounded by a constant times $ds$,
the boundary bound follows from the uniform $L^1$ bound of
$(1+|\log(|s|+\delta)|)^2$ on a fixed interval. Away from $p$,
the kernel is uniformly bounded. Finally, the source point lies outside $\overline{D_1}$, so
\[
 (\Delta+\gamma_L^2)f_\delta(x)
 =(\Delta\eta)(x)\Phi_L(x,y_\delta)
   +2\nabla\eta(x)\cdot\nabla_x\Phi_L(x,y_\delta),
 \qquad x\in D_1.
\]
Both terms are uniformly bounded in $L^2(D_1)$ because the
derivatives of $\eta$ are supported away from $p$.
\end{proof}

\begin{theorem}
\label{inv:support}
Let $D_1,D_2$ be bounded connected Lipschitz domains with connected
exteriors and canonical mixed partitions satisfying
\eqref{mixed junction measure}. Let $z_{s,1}$ and $z_{s,2}$ satisfy
\eqref{BV admissible bounded coefficient} on their respective
impedance parts. Under \eqref{complex wave numbers},
equality of the full far-field data in \eqref{inv:fulldata}
implies $D_1=D_2$. Then, by Theorem~\ref{inv:knownD}, the partitions and impedances also coincide.
\end{theorem}
\begin{proof}
Suppose $D_1\ne D_2$. By Lemma~\ref{inv:exposed}, one obstacle has
an exposed arc of a single boundary type. Denote that obstacle by
$D_1$, take a point $p$ on this arc, and let the source points
$y_\delta\in G$ approach $p$ as in Lemma~\ref{inv:logsource}.
Choose the cutoff $\eta$ supported in a graph box about $p$ that
is disjoint from $\overline{D_2}$ and meets $\partial D_1$ only
on the exposed arc.

For the incident field $e_L\Phi_L(\cdot,y_\delta)$, the boundary
data on $\partial D_2$ are uniformly bounded because the source
stays away from $\overline{D_2}$. Denote the scattered field for
$D_2$ by $U_\delta^s$. Theorem~\ref{thm:BV bounded wellposedness}
and interior elliptic estimates give
\[
 \|U_\delta^s\|_{C^2(\operatorname{supp}\eta)}\le C.
\]
By Lemma~\ref{inv:pointsources}, the scattered fields coincide
on the exterior side of the exposed arc. Thus $U_\delta^s$ gives
both scattered traces there, with the normal taken outward from
$D_1$.

If the arc is PEC, the Dirichlet condition on the arc gives
\[
 v_\delta:=f_\delta+\eta u_{\Sigma,\delta}^s,
 \qquad v_\delta|_{\partial D_1}=0.
\]
The trace vanishes on the whole boundary because $\eta$ vanishes
off the arc.

If the arc is impedance, set $v_\delta=f_\delta$. The first
impedance condition on the arc gives
\begin{equation}
 \gamma_L^{-1}\partial_n\Phi_L(\cdot,y_\delta)
 +q_{\Delta,\delta}^s
 +iz_s\bigl(\Phi_L(\cdot,y_\delta)+u_{\Delta,\delta}^s\bigr)=0.
 \label{inv:Robinblowup}
\end{equation}
After multiplication by $\eta$, the scattered terms are
uniformly bounded in $L^2$, and the incident impedance term is
bounded by \eqref{inv:logsourcebounds}. Thus
$\eta\partial_n\Phi_L(\cdot,y_\delta)$ is uniformly bounded in
$L^2(\partial D_1)$. The product rule gives
\[
 \partial_n v_\delta
 =\eta\partial_n\Phi_L(\cdot,y_\delta)
  +(\partial_n\eta)\Phi_L(\cdot,y_\delta).
\]
The second term is bounded because $\partial_n\eta$ is supported
away from $p$. Hence $\|\partial_n v_\delta\|_{L^2(\partial D_1)}
\le C$.

In both cases, \eqref{inv:logsourcebounds} and the uniform
$C^2$ bound on the scattered field give
\[
 \|v_\delta-f_\delta\|_{H^1(D_1)}
 +\|v_\delta\|_{L^2(D_1)}
 +\|(\Delta+\gamma_L^2)v_\delta\|_{L^2(D_1)}
 \le C.
\]
Green's identity yields
\[
 \|\nabla v_\delta\|_{L^2(D_1)}^2
 =\gamma_L^2\|v_\delta\|_{L^2(D_1)}^2
  +\langle\partial_n v_\delta,\overline{v_\delta}\rangle_{\partial D_1}
  -\int_{D_1}(\Delta+\gamma_L^2)v_\delta\,\overline{v_\delta}\,dx.
\]
The boundary term vanishes in the PEC case. In the impedance
case it is bounded by the $L^2(\partial D_1)$ bounds on
$\partial_n v_\delta$ and $v_\delta=f_\delta$. Thus
$\|\nabla v_\delta\|_{L^2(D_1)}$ is uniformly bounded, and so is
$\|\nabla f_\delta\|_{L^2(D_1)}$. This contradicts
\eqref{inv:logsourcebounds}. Therefore $D_1=D_2$, and
Theorem~\ref{inv:knownD} completes the proof.
\end{proof}

\begin{corollary}
Let $\partial B_{R_{\rm obs}}$ be a known circle strictly enclosing
both obstacles. The conclusion of Theorem~\ref{inv:support} remains
valid if the far-field equality \eqref{inv:fulldata} is replaced by
equality of the scattered Dirichlet traces on this circle for every
pure-channel plane-wave incidence, that is,
\[
 U_1^s(\cdot;B,d)|_{\partial B_{R_{\rm obs}}}
 = U_2^s(\cdot;B,d)|_{\partial B_{R_{\rm obs}}},
 \qquad B=L,R,\quad d\in S^1.
\]
\end{corollary}
\begin{proof}
For each incidence, the uniqueness of the outgoing exterior Dirichlet
problem gives equality of the scattered fields outside the
observation circle. Their far fields therefore coincide, so
\eqref{inv:fulldata} holds and Theorem~\ref{inv:support} applies. Thus $D_1=D_2$ and their partitions and their impedances also coincide.
\end{proof}

\section{Approximation of a BV impedance}
\label{sec:BVimp}

The forward and MFS results above require only
\eqref{BV admissible bounded coefficient}. In this section the obstacle
and its partition are fixed, and the impedance part is a finite union of
regular relatively open arcs or closed boundary components. We impose BV
regularity to estimate the error of a piecewise constant coefficient.
Variation is taken in arclength on each component, periodically on a
closed component, and summed over components. No variation across a
perfectly conducting part is included. Set \begin{equation}
 BV(\Gamma_I^{(\mathfrak p)})
 =\{v\in L^1(\Gamma_I^{(\mathfrak p)}):\operatorname{TV}(v)<\infty\}.
 \label{BV impedance space}
\end{equation}

\begin{lemma}
\label{lem:BV cell averages}
Let $z_s$ satisfy \eqref{BV admissible bounded coefficient} and belong to
$BV(\Gamma_I^{(\mathfrak p)})$. Partition each impedance component into
arclength cells $J$ of length at most $h$, and set
\begin{equation}
 z_{s,h}|_J=\frac1{|J|}\int_J z_s(s)\,ds.
 \label{BV cell average definition}
\end{equation}
Then $z_*\le z_{s,h}\le z^*$ almost everywhere,
$\operatorname{TV}(z_{s,h})\le\operatorname{TV}(z_s)$, and
\begin{equation}
 \|z_s-z_{s,h}\|_{L^1}\le h\operatorname{TV}(z_s),\qquad
 \|z_s-z_{s,h}\|_{L^2}
       \le\big(2z^*h\operatorname{TV}(z_s)\big)^{1/2}.
 \label{BV cell L2 error}
\end{equation}
Moreover $z_{s,h}\to z_s$ strictly in BV: it converges in $L^1$ and
$\operatorname{TV}(z_{s,h})\to\operatorname{TV}(z_s)$ as $h\to0$.

For fixed compatible data $\widehat F$ and every fixed $\theta\in(0,1)$,
\begin{equation}
 \|U_{z_s}^{s,(\mathfrak p)}(\widehat F)
        -U_{z_{s,h}}^{s,(\mathfrak p)}(\widehat F)\|_{[H^1(D_R)]^2}
 \le C_\theta\big(h\operatorname{TV}(z_s)\big)^\theta
                              \|\widehat F\|_{\widehat{\mathbb Y}_{\mathfrak p}}.
 \label{BV cell field error}
\end{equation}
For a fixed incident field $U^i$, let $\widehat F_{z_s}$ and
$\widehat F_{z_{s,h}}$ be the corresponding compatible data in
\eqref{BV incident data}, which may differ. Then
\[
 \|U_{z_s}^{s,(\mathfrak p)}(\widehat F_{z_s})
       -U_{z_{s,h}}^{s,(\mathfrak p)}(\widehat F_{z_{s,h}})\|_{[H^1(D_R)]^2}
 \le C_{i,\theta}\big(h\operatorname{TV}(z_s)\big)^\theta,
\]
where $C_{i,\theta}$ may depend on $U^i$ and $\theta$.
The constants $C_\theta$ and $C_{i,\theta}$ are independent of
the total variation of $z_s$ and the number of its jumps.
\end{lemma}
\begin{proof}
Cell averages preserve the bounds.
On an impedance component $\Upsilon$, let $J_1,\ldots,J_m$ be
the cells in arclength order and $m_k$ the average of $z_s$ on $J_k$.
Choose one point $s_k$ uniformly in each $J_k$, and let $\mathbb E$
denote averaging over these choices. On an open component,
\[
 \operatorname{TV}(z_{s,h}|_\Upsilon)
 = \sum_{k=1}^{m-1}|m_{k+1}-m_k|
 \le \mathbb E\!\left[\sum_{k=1}^{m-1}
       |z_s(s_{k+1})-z_s(s_k)|\right]
 \le \operatorname{TV}(z_s|_\Upsilon).
\]
The first inequality is the triangle inequality for the average.
The second follows from the arclength ordering of the sampled
points and the definition of total variation. On a closed
component, the same argument includes the last-to-first
difference in both sums. Summing over the impedance components
gives $\operatorname{TV}(z_{s,h})\le\operatorname{TV}(z_s)$.

For almost every $s,t$ in a cell $J$,
$|z_s(s)-z_s(t)|\le |D_sz_s|(\operatorname{int}J)$. Hence
\[
 \int_J |z_s-z_{s,h}|\,ds
 \le \frac{1}{|J|}\int_J\int_J |z_s(s)-z_s(t)|\,dt\,ds
 \le |J|\,|D_sz_s|(\operatorname{int}J).
\]
Summing over the cells and using $|J|\le h$ gives the $L^1$
estimate. Equation~\eqref{BV L1 to L2 estimate} with $q=2$
then gives the $L^2$ estimate. The $L^1$ convergence,
the bound $\operatorname{TV}(z_{s,h})\le\operatorname{TV}(z_s)$,
and lower semicontinuity of total variation give strict
convergence in $BV$.

For common compatible data, apply
\eqref{BV uniform difference estimate} with $q=1/\theta$.
Combining \eqref{BV L1 to L2 estimate} with the $L^1$
cell-average estimate gives \eqref{BV cell field error}.
For a fixed incident field, combine the corresponding estimate
in Proposition~\ref{thm:BV uniform stability} with the $L^1$
cell-average estimate.
\end{proof}

\begin{theorem}
\label{thm:BV combined MFS error}
Under the hypotheses of Lemma~\ref{lem:BV cell averages}, let
$\widehat F,\widehat F_h\in\widehat{\mathbb Y}_{\mathfrak p}$ be
the compatible data for the problems with coefficients $z_s$ and
$z_{s,h}$, respectively. For any MFS field $U_{h,N}^s$ of the form
\eqref{MFS unified approximation PIM}, set
$r_{h,N}:=\widehat F_h
-\widehat{\mathcal B}_{\mathfrak p,z_{s,h}}U_{h,N}^s$. 
For every fixed $\theta\in(0,1)$,
\begin{equation}
\begin{aligned}
\|U_{z_s}^{s,(\mathfrak p)}(\widehat F)-U_{h,N}^s\|_{[H^1(D_R)]^2}
\le C_\theta\big[\|\widehat F-\widehat F_h\|_{\widehat{\mathbb Y}_{\mathfrak p}}
       +\|r_{h,N}\|_{\widehat{\mathbb Y}_{\mathfrak p}}
       +\big(h\operatorname{TV}(z_s)\big)^\theta
                      \|\widehat F\|_{\widehat{\mathbb Y}_{\mathfrak p}}\big].
\end{aligned}
\label{BV combined error estimate}
\end{equation}
For each fixed $h$, the minimizing MFS fields converge in $[H^1(D_R)]^2$
to the exact solution $U_{z_{s,h}}^{s,(\mathfrak p)}(\widehat F_h)$
as $N\to\infty$, and their residuals tend to zero.
If $h\to0$ and $\widehat F_h\to\widehat F$, one can choose $N$
for each $h$ so that the minimizing fields converge in the same norm
to the original solution $U_{z_s}^{s,(\mathfrak p)}(\widehat F)$.
\end{theorem}
\begin{proof}
Split the error into its coefficient, data, and MFS contributions:
\begin{align*}
 U_{z_s}^{s,(\mathfrak p)}(\widehat F)-U_{h,N}^s
 ={}&
 \bigl[U_{z_s}^{s,(\mathfrak p)}(\widehat F)
       -U_{z_{s,h}}^{s,(\mathfrak p)}(\widehat F)\bigr] +\bigl[U_{z_{s,h}}^{s,(\mathfrak p)}(\widehat F)
       -U_{z_{s,h}}^{s,(\mathfrak p)}(\widehat F_h)\bigr]
 +\bigl[U_{z_{s,h}}^{s,(\mathfrak p)}(\widehat F_h)-U_{h,N}^s\bigr].
\end{align*}
The first term of the r.h.s. is bounded by \eqref{BV cell field error}, the
second by linearity in the data and \eqref{common stability estimate PIM},
and the third by \eqref{MFS compatible PIM field approximation}.
This proves \eqref{BV combined error estimate}.

For each fixed $h>0$, the minimal residual tends to zero as
$N\to\infty$ by Theorem~\ref{thm:MFS compatible PIM approximation}.
Choose $N(h)$ so that the corresponding minimizer $U_{h,N(h)}^s$
has $\|r_{h,N(h)}\|_{\widehat{\mathbb Y}_{\mathfrak p}}\le h$.
Then \eqref{BV combined error estimate} gives
\[
 \|U_{z_s}^{s,(\mathfrak p)}(\widehat F)-U_{h,N(h)}^s\|_{[H^1(D_R)]^2}
 \le C_\theta\bigl[
 \|\widehat F-\widehat F_h\|_{\widehat{\mathbb Y}_{\mathfrak p}}
 +h
 +(h\operatorname{TV}(z_s))^\theta
     \|\widehat F\|_{\widehat{\mathbb Y}_{\mathfrak p}}
 \bigr]\longrightarrow0
\]
as $h\to0$ and $\widehat F_h\to\widehat F$.
\end{proof}

\section{BV compactness and existence of inverse minimizers}
\label{sec:BV}

For a fixed obstacle and boundary partition, we estimate the impedance
from the observations by penalizing its total variation. To prove
existence of a minimizer, we first establish $L^1$ compactness of the
admissible sets with bounded total variation.

With the $BV$ space defined in \eqref{BV impedance space}, set
\begin{equation}
\begin{aligned}
 \mathcal A=\{z_s\in BV(\Gamma_I^{(\mathfrak p)}):
                              z_*\le z_s\le z^*\}, \qquad
 \mathcal K_M=\{z_s\in\mathcal A:\TV(z_s)\le M\},\quad M\ge0.
\end{aligned}
\label{eq:admissible}
\end{equation}

\begin{lemma}
\label{lem:BVcompact}
The set $\mathcal K_M$ is compact in $L^1$ and in $L^q$ for every
$1\le q<\infty$. If $z_{s,j}\to z_s$ in $L^1$ and
$\sup_j\TV(z_{s,j})<\infty$, then $z_s\in BV$ and
\begin{equation}
 \TV(z_s)\le\liminf_{j\to\infty}\TV(z_{s,j}).
 \label{eq:TVlsc}
\end{equation}
\end{lemma}

\begin{proof}
Let $(z_{s,j})$ be a sequence in $\mathcal K_M$. Choose arclength
partitions with maximum cell lengths $h\to0$, and let $z_{s,j,h}$
be the cell averages of $z_{s,j}$ on the partition with mesh size $h$.
By \eqref{BV cell L2 error},
$\|z_{s,j}-z_{s,j,h}\|_{L^1}\le hM$.
For each fixed partition, the vectors of cell averages are bounded.
By successive extraction and a diagonal choice, take a subsequence
along which $z_{s,j,h}$ converges in $L^1$ for every chosen partition.
Along this subsequence,
\[
 \|z_{s,j}-z_{s,k}\|_{L^1}
 \le 2hM+\|z_{s,j,h}-z_{s,k,h}\|_{L^1}.
\]
The last term tends to zero as $j,k\to\infty$ for fixed $h$.
Since $h$ can be arbitrarily small, the subsequence is Cauchy in
$L^1$. Its limit satisfies $z_*\le z_s\le z^*$ almost everywhere.

Now suppose that $z_{s,j}\to z_s$ in $L^1$ and
$\sup_j\TV(z_{s,j})<\infty$. Take smooth test functions
$\varphi$ with $\|\varphi\|_\infty\le1$, compactly supported on the
open components and periodic on the closed components. Then
\[
 -\int_{\Gamma_I^{(\mathfrak p)}} z_s\varphi'\,ds
 =\lim_{j\to\infty}
   \left(-\int_{\Gamma_I^{(\mathfrak p)}}z_{s,j}\varphi'\,ds\right)
 \le \liminf_{j\to\infty}\TV(z_{s,j}).
\]
Taking the supremum and using the dual characterization of total
variation \cite[Proposition~3.6]{AFP} gives $z_s\in BV$ and
\eqref{eq:TVlsc}. Together with the coefficient bounds, this puts
the subsequential limit in $\mathcal K_M$.

Finally, the uniform coefficient bounds give
\[
 \|z_{s,j}-z_s\|_{L^q}^q
 \le (2z^*)^{q-1}\|z_{s,j}-z_s\|_{L^1},
 \qquad 1\le q<\infty .
\]
Thus the same subsequence converges in every finite $L^q$.
\end{proof}

For fixed $\alpha>0$ and observations $d\in\mathcal Y_{\rm obs}$ set
\begin{equation}
 J_\alpha(z_s)
 =\frac12\|\mathcal F(z_s)-d\|_{\mathcal Y_{\rm obs}}^2
                      +\alpha\TV(z_s),\qquad z_s\in\mathcal A .
 \label{eq:inverse}
\end{equation}

\begin{theorem}
\label{thm:inverseexist}
The functional \eqref{eq:inverse} attains its minimum. Every
minimizing sequence has an $L^1$-convergent subsequence, and every
such limit is a minimizer. 
\end{theorem}
\begin{proof}
For $z_s\in\mathcal A$, both terms in \eqref{eq:inverse} are finite.
If $(z_{s,j})$ is a minimizing sequence, then
$J_\alpha(z_{s,j})\to\inf_{\mathcal A}J_\alpha<\infty$.
Thus the values $J_\alpha(z_{s,j})$ are bounded. Since
$\alpha\TV(z_{s,j})\le J_\alpha(z_{s,j})$ and $\alpha>0$,
the sequence lies in a sublevel $\mathcal K_M$. By Lemma~\ref{lem:BVcompact}, this sublevel
is compact in $L^1$. Hence the sequence has an $L^1$-convergent
subsequence, and every such limit belongs to $\mathcal K_M$.

If $z_{s,j_k}\to z_s$ in $L^1$, then
\eqref{eq:coefficient-continuity} and boundedness of $\mathcal O$
give $\mathcal F(z_{s,j_k})\to\mathcal F(z_s)$. The first term in
\eqref{eq:inverse} therefore converges, while \eqref{eq:TVlsc}
gives
\[
 J_\alpha(z_s)\le \liminf_{k\to\infty}J_\alpha(z_{s,j_k})
 =\inf_{\mathcal A}J_\alpha.
\]
Thus $z_s$ is a minimizer.
\end{proof}

\section{Uniform MFS consistency and the discrete inverse problem}
\label{sec:uniformMFS}

We first prove that the MFS approximation to the solution of the
direct problem converges uniformly for $z_s\in\mathcal K_M$.
We then discretize \eqref{eq:inverse} by computing the predicted
observations from the MFS fields and restricting the minimization
to impedances that are constant on the cells introduced in
Lemma~\ref{lem:BV cell averages}. We show that the minimum values
converge and that every $L^1$ accumulation point of discrete minimizers
minimizes the continuous functional.

For the MFS approximation, we use the previously chosen source
sequences and the nested trial spaces $X_N$ defined in
\eqref{MFS unified elementary boundary functions}.
Lemma~\ref{lem:C added scalar H1 density} gives
$\overline{\bigcup_NX_N}^{\,X}=X$.
For every $z_s$ satisfying
\eqref{BV admissible bounded coefficient}, let $U_{z_s,N}^s\in X_N$ minimize
\begin{equation}
 \|\widehat F_{z_s}
       -\widehat{\mathcal B}_{\mathfrak p,z_s}V_N\|
                           _{\widehat{\mathbb Y}_{\mathfrak p}}^2 ,
            \qquad V_N\in X_N,
 \label{eq:stateLS}
\end{equation}
and define $\mathcal F_N(z_s):=\mathcal O U_{z_s,N}^s$.

\begin{lemma}
\label{lem:compactdensity}
If $\mathcal C\subset X$ is nonempty and compact, then
\begin{equation}
 \sup_{U\in\mathcal C}\inf_{V_N\in X_N}\|U-V_N\|_X
 \longrightarrow 0 \qquad \text{as } N\to\infty .
 \label{eq:uniformdensity}
\end{equation}
\end{lemma}
\begin{proof}
We fix $\varepsilon>0$. By compactness, finitely many balls of
radius $\varepsilon$ centred at $U_1,\ldots,U_m\in\mathcal C$
cover $\mathcal C$. By density, for each centre $U_i$ we choose
$W_i\in X_{N_i}$ with $\|U_i-W_i\|_X<\varepsilon$.
We set $N_0=\max_{1\le i\le m}N_i$. Since the spaces are nested,
all the $W_i$ belong to $X_N$ whenever $N\ge N_0$.

For any $U\in\mathcal C$, we choose a centre $U_i$ with
$\|U-U_i\|_X<\varepsilon$. Then, for $N\ge N_0$,
\[
 \dist(U,X_N)
 = \inf_{V_N\in X_N}\|U-V_N\|_X
 \le \|U-W_i\|_X
 \le \|U-U_i\|_X+\|U_i-W_i\|_X
 < 2\varepsilon.
\]
Taking the supremum over $U\in\mathcal C$ gives
\eqref{eq:uniformdensity}.
\end{proof}

\begin{theorem}
\label{thm:uniformstate}
For each $N$ and each $z_s$ satisfying
\eqref{BV admissible bounded coefficient}, the minimization problem
\eqref{eq:stateLS} has a unique solution $U_{z_s,N}^s$. Moreover,
\begin{equation}
 \|U_{z_s}^s-U_{z_s,N}^s\|_X
 \le C\inf_{V_N\in X_N}\|U_{z_s}^s-V_N\|_X,
 \label{eq:quasioptimal}
\end{equation}
where $C$ is independent of $z_s$ and $N$. For each fixed $M$, as $N\to\infty$,
\begin{equation}
\begin{aligned}
 \varepsilon_N(M)
 &:=\sup_{z_s\in\mathcal K_M}\|U_{z_s}^s-U_{z_s,N}^s\|_X
 \longrightarrow 0,\qquad
 \sup_{z_s\in\mathcal K_M}
 \|\mathcal F_N(z_s)-\mathcal F(z_s)\|_{\mathcal Y_{\rm obs}}
 &\longrightarrow 0.
\end{aligned}
\label{eq:uniformstate}
\end{equation}
For the full incidence family, the first supremum in
\eqref{eq:uniformstate} also ranges over $B\in\{L,R\}$ and $d\in S^1$.
In the second limit, we take the $L^2$ norm over the incidences,
with values in $\mathcal Y_{\rm obs}$. For far-field observations,
this is the norm of $\mathcal Y_{\rm full}$ in \eqref{eq:fullY}.
For each fixed $N$, the map $\mathcal F_N$ is continuous on
$\mathcal A$ in the $L^1$ topology.
\end{theorem}
\begin{proof}
The minimization in \eqref{eq:stateLS} amounts to projecting
$\widehat F_{z_s}$ orthogonally onto
$\widehat{\mathcal B}_{\mathfrak p,z_s}X_N$ in
$\widehat{\mathbb Y}_{\mathfrak p}$. Since this space is finite
dimensional and the boundary map is injective by \eqref{eq:Buniform},
the minimizing field $U_{z_s,N}^s$ is unique.

Using \eqref{eq:physical-data}, the two bounds in \eqref{eq:Buniform},
and the minimality of $U_{z_s,N}^s$, we obtain, for any $V_N\in X_N$,
\[
\begin{aligned}
 \|U_{z_s}^s-U_{z_s,N}^s\|_X
 \le C\|\widehat F_{z_s}
     -\widehat{\mathcal B}_{\mathfrak p,z_s}U_{z_s,N}^s
       \|_{\widehat{\mathbb Y}_{\mathfrak p}}
 \le C\|\widehat F_{z_s}
     -\widehat{\mathcal B}_{\mathfrak p,z_s}V_N
       \|_{\widehat{\mathbb Y}_{\mathfrak p}}
 \le C^2\|U_{z_s}^s-V_N\|_X .
\end{aligned}
\]
Taking the infimum over $V_N$ gives \eqref{eq:quasioptimal}.

For a fixed incidence, the family
$\{U_{z_s}^s:z_s\in\mathcal K_M\}$ is compact in $X$ by
Lemma~\ref{lem:BVcompact} and \eqref{eq:coefficient-continuity}.
Thus Lemma~\ref{lem:compactdensity} and \eqref{eq:quasioptimal} give
\[
 \varepsilon_N(M)
 \le C\sup_{z_s\in\mathcal K_M}\inf_{V_N\in X_N}
          \|U_{z_s}^s-V_N\|_X
 \longrightarrow 0.
\]
For the full incidence family, the same argument applies to the
jointly continuous image of
$\mathcal K_M\times\{L,R\}\times S^1$ in $X$
(see Section~\ref{sec:setting}).
By \eqref{eq:observations} and the definition of $\mathcal F_N$,
\[
 \|\mathcal F_N(z_s)-\mathcal F(z_s)\|_{\mathcal Y_{\rm obs}}
 \le \|\mathcal O\|\,\|U_{z_s,N}^s-U_{z_s}^s\|_X.
\]
This gives the second limit in \eqref{eq:uniformstate}, with
integration over the incidences for the full family.

Finally, \eqref{eq:coefficient-continuity} and the coefficient bounds
give continuity of the boundary map and the exact field with
respect to $z_s$ in $L^1$. By \eqref{eq:physical-data},
$\widehat F_{z_s}$ is therefore continuous as well. The residual of the minimizing field satisfies
\[
 \bigl(\widehat F_{z_s}
       -\widehat{\mathcal B}_{\mathfrak p,z_s}U_{z_s,N}^s,\,
       \widehat{\mathcal B}_{\mathfrak p,z_s}V_N
 \bigr)_{\widehat{\mathbb Y}_{\mathfrak p}}=0,
 \qquad V_N\in X_N.
\]
In a fixed basis of $X_N$, this gives a linear system whose matrix
and right-hand side depend continuously on $z_s$. The system is
invertible by \eqref{eq:Buniform}, so $U_{z_s,N}^s$ and hence
$\mathcal F_N(z_s)$ depend continuously on $z_s$. For the full family, the same linear system gives continuity of the
MFS field as a function of $(z_s,B,d)$. Since the incidence set is
compact, convergence as $z_s$ tends to a limit in $L^1$ is uniform
over the incidences and thus also holds in the $L^2$ norm over them.
\end{proof}

\subsection{Vanishing source-coefficient penalties} We consider a penalty depending on the MFS coefficient vector $c$
of a field $V_N\in X_N$ in \eqref{MFS unified approximation PIM}.
The coefficients are ordered so that, for $N\ge m$, a field in $X_m$
is represented in $X_N$ by appending zeros.

\begin{proposition}
\label{prop:statepenalty}
Under the assumptions of Theorem~\ref{thm:uniformstate}, let
$\eta_N\ge0$ with $\eta_N\to0$. Let
$P_N:\mathbb C^{2N}\to[0,\infty)$ be lower semicontinuous and satisfy
$\sup_{\|c\|_2\le R}P_N(c)<\infty$ for every $R>0$. Assume also that
$P_N(c,0)=P_m(c)$ for $c\in\mathbb C^{2m}$ and $m\le N$.
The problem
\begin{equation}
 \min_{V_N\in X_N}
 \left\{
   \|\widehat F_{z_s}-\widehat{\mathcal B}_{\mathfrak p,z_s}V_N
     \|_{\widehat{\mathbb Y}_{\mathfrak p}}^2
   +\eta_N P_N(c)
 \right\},
 \label{eq:penalized-stateLS}
\end{equation}
where $c$ is the MFS coefficient vector of $V_N$, has a minimizer.
Moreover, \eqref{eq:uniformstate} holds for all minimizing fields
and their corresponding observations.
\end{proposition}
\begin{proof}
For fixed $z_s$ and $N$, the functional minimized in
\eqref{eq:penalized-stateLS} is lower semicontinuous in $V_N$,
since the MFS coefficients depend continuously on $V_N$. 
The squared residual is coercive by \eqref{eq:Buniform}, and the
penalty is nonnegative. Hence the minimum is attained in $X_N$.

For fixed $m$ and each $z_s\in\mathcal K_M$, let $W_m(z_s)\in X_m$
be a best approximation to $U_{z_s}^s$, so that
\[
 \|U_{z_s}^s-W_m(z_s)\|_X
 =\inf_{V_m\in X_m}\|U_{z_s}^s-V_m\|_X .
\]
Since $0\in X_m$, we have $\|W_m(z_s)\|_X\le 2\|U_{z_s}^s\|_X$.
The exact fields are bounded on $\mathcal K_M$, so the coefficient
vectors of $W_m(z_s)$ are bounded for fixed $m$. Their $P_m$ values
therefore have a common bound $C_m$.

For $N\ge m$, let $c_N$ be the coefficient vector of a minimizer
$U_{z_s,N}^s$ and $c_m$ the coefficient vector of $W_m(z_s)$ in $X_m$.
Evaluating the functional at $W_m(z_s)\in X_N$ and using
$P_N(c_m,0)=P_m(c_m)$, we obtain
\[
\begin{aligned}
 &\|\widehat F_{z_s}
    -\widehat{\mathcal B}_{\mathfrak p,z_s}U_{z_s,N}^s
   \|_{\widehat{\mathbb Y}_{\mathfrak p}}^2+\eta_N P_N(c_N)\le
 \|\widehat F_{z_s}
    -\widehat{\mathcal B}_{\mathfrak p,z_s}W_m(z_s)
   \|_{\widehat{\mathbb Y}_{\mathfrak p}}^2+\eta_N P_m(c_m).
\end{aligned}
\]
Dropping the nonnegative penalty on the left and using
\eqref{eq:physical-data} and \eqref{eq:Buniform}, we get
\[
 \sup_{z_s\in\mathcal K_M}
 \|\widehat F_{z_s}
    -\widehat{\mathcal B}_{\mathfrak p,z_s}U_{z_s,N}^s
   \|_{\widehat{\mathbb Y}_{\mathfrak p}}^2
 \le C\sup_{z_s\in\mathcal K_M}\inf_{V_m\in X_m}
           \|U_{z_s}^s-V_m\|_X^2+\eta_N C_m .
\]
Taking $\limsup_{N\to\infty}$ for fixed $m$ eliminates the term
$\eta_N C_m$. Letting $m\to\infty$, we obtain uniform convergence
of the residuals to zero by Lemma~\ref{lem:compactdensity}.
The lower bound in \eqref{eq:Buniform} and boundedness of
$\mathcal O$ then give \eqref{eq:uniformstate}.

For the full incidence family, we also take the suprema over
$(B,d)\in\{L,R\}\times S^1$ and use the compact family of exact
fields from Theorem~\ref{thm:uniformstate}. The uniform bound
gives convergence of the observations in the $L^2$ norm over
the incidences.
\end{proof}

For each $h>0$, fix a finite partition of the impedance components
into arclength cells of length at most $h$, as in
Lemma~\ref{lem:BV cell averages}. Let
\[
 \mathcal A_h
 :=\{z_s\in\mathcal A:\ z_s \text{ is constant a.e. on each cell}\}.
\]
We define the discrete inverse functional on $L^1$ by
\begin{equation}
 J_{\alpha,h,N}(z_s):=
 \begin{cases}
 \tfrac12\|\mathcal F_N(z_s)-d\|_{\mathcal Y_{\rm obs}}^2+\alpha\TV(z_s),
     & z_s\in\mathcal A_h,\\
 +\infty, & z_s\in L^1\setminus\mathcal A_h.
 \end{cases}
 \label{eq:discreteinverse}
\end{equation}
Similarly, we extend the continuous inverse functional $J_\alpha$
of \eqref{eq:inverse} by $+\infty$ on $L^1\setminus\mathcal A$.

\begin{theorem}
\label{thm:Gamma}
Fix $\alpha>0$. As $h_j\to0$ and $N_j\to\infty$,
$J_{\alpha,h_j,N_j}$ $\Gamma$-converges to $J_\alpha$ in $L^1$
and is equicoercive. 
Each discrete functional attains its minimum, and the minimum
values converge to $\min_{z_s\in\mathcal A}J_\alpha(z_s)$.
If a sequence $(\widehat z_{s,j})$ with
$\widehat z_{s,j}\in\mathcal A_{h_j}$ for each $j$ satisfies
\begin{equation}
 J_{\alpha,h_j,N_j}(\widehat z_{s,j})
 \le \inf J_{\alpha,h_j,N_j}+o(1),
 \label{eq:approxmin}
\end{equation}
then it has a subsequence converging in $L^1$, and every $L^1$
accumulation point of $(\widehat z_{s,j})$ is a minimizer of $J_\alpha$.
\end{theorem}
\begin{proof}
For fixed $j$, the admissible impedances are determined by finitely
many cell values, each in $[z_*,z^*]$. The set of admissible cell
values is therefore compact. The observation term is continuous by
Theorem~\ref{thm:uniformstate}, and the total variation is a finite
sum of absolute jumps between neighbouring cells. Thus each discrete
functional attains its minimum.

Fix $M\ge0$. If $J_{\alpha,h_j,N_j}(z_s)\le\alpha M$, then
$z_s\in\mathcal A_{h_j}\subseteq\mathcal A$ and
$\alpha\TV(z_s)\le J_{\alpha,h_j,N_j}(z_s)\le\alpha M$. Hence
\[
 \{z_s\in L^1:J_{\alpha,h_j,N_j}(z_s)\le\alpha M\}
 \subseteq \mathcal K_M
 \qquad\text{for every }j.
\]
Since $\mathcal K_M$ is compact in $L^1$ by
Lemma~\ref{lem:BVcompact}, the family is equicoercive.

For every sequence $z_{s,j}\to z_s$ in $L^1$, we prove
\[
 J_\alpha(z_s)
 \le \liminf_{j\to\infty}J_{\alpha,h_j,N_j}(z_{s,j}).
\]
If the right-hand side is finite, we pass to a subsequence along
which the functional values converge to this $\liminf$ and retain
the index $j$. The values are bounded, so the coefficients
$z_{s,j}$ and their limit $z_s$ belong to a common $\mathcal K_M$.
By \eqref{eq:uniformstate}, \eqref{eq:coefficient-continuity}
and boundedness of $\mathcal O$,
\[
\begin{aligned}
 \|\mathcal F_{N_j}(z_{s,j})-\mathcal F(z_s)\|_{\mathcal Y_{\rm obs}}
 &\le \|\mathcal F_{N_j}(z_{s,j})-\mathcal F(z_{s,j})
          \|_{\mathcal Y_{\rm obs}}+\|\mathcal F(z_{s,j})-\mathcal F(z_s)\|_{\mathcal Y_{\rm obs}}
 \longrightarrow 0 .
\end{aligned}
\]
The first term tends to zero by uniform convergence on
$\mathcal K_M$, and the second by continuity in $L^1$.
Together with \eqref{eq:TVlsc}, this proves the liminf inequality.

For each $z_s\in L^1$, we next choose a sequence $z_{s,j}\to z_s$
in $L^1$ such that
\[
 \limsup_{j\to\infty}J_{\alpha,h_j,N_j}(z_{s,j})
 \le J_\alpha(z_s).
\]
If $z_s\in\mathcal A$, let $z_{s,h_j}$ be the coefficient obtained
by averaging $z_s$ on each cell of the partition. By
Lemma~\ref{lem:BV cell averages}, $z_{s,h_j}$ belongs to
$\mathcal A_{h_j}$, converges to $z_s$ in $L^1$, and satisfies
$\TV(z_{s,h_j})\to\TV(z_s)$. Since
$\TV(z_{s,h_j})\le\TV(z_s)$ for every $j$, the preceding
observation estimate applies. Thus
$J_{\alpha,h_j,N_j}(z_{s,h_j})\to J_\alpha(z_s)$.
If $z_s\notin\mathcal A$, we may take $z_{s,j}=z_s$ for every $j$,
since the right-hand side of the limsup inequality is $+\infty$.
The liminf and limsup inequalities establish $\Gamma$-convergence
in $L^1$.

Write $m_j=\min_{z_s\in\mathcal A_{h_j}}J_{\alpha,h_j,N_j}(z_s)$
and $m_\alpha=\min_{z_s\in\mathcal A}J_\alpha(z_s)$.
A recovery sequence for a minimizer of $J_\alpha$ gives
$\limsup_{j\to\infty}m_j\le m_\alpha$.
Choose discrete minimizers along a subsequence on which the minimum
values tend to $\liminf_{j\to\infty}m_j$. By equicoercivity, a further
subsequence converges in $L^1$ to some $z_s$, and the liminf
inequality gives
$m_\alpha\le J_\alpha(z_s)\le\liminf_{j\to\infty}m_j$.
Thus $m_j\to m_\alpha$.

By \eqref{eq:approxmin}, the values
$J_{\alpha,h_j,N_j}(\widehat z_{s,j})$ also converge to $m_\alpha$.
Equicoercivity gives an $L^1$-convergent subsequence. If
$\widehat z_{s,j_k}\to z_s$ in $L^1$ along any subsequence, then
\[
 J_\alpha(z_s)
 \le \liminf_{k\to\infty}
     J_{\alpha,h_{j_k},N_{j_k}}(\widehat z_{s,j_k})
 =m_\alpha.
\]
Thus every $L^1$ accumulation point is a minimizer of $J_\alpha$.
\end{proof}

\begin{corollary}
\label{cor:full-data-recovery}
Fix an obstacle and boundary partition satisfying the geometric
assumptions of Theorem~\ref{inv:knownD}, and use the full observations
in \eqref{eq:fullY}. Let $z_s^\dagger\in\mathcal A$ denote the true
impedance and set $M_0=\TV(z_s^\dagger)$.

Suppose that $h_j\to0$, $N_j\to\infty$, and $\alpha_j>0$ with
$\alpha_j\downarrow0$. Let $d_j\in\mathcal Y_{\rm full}$ be data with
noise levels $\delta_j$ satisfying
\begin{equation}
 \|d_j-\mathcal F(z_s^\dagger)\|_{\mathcal Y_{\rm full}}
 \le \delta_j,\qquad \delta_j\to0.
 \label{eq:full-data-noise}
\end{equation}
Let $\widehat z_{s,j}\in\mathcal A_{h_j}$ be an approximate minimizer
with minimization error at most $\xi_j\ge0$, so that
\begin{equation}
 J_{\alpha_j,h_j,N_j}(\widehat z_{s,j})
 \le \inf_{z_s\in\mathcal A_{h_j}}J_{\alpha_j,h_j,N_j}(z_s)+\xi_j,
 \label{eq:full-data-approxmin}
\end{equation}
where the functional uses the data $d_j$ and the norm of
$\mathcal Y_{\rm full}$.

Fix $\theta\in(0,1)$. Let $C_{i,\theta}$ and $C_{\mathcal O}$ be
constants in the full-data observation bounds for cell averaging
and MFS approximation, respectively, obtained from the estimate for the same incident field following \eqref{BV cell field error} and from \eqref{eq:uniformstate}.
The constant $C_{i,\theta}$ is chosen uniformly over all incidences
$(B,d)\in\{L,R\}\times S^1$. Both constants are independent of $j$.
If
\begin{equation}
 \frac{
 \bigl(\delta_j+C_{i,\theta}(h_jM_0)^\theta
       +C_{\mathcal O}\varepsilon_{N_j}(M_0)\bigr)^2+\xi_j
 }{\alpha_j}
 \longrightarrow0,
 \label{eq:regularization-choice}
\end{equation}
then
\[
 \widehat z_{s,j}\longrightarrow z_s^\dagger \quad\text{in }L^1,
 \qquad
 \TV(\widehat z_{s,j})\longrightarrow\TV(z_s^\dagger).
\]
The corresponding MFS fields $U_{\widehat z_{s,j},N_j}^s$
converge to the exact fields $U_{z_s^\dagger}^s$ in
$L^2(\{L,R\}\times S^1;X)$.
\end{corollary}

\begin{proof}
Let $z_{s,h_j}^\dagger\in\mathcal A_{h_j}$ be the cell averages
of $z_s^\dagger$. By Lemma~\ref{lem:BV cell averages},
$\TV(z_{s,h_j}^\dagger)\le M_0$. We apply the triangle inequality
and use \eqref{eq:uniformstate} for the MFS approximation,
the estimate following \eqref{BV cell field error} for the
cell-average approximation with the same incident field, and
\eqref{eq:full-data-noise} for the data error to obtain
\[
\begin{aligned}
 \|\mathcal F_{N_j}(z_{s,h_j}^\dagger)-d_j\|_{\mathcal Y_{\rm full}}
 &\le
 \|\mathcal F_{N_j}(z_{s,h_j}^\dagger)
       -\mathcal F(z_{s,h_j}^\dagger)\|_{\mathcal Y_{\rm full}} +
 \|\mathcal F(z_{s,h_j}^\dagger)
       -\mathcal F(z_s^\dagger)\|_{\mathcal Y_{\rm full}}
 +\|\mathcal F(z_s^\dagger)-d_j\|_{\mathcal Y_{\rm full}}\\
 &\le C_{\mathcal O}\varepsilon_{N_j}(M_0)
       +C_{i,\theta}(h_jM_0)^\theta+\delta_j
 =:E_j .
\end{aligned}
\]
Since $z_{s,h_j}^\dagger\in\mathcal A_{h_j}$, we can bound the
infimum in \eqref{eq:full-data-approxmin} by the value of the
functional at $z_{s,h_j}^\dagger$. This gives
\begin{equation}
 \frac12\|\mathcal F_{N_j}(\widehat z_{s,j})-d_j
               \|_{\mathcal Y_{\rm full}}^2
 +\alpha_j\TV(\widehat z_{s,j})
 \le \frac12 E_j^2+\alpha_j M_0+\xi_j .
 \label{eq:full-data-comparison}
\end{equation}
By \eqref{eq:regularization-choice},
$0\le \xi_j/\alpha_j\le (E_j^2+\xi_j)/\alpha_j\to0$.
Both terms on the left of \eqref{eq:full-data-comparison} are
nonnegative, so that inequality gives
\[
\begin{aligned}
 \TV(\widehat z_{s,j})
 &\le M_0+\frac{\tfrac12 E_j^2+\xi_j}{\alpha_j},\\
 \|\mathcal F_{N_j}(\widehat z_{s,j})-d_j\|_{\mathcal Y_{\rm full}}^2
 &\le E_j^2+2\alpha_j M_0+2\xi_j \longrightarrow0.
\end{aligned}
\]
The fraction in the first estimate tends to zero. Hence
$\widehat z_{s,j}\in\mathcal K_{M_0+1}$ for all sufficiently large $j$.

Using \eqref{eq:uniformstate} on $\mathcal K_{M_0+1}$ and the
data error in \eqref{eq:full-data-noise}, we obtain
\[
\begin{aligned}
 \|\mathcal F(\widehat z_{s,j})-\mathcal F(z_s^\dagger)\|
        _{\mathcal Y_{\rm full}}
 &\le C_{\mathcal O}\varepsilon_{N_j}(M_0+1)
+\|\mathcal F_{N_j}(\widehat z_{s,j})-d_j\|
                _{\mathcal Y_{\rm full}}+\delta_j
 \longrightarrow0 .
\end{aligned}
\]
By Lemma~\ref{lem:BVcompact}, the sequence has an $L^1$-convergent
subsequence. Let $z_s$ be the limit of any such subsequence.
Continuity of $\mathcal F$ gives
$\mathcal F(z_s)=\mathcal F(z_s^\dagger)$. By continuity of the far
fields in the angular variables, as in Section~\ref{sec:setting},
this gives \eqref{inv:fulldata}. Theorem~\ref{inv:knownD} then gives
$z_s=z_s^\dagger$ almost everywhere. Since the sequence is relatively
compact in $L^1$ and every accumulation point equals $z_s^\dagger$,
the whole sequence converges to $z_s^\dagger$ in $L^1$.

By \eqref{eq:TVlsc} and the total variation estimate above,
\[
 \TV(z_s^\dagger)
 \le \liminf_{j\to\infty}\TV(\widehat z_{s,j})
 \le \limsup_{j\to\infty}\TV(\widehat z_{s,j})
 \le M_0=\TV(z_s^\dagger).
\]

Finally, \eqref{eq:uniformstate} and
\eqref{eq:coefficient-continuity} give, uniformly in the incidence,
\[
\begin{aligned}
 \|U_{\widehat z_{s,j},N_j}^s-U_{z_s^\dagger}^s\|_X
 &\le \|U_{\widehat z_{s,j},N_j}^s-U_{\widehat z_{s,j}}^s\|_X
       +\|U_{\widehat z_{s,j}}^s-U_{z_s^\dagger}^s\|_X\\
 &\le \varepsilon_{N_j}(M_0+1)
       +C\|\widehat z_{s,j}-z_s^\dagger\|_{L^1}^{1/2}
 \longrightarrow0.
\end{aligned}
\]
This gives convergence in $L^2(\{L,R\}\times S^1;X)$.
\end{proof}

For fixed $z_s\in\mathcal A$ and $N$, let
$\widetilde U_{z_s,N}^s\in X_N$ be a numerical approximation to the
minimizer $U_{z_s,N}^s$ of \eqref{eq:stateLS}. Using the observation
operator from \eqref{eq:observations}, we set
$\widetilde{\mathcal F}_N(z_s):=\mathcal O\widetilde U_{z_s,N}^s$.
The uniform field error is
\begin{equation}
 \widetilde\varepsilon_N(M)
 :=\sup_{z_s\in\mathcal K_M}
       \|U_{z_s}^s-\widetilde U_{z_s,N}^s\|_X,
 \label{eq:computed-field-error}
\end{equation}
where for the full incidence family the supremum also ranges over
$(B,d)\in\{L,R\}\times S^1$.

The discrete inverse functional associated with
$\widetilde{\mathcal F}_N$ is defined on $L^1$ by
\begin{equation}
 \widetilde J_{\alpha,h,N}(z_s):=
 \begin{cases}
 \tfrac12\|\widetilde{\mathcal F}_N(z_s)-d\|_{\mathcal Y_{\rm obs}}^2
       +\alpha\TV(z_s), & z_s\in\mathcal A_h,\\
 +\infty, & \text{otherwise in }L^1,
 \end{cases}
 \label{eq:computed-inverse}
\end{equation}
with the norm of $\mathcal Y_{\rm full}$ in \eqref{eq:fullY}
for full far-field data.

\begin{corollary}
\label{cor:sampling}
For each $M\ge0$, suppose that there are a constant $C_M>0$
independent of $N$ and numbers $\delta_N(M)\ge0$ with
$\delta_N(M)\to0$ such that, for all $z_s\in\mathcal K_M$,
\begin{equation}
\begin{aligned}
 \|\widehat F_{z_s}
   -\widehat{\mathcal B}_{\mathfrak p,z_s}\widetilde U_{z_s,N}^s
  \|_{\widehat{\mathbb Y}_{\mathfrak p}}
 &\le C_M\inf_{V_N\in X_N}
   \|\widehat F_{z_s}-\widehat{\mathcal B}_{\mathfrak p,z_s}V_N
    \|_{\widehat{\mathbb Y}_{\mathfrak p}}+\delta_N(M).
\end{aligned}
\label{eq:sampling}
\end{equation}
Then, for every $M\ge0$, as $N\to\infty$,
\[
 \widetilde\varepsilon_N(M)\to0,\qquad
 \sup_{z_s\in\mathcal K_M}
 \|\widetilde{\mathcal F}_N(z_s)-\mathcal F(z_s)\|_{\mathcal Y_{\rm obs}}
 \to0.
\]

For fixed $\alpha>0$, as $h_j\to0$ and $N_j\to\infty$,
the functionals $\widetilde J_{\alpha,h_j,N_j}$ in
\eqref{eq:computed-inverse} are equicoercive and $\Gamma$-converge
to $J_\alpha$ in $L^1$, with
\[
 \inf_{z_s\in\mathcal A_{h_j}}\widetilde J_{\alpha,h_j,N_j}(z_s)
 \longrightarrow \min_{z_s\in\mathcal A}J_\alpha(z_s).
\]
The conclusions of Theorem~\ref{thm:Gamma} on approximate
minimizers also hold for $\widetilde J_{\alpha,h_j,N_j}$.
If $\widetilde{\mathcal F}_N$ is continuous on $\mathcal A_h$
in $L^1$, then $\widetilde J_{\alpha,h,N}$ attains its minimum.

For full data, these conclusions hold with observation norm
$\mathcal Y_{\rm full}$ if the fields $\widetilde U_{z_s,N}^s$
are measurable in $(B,d)$ and \eqref{eq:sampling} holds uniformly
over the incidences. In the setting of
Corollary~\ref{cor:full-data-recovery}, let $\widehat z_{s,j}$ be
an approximate minimizer of $\widetilde J_{\alpha_j,h_j,N_j}$
with data $d_j$ and minimization error at most $\xi_j\ge0$. If
\begin{equation}
 \frac{
 \bigl(\delta_j+C_{i,\theta}(h_jM_0)^\theta
      +C_{\mathcal O}\widetilde\varepsilon_{N_j}(M_0)\bigr)^2+\xi_j
 }{\alpha_j}
 \longrightarrow0,
 \label{eq:computed-regularization-choice}
\end{equation}
then the coefficient and field convergence conclusions of
Corollary~\ref{cor:full-data-recovery} hold for $\widehat z_{s,j}$
and $\widetilde U_{\widehat z_{s,j},N_j}^s$.
\end{corollary}
\begin{proof}
By \eqref{eq:physical-data} and the lower bound in
\eqref{eq:Buniform}, the field error is bounded by the residual
in \eqref{eq:sampling}. Taking $V_N=U_{z_s,N}^s$ in the infimum
and applying the upper bound in \eqref{eq:Buniform}, we obtain
\[
\begin{aligned}
 \|U_{z_s}^s-\widetilde U_{z_s,N}^s\|_X
 &\le C\bigl(C_M\|U_{z_s}^s-U_{z_s,N}^s\|_X+\delta_N(M)\bigr),\\
 \widetilde\varepsilon_N(M)
 &\le C\bigl(C_M\varepsilon_N(M)+\delta_N(M)\bigr)
 \longrightarrow0 .
\end{aligned}
\]
Boundedness of $\mathcal O$ gives uniform convergence of the
observations on $\mathcal K_M$. For the full incidence family,
the same field estimate is uniform over the incidences and gives
convergence in the $\mathcal Y_{\rm full}$ norm.

For fixed $\alpha>0$, bounded values of
$\widetilde J_{\alpha,h_j,N_j}$ give a common bound on the total
variation, just as in Theorem~\ref{thm:Gamma}. The liminf and
recovery arguments of that theorem apply because
$\widetilde{\mathcal F}_{N_j}$ converges uniformly to $\mathcal F$
on each $\mathcal K_M$. This gives the stated conclusions for the
infima and approximate minimizers. If $\widetilde{\mathcal F}_N$
is continuous on $\mathcal A_h$, then $\widetilde J_{\alpha,h,N}$
is continuous there and attains its minimum by compactness of
the admissible cell values.

For full-data recovery, the cell averages $z_{s,h_j}^\dagger$
belong to $\mathcal K_{M_0}$. Hence
\[
 \|\widetilde{\mathcal F}_{N_j}(z_{s,h_j}^\dagger)
       -\mathcal F(z_{s,h_j}^\dagger)\|_{\mathcal Y_{\rm full}}
 \le C_{\mathcal O}\widetilde\varepsilon_{N_j}(M_0).
\]
Using this estimate in the comparison with the cell averages,
\eqref{eq:computed-regularization-choice} gives
$\TV(\widehat z_{s,j})\le M_0+o(1)$ and
$\|\widetilde{\mathcal F}_{N_j}(\widehat z_{s,j})-d_j
\|_{\mathcal Y_{\rm full}}\to0$. The compactness and uniqueness
argument of Corollary~\ref{cor:full-data-recovery} then gives
the stated coefficient and total variation convergence.
Finally, the field estimate above on $\mathcal K_{M_0+1}$ and
\eqref{eq:coefficient-continuity} give the stated convergence
of the computed fields.
\end{proof}

\begin{proposition}
\label{prop:crack}
Fix a crack $\Gamma$ and an artificial completion as in
Section~\ref{sec:crack-forward}.
Let $z_s\in BV(\Gamma)$ satisfy
\eqref{BV admissible bounded coefficient} on $\Gamma$.
Let $U_{z_s,N}^s$ minimize
\[
 \|F_C^{\mathrm{comp}}(z_s)
 -\mathcal B_{C,z_s}^{\mathrm{comp}}V_N\|
 _{\mathbb Y_C^{\mathrm{comp}}}^{2}
\]
over the MFS pairs $V_N$ in \eqref{MFS crack approximations},
and set
$\mathcal F(z_s)=\mathcal O U_{z_s}^{s,+}$ and
$\mathcal F_N(z_s)=\mathcal O U_{z_s,N}^{s,+}$.
Then Theorems~\ref{thm:inverseexist},
\ref{thm:uniformstate} and \ref{thm:Gamma}
hold for the fixed-crack inverse problem
with field space $\mathcal H_C$.
\end{proposition}

\begin{proof}
Proposition~\ref{thm:C added general boundary stability}
gives uniform bounds for
$\mathcal B_{C,z_s}^{\mathrm{comp}}$ and its inverse,
while Corollary~\ref{thm:C added unconditional MFS}
gives density of the MFS pairs in $\mathcal H_C$.
By H\"older's inequality with exponents $2,4,4$,
the trace embedding into $L^4(\Gamma)$ and
$|z_s^{-1}-w_s^{-1}|\le z_*^{-2}|z_s-w_s|$,
we obtain
\[
\begin{aligned}
 &\|\mathcal B_{C,z_s}^{\mathrm{comp}}
 -\mathcal B_{C,w_s}^{\mathrm{comp}}\|
 _{\mathcal L(\mathcal H_C,\mathbb Y_C^{\mathrm{comp}})}
+
 \|F_C^{\mathrm{comp}}(z_s)-F_C^{\mathrm{comp}}(w_s)\|
 _{\mathbb Y_C^{\mathrm{comp}}}
 \le C\|z_s-w_s\|_{L^2(\Gamma)}.
\end{aligned}
\]
Together with \eqref{BV L1 to L2 estimate},
this gives $L^1$ continuity of the exact solution
and, for fixed $N$, of the residual minimizer
by its normal equations and the lower bound in
\eqref{C added general boundary stability}.
BV compactness and cell averaging apply on $\Gamma$
in arclength coordinates.
The proofs of Theorems~\ref{thm:inverseexist},
\ref{thm:uniformstate} and \ref{thm:Gamma}
therefore apply to the crack.
\end{proof}

\section{Impedance derivatives, the adjoint and MFS derivatives}
\label{sec:derivatives}

For a fixed obstacle and boundary partition, we differentiate the
scattered field with respect to the impedance and derive an adjoint
formula for the derivative of the data misfit in \eqref{eq:inverse}.
We then prove that the impedance derivatives of the MFS observation
maps converge uniformly on sets of admissible coefficients with
bounded total variation.

\begin{proposition}
\label{prop:derivative}
The map $z_s\mapsto U_{z_s}^s$ is continuously Fr\'echet
differentiable with values in $X$ for real $L^\infty$
impedances with $\operatorname*{ess\,inf} z_s>0$.
Its derivative in the direction $\zeta$, denoted by
$W_{z_s}[\zeta]$, satisfies, for every $\Phi\in\mathcal V_0^{(\mathfrak p)}$,
\begin{equation}
\begin{aligned}
 a_{z_s}^{(\mathfrak p)}(W_{z_s}[\zeta],\Phi)
 &=\frac i2\int_{\Gamma_I^{(\mathfrak p)}}\zeta
    \left(u_{\Delta,z_s}^{\rm tot}\overline{\phi_\Delta}
       -z_s^{-2}u_{\Sigma,z_s}^{\rm tot}\overline{\phi_\Sigma}\right)ds,\qquad
 W_{z_s}[\zeta]&\in\mathcal V_0^{(\mathfrak p)}\cap X.
\end{aligned}
\label{eq:linearized}
\end{equation}
Uniformly on fixed positive coefficient bounds,
\begin{equation}
\begin{aligned}
 \|W_{z_s}[\zeta]\|_X&\le C_i\|\zeta\|_{L^2},\\
 \|U_{z_s+\zeta}^s-U_{z_s}^s-W_{z_s}[\zeta]\|_X
             &\le C_i\|\zeta\|_{L^\infty}^2
 \quad\text{for sufficiently small }\|\zeta\|_{L^\infty}.
\end{aligned}
\label{eq:derivativebounds}
\end{equation}
The first estimate in \eqref{eq:derivativebounds} ensures
that the Fr\'echet derivative $W_{z_s}:L^\infty\to X$
admits a unique bounded linear extension from $L^2$ to $X$.
\end{proposition}

\begin{proof}
The identity
$(z_s+\zeta)^{-1}=z_s^{-1}-z_s^{-2}\zeta
+\zeta^2/[z_s^2(z_s+\zeta)]$ gives the derivative of the form,
\begin{equation}
 a_{z_s}'[\zeta](U,\Phi)
 =-\frac{i}{2}\int_{\Gamma_I^{(\mathfrak p)}}\zeta
 \left(u_\Delta\overline{\phi_\Delta}
       -z_s^{-2}u_\Sigma\overline{\phi_\Sigma}\right)\,ds,
 \label{eq:aprime}
\end{equation}
with a remainder bounded in operator norm by
$C\|\zeta\|_{L^\infty}^2$. Coercivity gives a unique solution
$W_{z_s}[\zeta]\in\mathcal V_0^{(\mathfrak p)}$ of
\eqref{eq:linearized}. Interior and outer-boundary tests give
$W_{z_s}[\zeta]\in X$.

Set $\Delta U^s=U_{z_s+\zeta}^s-U_{z_s}^s$. Subtracting
\eqref{eq:total} at $z_s+\zeta$ and $z_s$ and using
\eqref{eq:linearized}, we obtain
\[
\begin{aligned}
 a_{z_s}^{(\mathfrak p)}(\Delta U^s-W_{z_s}[\zeta],\Phi)
 ={}&-\bigl(a_{z_s+\zeta}^{(\mathfrak p)}
       -a_{z_s}^{(\mathfrak p)}-a_{z_s}'[\zeta]\bigr)
       (U_{z_s+\zeta}^{\rm tot},\Phi)
    -a_{z_s}'[\zeta](\Delta U^s,\Phi).
\end{aligned}
\]
By \eqref{eq:coefficient-continuity},
$\|\Delta U^s\|_X\le C_i\|\zeta\|_{L^\infty}$. The form
remainder bounds the first term on the right, and
\eqref{eq:aprime} together with this field estimate bounds the
second, both by $C_i\|\zeta\|_{L^\infty}^2\|\Phi\|_{H^1}$.
Coercivity gives the second estimate in \eqref{eq:derivativebounds}.
H\"older with exponents $2,4,4$ in \eqref{eq:linearized} gives
the first estimate.

To compare $W_{z_s}[\zeta]$ and $W_{w_s}[\zeta]$, we subtract
\eqref{eq:linearized} at the two coefficients. We use
\eqref{BV form operator norm continuity} with $q=2$ for the form
difference, $|z_s^{-2}-w_s^{-2}|\le C|z_s-w_s|$ in the differentiated
boundary term, and \eqref{eq:coefficient-continuity} for the field
difference. H\"older and coercivity then give
\begin{equation}
 \|W_{z_s}-W_{w_s}\|_{\mathcal L(L^\infty,X)}
 \le C_i\|z_s-w_s\|_{L^2}.
 \label{eq:derivativecontinuity}
\end{equation}
\end{proof}

Let $j(z_s):=\tfrac12\|\mathcal F(z_s)-d\|_{\mathcal Y_{\rm obs}}^2$
be the data term in \eqref{eq:inverse}. Since $\mathcal O$ is bounded and linear, \eqref{eq:observations}
gives $D\mathcal F(z_s)[\zeta]=\mathcal O W_{z_s}[\zeta]$.
Applying the chain rule to $j$ gives
$Dj(z_s)[\zeta]=\Re\langle\mathcal O W_{z_s}[\zeta],
\mathcal F(z_s)-d\rangle_{\mathcal Y_{\rm obs}}$,
where $\langle\cdot,\cdot\rangle_{\mathcal Y_{\rm obs}}$ is the
inner product, linear in its first argument. To express this
derivative using \eqref{eq:linearized}, we define the adjoint
field $P_{z_s}\in\mathcal V_0^{(\mathfrak p)}$ by
\begin{equation}
 a_{z_s}^{(\mathfrak p)}(V,P_{z_s})
 =\langle\mathcal O V,\mathcal F(z_s)-d\rangle_{\mathcal Y_{\rm obs}},
 \qquad V\in\mathcal V_0^{(\mathfrak p)}.
 \label{eq:adjoint}
\end{equation}
Conjugating \eqref{eq:adjoint} and multiplying by $-i$ gives
a coercive form by \eqref{common complex coercivity PIM}.
Since $\mathcal O$ is bounded, Lax--Milgram gives a unique $P_{z_s}$.

\begin{corollary}
\label{cor:gradient}
For a fixed incidence and every real $\zeta\in L^\infty$,
\begin{equation}
\begin{aligned}
 Dj(z_s)[\zeta]
 =\int_{\Gamma_I^{(\mathfrak p)}}g_{z_s}\zeta\,ds,\qquad
 g_{z_s}
 =\Re\left\{\frac i2
   \left(u_{\Delta,z_s}^{\rm tot}\overline{p_{\Delta,z_s}}
       -z_s^{-2}u_{\Sigma,z_s}^{\rm tot}
                                      \overline{p_{\Sigma,z_s}}\right)\right\}
       \in L^2(\Gamma_I^{(\mathfrak p)}).
\end{aligned}
\label{eq:gradient}
\end{equation}
\end{corollary}
\begin{proof}
Taking $V=W_{z_s}[\zeta]$ in \eqref{eq:adjoint} gives
$Dj(z_s)[\zeta]=\Re a_{z_s}^{(\mathfrak p)}
(W_{z_s}[\zeta],P_{z_s})$.
Taking $\Phi=P_{z_s}$ in \eqref{eq:linearized} then gives
\eqref{eq:gradient}.
Products of two $H^{1/2}$ traces belong to $L^2$ in dimension one.
\end{proof}

\subsection{Uniform consistency of differentiated MFS states}

\begin{lemma}
\label{lem:compactW}
For every finite $M$, the family
\begin{equation}
 \{W_{z_s}[\zeta]:z_s\in\mathcal K_M,\ 
                           \|\zeta\|_{L^\infty}\le1\}
 \label{eq:Wfamily}
\end{equation}
is relatively compact in $X$.
\end{lemma}
\begin{proof}
The incident field is fixed, so $W_{z_s}[\zeta]$ is also the
derivative of $U_{z_s}^{\rm tot}$. For
$W_{z_s}[\zeta]=(w_L,w_R)^T$, write $w_\Sigma=w_L+w_R$ as in
\eqref{sum difference variables}. Since
$W_{z_s}[\zeta]\in\mathcal V_0^{(\mathfrak p)}$ by
\eqref{eq:linearized}, we have
$w_\Sigma|_{\Gamma_P^{(\mathfrak p)}}=0$.

By \eqref{eq:physical-data}, the total field satisfies
\eqref{normalized obstacle conditions} with zero data.
Differentiating the last two conditions and moving the terms
from the derivatives of $z_s$ and $z_s^{-1}$ to the right-hand
side gives, in the data notation of
\eqref{normalized obstacle conditions}, $ 
 \widehat{\mathcal B}_{\mathfrak p,z_s}W_{z_s}[\zeta]=(0,\rho,\sigma)$,
where $\rho$ and $\sigma$ act by integration against
$-i\zeta u_{\Delta,z_s}^{\rm tot}$ and
$i z_s^{-2}\zeta u_{\Sigma,z_s}^{\rm tot}$, respectively, on
$\Gamma_I^{(\mathfrak p)}$.
These two functions are uniformly bounded in $L^2$ by
$\|\zeta\|_{L^\infty}\le1$, the uniform bound on $z_s^{-1}$,
and the trace bound for $U_{z_s}^{\rm tot}$ on $\mathcal K_M$.

The embedding of these $L^2$ data into
$H^{-1/2}(\partial D)\times\mathbb T_{\mathfrak p}'$ is compact:
it is the adjoint of the compact trace embeddings into $L^2$.
From any sequence choose $z_{s,j}\to z_s$ in $L^2$ and a convergent
subsequence of the right-hand sides in the compatible data space.
The inverses of the boundary maps converge in operator norm by
\eqref{eq:Buniform}, \eqref{eq:coefficient-continuity} and the
resolvent identity. Applying them proves compactness.
\end{proof}

\begin{theorem}
\label{thm:C1MFS}
For the continuous residual solver \eqref{eq:stateLS} and each fixed
$M\ge0$, we have, as $N\to\infty$,
\begin{equation}
 \sup_{z_s\in\mathcal K_M}
 \|D\mathcal F_N(z_s)-D\mathcal F(z_s)\|
   _{\mathcal L(L^\infty,\mathcal Y_{\rm obs})}
 \longrightarrow 0.
 \label{eq:C1MFS}
\end{equation}
The same convergence holds when $\eta_N\|c\|_2^2$ is added to the
squared residual in \eqref{eq:stateLS}, with $\eta_N\ge0$ and
$\eta_N\to0$.
\end{theorem}

\begin{proof}
In a fixed basis of $X_N$, the equations for the minimizer in
\eqref{eq:stateLS} form an invertible linear system by
\eqref{eq:Buniform}. Its coefficients and right-hand side are
continuously Fr\'echet differentiable in $z_s$ by
\eqref{normalized obstacle conditions} and \eqref{eq:physical-data}.
Hence $U_{z_s,N}^s$ is continuously Fr\'echet differentiable.

We suppress the fixed subscript $\mathfrak p$ on the boundary map
in this proof. The minimizer in \eqref{eq:stateLS} satisfies
\begin{equation}
 \langle\widehat{\mathcal B}_{z_s}U_{z_s,N}^s-\widehat F_{z_s},
        \widehat{\mathcal B}_{z_s}V_N\rangle_{\widehat{\mathbb Y}_{\mathfrak p}}
 =0,\qquad V_N\in X_N.
 \label{eq:stateLS-orthogonality}
\end{equation}
Put $W_N=DU_{z_s,N}^s[\zeta]$. Differentiating
\eqref{eq:stateLS-orthogonality} in the direction $\zeta$, with
$V_N$ fixed, gives
\begin{equation}
\begin{aligned}
 &\langle\widehat{\mathcal B}_{z_s}W_N
       +\widehat{\mathcal B}_{z_s}'[\zeta]U_{z_s,N}^s
       -\widehat F_{z_s}'[\zeta],
        \widehat{\mathcal B}_{z_s}V_N\rangle_{\widehat{\mathbb Y}_{\mathfrak p}} +
 \langle\widehat{\mathcal B}_{z_s}U_{z_s,N}^s-\widehat F_{z_s},
        \widehat{\mathcal B}_{z_s}'[\zeta]V_N\rangle_{\widehat{\mathbb Y}_{\mathfrak p}}
 =0.
\end{aligned}
\label{eq:diffnormal}
\end{equation}

Let $W=W_{z_s}[\zeta]$ and let $\Pi_{z_s,N}W\in X_N$ minimize
$\|\widehat{\mathcal B}_{z_s}(V_N-W)\|_{\widehat{\mathbb Y}_{\mathfrak p}}^2$
over $V_N\in X_N$. Differentiating \eqref{eq:physical-data} gives
$\widehat F_{z_s}'[\zeta]
-\widehat{\mathcal B}_{z_s}'[\zeta]U_{z_s}^s
=\widehat{\mathcal B}_{z_s}W$.
We subtract the orthogonality equation for $\Pi_{z_s,N}W$
from \eqref{eq:diffnormal} and test with $V_N=W_N-\Pi_{z_s,N}W$.
By \eqref{eq:Buniform} and the bound
$\|\widehat{\mathcal B}_{z_s}'[\zeta]\|
_{\mathcal L(X,\widehat{\mathbb Y}_{\mathfrak p})}
\le C\|\zeta\|_{L^\infty}$ from
\eqref{normalized obstacle conditions}, we obtain
$\|W_N-\Pi_{z_s,N}W\|_X\le
C\|\zeta\|_{L^\infty}\|U_{z_s,N}^s-U_{z_s}^s\|_X$.
Using \eqref{eq:Buniform} to bound the projection error and applying
the triangle inequality, we obtain
\begin{equation}
 \|W-W_N\|_X
 \le C\left[
   \inf_{V_N\in X_N}\|W-V_N\|_X
   +\|\zeta\|_{L^\infty}\|U_{z_s}^s-U_{z_s,N}^s\|_X
 \right].
 \label{eq:derivativequasi}
\end{equation}
By Lemmas~\ref{lem:compactW} and \ref{lem:compactdensity}, the first
term tends to zero uniformly for $z_s\in\mathcal K_M$ and
$\|\zeta\|_{L^\infty}\le1$. The second term tends to zero uniformly
by Theorem~\ref{thm:uniformstate}. Boundedness of $\mathcal O$
then gives \eqref{eq:C1MFS}. 

For the penalized problem, denote the minimizing field by
$U_{z_s,N}^{s,\eta}$ and its derivative by
$W_N^\eta=DU_{z_s,N}^{s,\eta}[\zeta]$.
The same differentiability argument applies, since the penalty
adds a positive semidefinite matrix independent of $z_s$.
Let $\Pi_{z_s,N}^\eta W$ minimize
\[
 \|\widehat{\mathcal B}_{z_s}(V_N-W)\|
 _{\widehat{\mathbb Y}_{\mathfrak p}}^2
 +\eta_N\|c(V_N)\|_2^2,\qquad V_N\in X_N,
\]
where $c(V_N)$ is the MFS coefficient vector of $V_N$.
Differentiating the penalized normal equations and subtracting
the equation for $\Pi_{z_s,N}^\eta W$, as above, gives
\[
 \|W_N^\eta-\Pi_{z_s,N}^\eta W\|_X
 \le C\|\zeta\|_{L^\infty}
       \|U_{z_s,N}^{s,\eta}-U_{z_s}^s\|_X,
\]
since the additional quadratic term on the left is nonnegative.

For fixed $m$ and $N\ge m$, comparison with a best approximation
to $W$ in $X_m$, as in Proposition~\ref{prop:statepenalty},
gives
\[
 \|W-\Pi_{z_s,N}^\eta W\|_X^2
 \le C\inf_{V_m\in X_m}\|W-V_m\|_X^2+\eta_N C_m,
\]
where $C_m$ is independent of $N$, $z_s\in\mathcal K_M$
and $\|\zeta\|_{L^\infty}\le1$, by Lemma~\ref{lem:compactW}
and finite dimensionality of $X_m$.
Taking first $N\to\infty$ and then $m\to\infty$ yields uniform
convergence by Lemma~\ref{lem:compactdensity}.
Proposition~\ref{prop:statepenalty} and the triangle inequality
then give uniform convergence of $W_N^\eta$ to $W$.
Boundedness of $\mathcal O$ proves \eqref{eq:C1MFS}
also for the penalized solver.

\end{proof}

\begin{proposition}
\label{prop:stationary}
Fix $\alpha>0$. Suppose that $h_j\to0$, $N_j\to\infty$, and
$z_{s,j}\in\mathcal A_{h_j}$ with $\sup_j\TV(z_{s,j})<\infty$.
Assume that
\begin{equation}
 Dj_{N_j}(z_{s,j})[v_h-z_{s,j}]
 +\alpha\bigl(\TV(v_h)-\TV(z_{s,j})\bigr)\ge-o(1),
 \qquad v_h\in\mathcal A_{h_j},
 \label{eq:discreteVI}
\end{equation}
where $j_N(z_s):=\tfrac12\|\mathcal F_N(z_s)-d\|_{\mathcal Y_{\rm obs}}^2$
and the $o(1)$ is uniform over $v_h\in\mathcal A_{h_j}$.
Every $L^1$ accumulation point $z_s$ of $(z_{s,j})$ satisfies
\begin{equation}
 Dj(z_s)[v-z_s]+\alpha\bigl(\TV(v)-\TV(z_s)\bigr)\ge0,
 \qquad v\in\mathcal A.
 \label{eq:continuousVI}
\end{equation}
Every $L^1$-local minimizer of $J_\alpha$ on $\mathcal A$ also
satisfies \eqref{eq:continuousVI}.
\end{proposition}
\begin{proof}
Let $z_s$ be any $L^1$ accumulation point of $(z_{s,j})$ and
work along a subsequence converging to $z_s$. By
Lemma~\ref{lem:BVcompact}, the limit belongs to $\mathcal A$.
For any $v\in\mathcal A$, let $v_{h_j}$ be its cell averages on
the partition defining $\mathcal A_{h_j}$. By
Lemma~\ref{lem:BV cell averages}, $v_{h_j}\to v$ in $L^1$ and
$\TV(v_{h_j})\to\TV(v)$. The coefficient bounds also give
$z_{s,j}\to z_s$ and $v_{h_j}\to v$ in $L^2$.

Put $\zeta_j=v_{h_j}-z_{s,j}$. By the chain rule,
\eqref{eq:uniformstate}, \eqref{eq:C1MFS},
\eqref{eq:coefficient-continuity} and \eqref{eq:derivativecontinuity},
we have $Dj_{N_j}(z_{s,j})\to Dj(z_s)$ in the operator norm on
$L^\infty$. Using \eqref{eq:gradient}, we obtain
\[
\begin{aligned}
 &Dj_{N_j}(z_{s,j})[\zeta_j]-Dj(z_s)[v-z_s] =
 \bigl(Dj_{N_j}(z_{s,j})-Dj(z_s)\bigr)[\zeta_j]
 +\int_{\Gamma_I^{(\mathfrak p)}}g_{z_s}
           \bigl(\zeta_j-(v-z_s)\bigr)\,ds
 \longrightarrow0.
\end{aligned}
\]
The first term tends to zero because $\zeta_j$ is uniformly bounded
in $L^\infty$. The integral tends to zero because $g_{z_s}\in L^2$
and $\zeta_j\to v-z_s$ in $L^2$.

Rearranging \eqref{eq:discreteVI} with $v_h=v_{h_j}$, passing to
the limit and using \eqref{eq:TVlsc}, we obtain
\[
 \alpha\TV(z_s)
 \le \alpha\liminf_{j\to\infty}\TV(z_{s,j})
 \le Dj(z_s)[v-z_s]+\alpha\TV(v).
\]
This proves \eqref{eq:continuousVI} for every $L^1$ accumulation
point of $(z_{s,j})$.

Finally, let $z_s$ be an $L^1$-local minimizer of $J_\alpha$ on
$\mathcal A$. For $v\in\mathcal A$, set $z_t=(1-t)z_s+tv$.
By convexity of $\mathcal A$, $z_t\in\mathcal A$ for $0\le t\le1$.
Local minimality and convexity of $\TV$ give, for small $t>0$,
\[
 0\le \frac{J_\alpha(z_t)-J_\alpha(z_s)}{t}
 \le \frac{j(z_t)-j(z_s)}{t}
      +\alpha\bigl(\TV(v)-\TV(z_s)\bigr).
\]
Letting $t\downarrow0$ proves the assertion for local minimizers.
\end{proof}

\section{Coefficient convergence and recovery of jumps}
\label{sec:jumps}
Corollary~\ref{cor:full-data-recovery} gives convergence in $L^1$
and convergence of the total variations. The following example motivates the additional assumptions used below for the recovery of jumps.

\begin{example}
On $(-1,1)$, let $z_s=1+\mathbf 1_{(0,1)}$. Let $z_{s,n}$
be one on $s\le -1/n$, two on $s\ge 1/n$, and linear between
these points. Then $
 \|z_{s,n}-z_s\|_{L^1}=\frac{1}{2n},
 \qquad
 \TV(z_{s,n})=\TV(z_s)=1$.
Every $z_{s,n}$ is continuous, whereas $z_s$ has a jump at $s=0$.
\end{example}

\begin{proof}
The graph of $|z_{s,n}-z_s|$ consists, where it is nonzero,
of two triangles of base $1/n$ and height $1/2$. Their total
area is $1/(2n)$. Both coefficients are nondecreasing from
one to two, so each has total variation one.
\end{proof}

We next give conditions under which the $L^1$ error controls
the number and locations of the jumps.
On a fixed interval $(a,b)$ define $\mathcal C$ to consist of
coefficients with values in $[z_*,z^*]$, at most $m_{\max}$ jumps,
all intervals between consecutive jumps and endpoints of length
at least $d_0>0$, jump magnitudes at least $\kappa_0>0$, and
Lipschitz constant at most $L_0$ on every open continuity interval.
Set $r_*=\min\{d_0/4,\kappa_0/(8L_0)\}$ for $L_0>0$
and $r_*=d_0/4$ for $L_0=0$.
\begin{theorem}
\label{thm:jump}
Let $\mathcal C$ and $r_*$ be as defined above.
Then $\mathcal C$ is compact in $L^1(a,b)$. If
$z_s,w_s\in\mathcal C$ and
$E:=\|z_s-w_s\|_{L^1}<\kappa_0r_*/2$, their jump counts agree,
and their jumps admit a unique local matching satisfying
\begin{equation}
 |p_j-\widehat p_j|\le 2E/\kappa_0
 \qquad\text{for every matched pair}.
 \label{eq:jumplocation}
\end{equation}
The statement includes a zero-jump coefficient.
\end{theorem}

\begin{proof}
Let $(z_{s,n})$ be a sequence in $\mathcal C$. Since the number of
jumps is at most $m_{\max}$, we pass to a subsequence with a fixed
number $m$ of jumps. Write their ordered positions as
$p_{n,1}<\cdots<p_{n,m}$ and set $p_{n,0}=a$, $p_{n,m+1}=b$.
By compactness of $[a,b]^m$, a further subsequence satisfies
$p_{n,j}\to p_j$ for every $j$. In particular,
$p_{j+1}-p_j=\lim_n(p_{n,j+1}-p_{n,j})\ge d_0$. On each interval between consecutive positions, set
\[
 v_{n,j}(t)=z_{s,n}\bigl(p_{n,j}+t(p_{n,j+1}-p_{n,j})\bigr),
 \qquad 0<t<1,\quad j=0,\ldots,m,
\]
and extend $v_{n,j}$ continuously to $[0,1]$. These functions are
uniformly bounded and have Lipschitz constants at most
$L_0(p_{n,j+1}-p_{n,j})$. By Arzel\`a--Ascoli, a further subsequence
converges uniformly to $v_j$ for every $j$. Define the limit on
$(p_j,p_{j+1})$ by
$z_s(s)=v_j((s-p_j)/(p_{j+1}-p_j))$. The bound on the Lipschitz
constants passes to the limit, so $z_s$ has Lipschitz constant at
most $L_0$ on each such interval. At each $p_j$, $1\le j\le m$,
$ |v_j(0)-v_{j-1}(1)|
 =\lim_{n\to\infty}|v_{n,j}(0)-v_{n,j-1}(1)|
 \ge\kappa_0$.
Thus $z_s\in\mathcal C$. Away from the limiting jump positions,
the rescaled coordinates converge, so $z_{s,n}(s)\to z_s(s)$.
The uniform coefficient bounds then give convergence in $L^1(a,b)$
by dominated convergence.

Let $p$ be a jump of $z_s$ and suppose that $w_s$ has no jump in
$(p-r,p+r)$, where $0<r\le r_*$. For $0<t<r$, the Lipschitz bounds
give $|z_s(p+t)-z_s(p-t)|\ge\kappa_0-2L_0t$ and
$|w_s(p+t)-w_s(p-t)|\le 2L_0t$. The triangle inequality gives
$ |z_s(p+t)-w_s(p+t)|+|z_s(p-t)-w_s(p-t)|
 \ge \kappa_0-4L_0t$.
Integrating from $0$ to $r$, we obtain
\[
 E\ge \int_0^r(\kappa_0-4L_0t)\,dt
   =\kappa_0r-2L_0r^2\ge \kappa_0r/2.
\]
Since $E<\kappa_0r_*/2$, taking $r=r_*$ shows that $w_s$ has a
jump within distance $r_*$ of $p$. If the distance to the nearest
jump is positive, taking $r$ equal to that distance gives the
bound $2E/\kappa_0$. The bound also holds when the distance is zero.
Interchanging $z_s$ and $w_s$ gives a neighbour within $r_*$ for
every jump of either coefficient. Since $2r_*<d_0$, each neighbour
is unique, so these pairings give a bijection satisfying
\eqref{eq:jumplocation}. If one coefficient has no jumps, the
other has none either.
\end{proof}

\begin{corollary}
\label{cor:identifiable}
Let $\mathcal C$ and $r_*$ be as in Theorem~\ref{thm:jump},
and suppose that the observation map $\mathcal F$ is injective
on $\mathcal C$. For $t\ge0$, define
\[
 \omega(t)=\sup\bigl\{\|z_s-w_s\|_{L^1(a,b)}:
 z_s,w_s\in\mathcal C,\ 
 \|\mathcal F(z_s)-\mathcal F(w_s)\|\le t\bigr\}.
\]
Then $\omega(t)\to0$ as $t\downarrow0$. Let $z_s^\dagger\in\mathcal C$ be the true impedance,
$\widehat z_s\in\mathcal C$ an approximation to $z_s^\dagger$,
and $d$ the measured data. Suppose that
\[
 \|\mathcal F(z_s^\dagger)-d\|\le\delta,\qquad
 \|\mathcal F_N(\widehat z_s)-d\|\le\tau,\qquad
 \|\mathcal F_N(\widehat z_s)-\mathcal F(\widehat z_s)\|
 \le\varepsilon_N.
\]
Then
\begin{equation}
 \|\widehat z_s-z_s^\dagger\|_{L^1(a,b)}
 \le\omega(\tau+\delta+\varepsilon_N).
 \label{eq:conditionalinverse}
\end{equation}
If $\omega(\tau+\delta+\varepsilon_N)<\kappa_0r_*/2$, then
$\widehat z_s$ and $z_s^\dagger$ have the same number of jumps.
Their jumps admit a unique local matching, with the distance
between the two locations in each pair at most
$2\omega(\tau+\delta+\varepsilon_N)/\kappa_0$.
\end{corollary}

\begin{proof}
If $\omega(t)$ did not tend to zero, there would be $\epsilon>0$,
$t_n\downarrow0$, and $z_{s,n},w_{s,n}\in\mathcal C$ with
$\|z_{s,n}-w_{s,n}\|_{L^1(a,b)}\ge\epsilon$ and
$\|\mathcal F(z_{s,n})-\mathcal F(w_{s,n})\|\le t_n$.
By compactness of $\mathcal C\times\mathcal C$, a common subsequence
converges in $L^1(a,b)\times L^1(a,b)$ to $(z_s,w_s)\in\mathcal C\times\mathcal C$.
The limits satisfy $\|z_s-w_s\|_{L^1(a,b)}\ge\epsilon$, while
continuity gives $\mathcal F(z_s)=\mathcal F(w_s)$, contradicting
injectivity.

By the triangle inequality and the three error estimates in the
statement,
\[
\begin{aligned}
 \|\mathcal F(\widehat z_s)-\mathcal F(z_s^\dagger)\|
 &\le \|\mathcal F(\widehat z_s)-\mathcal F_N(\widehat z_s)\|
      +\|\mathcal F_N(\widehat z_s)-d\|
      +\|d-\mathcal F(z_s^\dagger)\|
 \le \varepsilon_N+\tau+\delta.
\end{aligned}
\]
The definition of $\omega$ now gives \eqref{eq:conditionalinverse}.
If $\omega(\tau+\delta+\varepsilon_N)<\kappa_0r_*/2$,
Theorem~\ref{thm:jump} gives the conclusions about the jumps.
\end{proof}
For the full data in \eqref{eq:fullY}, injectivity on $\mathcal C$
for a known obstacle and a fixed partition follows from
Theorem~\ref{inv:knownD}.

\section{Shape reconstruction}
\label{sec:shape}
In this section, we study shape reconstruction for compact
families of obstacles and cracks, as well as for obstacles
described by radial boundary functions. We establish continuity
of the observation maps, uniform MFS approximation and convergence
results for the corresponding inverse problems.

\subsection{Compact families of shapes and partitions}
\label{sec:compact-families}

Let $\mathcal P\subset\mathbb R^m$ be compact. Let $D_{\rm ref}$ be
a connected Lipschitz obstacle with connected exterior and
$\overline{D_{\rm ref}}\subset B_R$. Assume that its boundary
partition satisfies \eqref{mixed junction measure} and has finitely
many junctions. For $p\in\mathcal P$, set $D_p=\Theta_p(D_{\rm ref})$,
where $\Theta_p$ is an orientation-preserving ambient $C^1$
diffeomorphism equal to the identity near $\partial B_R$. Assume that
$p\mapsto\Theta_p$ is continuous in $C^1(\overline{B_R})$ and that
the derivatives of $\Theta_p$ and $\Theta_p^{-1}$ are uniformly bounded.

The PEC and impedance parts $\Gamma_{P,\rm ref}$ and
$\Gamma_{I,\rm ref}$ of $\partial D_{\rm ref}$ are transported
by $\Theta_p$, so that $\Gamma_{P,p}=\Theta_p(\Gamma_{P,\rm ref})$
and $\Gamma_{I,p}=\Theta_p(\Gamma_{I,\rm ref})$. The classes
$\mathcal A$, $\mathcal A_h$, and $\mathcal K_M$ are defined on
$\Gamma_{I,\rm ref}$. For $\zeta\in\mathcal A$, the impedance
on $\Gamma_{I,p}$ is $z_s=\zeta\circ\Theta_p^{-1}$. This change
of variables preserves the total variation on each impedance component.

Let $\mathcal F(p,\zeta)$ and $\mathcal F_N(p,\zeta)$ denote the full
observations \eqref{eq:fullY} of the exact and MFS scattered fields,
respectively. Write $(d_p,\rho_p,\sigma_p)$ for the residual in
\eqref{eq:stateLS}. To measure it in the norm of
\eqref{MFS compatible PIM exact data} on the reference boundary,
use $d_p\circ\Theta_p$ on $\Gamma_{P,\rm ref}$ and replace each
functional $g\in\{\rho_p,\sigma_p\}$ by
$\varphi\mapsto g(\varphi\circ\Theta_p^{-1})$ on its reference
test space. For measured data $d\in\mathcal Y_{\rm full}$, set
\begin{equation}
 J_{\alpha,h,N}(p,\zeta)
 =\tfrac12\|\mathcal F_N(p,\zeta)-d\|_{\mathcal Y_{\rm full}}^2
  +\alpha\TV(\zeta),\qquad
 (p,\zeta)\in\mathcal P\times\mathcal A_h .
 \label{eq:discreteinverse-geometry}
\end{equation}

\begin{proposition}
\label{prop:geometry}
Let $U_{p,\zeta}^s$ and $U_{p,\zeta,N}^s$ be the exact and MFS
scattered fields, and set $D_{R,\rm ref}=B_R\setminus\overline{D_{\rm ref}}$. If $p_j\to p$ in $\mathcal P$ and $\zeta_j\to\zeta$ in
$L^1(\Gamma_{I,\rm ref})$, with $\zeta_j,\zeta\in\mathcal A$, then
\[
 U_{p_j,\zeta_j}^s\circ\Theta_{p_j}
 \longrightarrow U_{p,\zeta}^s\circ\Theta_p
 \quad\text{in }[H^1(D_{R,\rm ref})]^2,\qquad
 \mathcal F(p_j,\zeta_j)\longrightarrow\mathcal F(p,\zeta)
 \quad\text{in }\mathcal Y_{\rm full}.
\]
The field convergence is uniform over the incident channels and directions in \eqref{eq:fullY}.

Transport the source curves and their sequences of points by
$\Theta_p$. Assume that the resulting exterior MFS spaces are dense
for each $p$ as in Lemma~\ref{lem:C added scalar H1 density}.
Then, for every $M\ge0$,
\[
 \sup_{(p,\zeta)\in\mathcal P\times\mathcal K_M}
 \|(U_{p,\zeta,N}^s-U_{p,\zeta}^s)\circ\Theta_p\|
         _{[H^1(D_{R,\rm ref})]^2}\longrightarrow0
 \qquad\text{as }N\to\infty,
\]
uniformly over the incident channels and directions in
\eqref{eq:fullY}.

For fixed $\alpha>0$, define $J_\alpha$ by replacing
$\mathcal F_N$ with $\mathcal F$ and $\mathcal A_h$ with $\mathcal A$
in \eqref{eq:discreteinverse-geometry}. Extend both functionals
by $+\infty$ outside their respective admissible sets.
The conclusions of Theorems~\ref{thm:inverseexist} and
\ref{thm:Gamma} hold in $\mathcal P\times L^1(\Gamma_{I,\rm ref})$.
\end{proposition}

\begin{proof}
We change variables by $y=\Theta_p(x)$ in \eqref{eq:total}
and write $\widetilde a_{p,\zeta}$ for the resulting form on
$D_{R,\rm ref}$. The test condition $\phi_\Sigma=0$ in
\eqref{common variational spaces PIM} is now imposed on
$\Gamma_{P,\rm ref}$. The right-hand side \eqref{eq:outerload}
is unchanged because $\Theta_p$ is the identity near $\partial B_R$.
The uniform bounds on $\Theta_p$ and its inverse give uniform
coercivity by \eqref{common complex coercivity PIM}.
In \eqref{common sesquilinear form PIM}, the volume measure becomes
$dy=\det D\Theta_p(x)\,dx$, and the gradient becomes
$\nabla_y v(\Theta_p(x))=D\Theta_p(x)^{-T}\nabla_x(v\circ\Theta_p)(x)$.
On the boundary, $ds_y=|D\Theta_p(x)\tau(x)|\,ds_x$, where $\tau$
is the unit tangent. The $C^1$ continuity of these changes of variables
and H\"older's inequality with exponents $2,4,4$ for the impedance
terms give
\[
 \|\widetilde a_{p_j,\zeta_j}-\widetilde a_{p,\zeta}\|
 \le C\bigl(\|\Theta_{p_j}-\Theta_p\|_{C^1(\overline{B_R})}
           +\|\zeta_j-\zeta\|_{L^2(\Gamma_{I,\rm ref})}\bigr)
\]
in the operator norm on the fixed test space. The second term
tends to zero by \eqref{BV L1 to L2 estimate}. Subtracting the
two equations \eqref{eq:total} and using uniform coercivity gives
convergence of the total fields in $[H^1(D_{R,\rm ref})]^2$.
The incident fields composed with $\Theta_{p_j}$ converge in the
same norm, so the scattered fields converge as well. This gives
convergence of the observations through their outer traces.
The estimates are uniform over the incidences in \eqref{eq:fullY},
and the incident fields depend continuously on the incident direction.

Let $X_N(p)$ be the span of the first $N$ transported sources
in each channel. The trace and lifting estimates on the reference
boundary, together with uniform coercivity, give \eqref{eq:Buniform}
uniformly in $p$ for the reference residual norm. Minimality in
\eqref{eq:stateLS} then gives
\[
 \|(U_{p,\zeta}^s-U_{p,\zeta,N}^s)\circ\Theta_p\|
 \le C\inf_{V_N\in X_N(p)}
        \|(U_{p,\zeta}^s-V_N)\circ\Theta_p\|,
\]
with both norms taken in $[H^1(D_{R,\rm ref})]^2$.

Fix an obstacle parameter $p$, an impedance $\zeta$ on the
reference boundary, and an incident wave. By density, there is
a finite MFS field $V$ with
$\|(U_{p,\zeta}^s-V)\circ\Theta_p\|<\varepsilon$.
For nearby choices of obstacle, impedance and incident wave,
we use the same coefficients and move the sources with the
obstacle. By continuity, the error in the reference norm
remains below $2\varepsilon$. A finite cover of
$\mathcal P\times\mathcal K_M\times\{L,R\}\times S^1$ gives one $N$
containing all the source indices used. This proves uniform convergence.

For fixed $N$, the boundary data of each transported kernel and
of the incident field vary continuously in the reference norm.
This follows from smoothness near the boundary and the same
estimate for the impedance terms. The equations for the minimizer
in \eqref{eq:stateLS} therefore depend continuously on the parameters
and are invertible by \eqref{eq:Buniform} and linear independence
of the source fields. Thus $\mathcal F_N$ is continuous for fixed $N$.

Since $\alpha>0$, bounded functional values give a uniform bound
on $\TV(\zeta)$, so the corresponding pairs belong to a compact
set $\mathcal P\times\mathcal K_M$. For fixed $h$ and $N$, the
minimum is attained by continuity in the parameters and cell
values and compactness of their admissible set.

Let $(p_j,\zeta_j)\to(p,\zeta)$. If the liminf of the functional
values is finite, pass to a subsequence along which the values
converge to it. The bounded values place the coefficients in a
common $\mathcal K_M$, which also contains $\zeta$ by
Lemma~\ref{lem:BVcompact}. Uniform MFS convergence on
$\mathcal P\times\mathcal K_M$ and continuity of $\mathcal F$
give $\mathcal F_{N_j}(p_j,\zeta_j)\to\mathcal F(p,\zeta)$ along
this subsequence. Together with \eqref{eq:TVlsc}, this gives
\[
 J_\alpha(p,\zeta)
 \le \liminf_{j\to\infty}J_{\alpha,h_j,N_j}(p_j,\zeta_j).
\]
For the limsup inequality at $(p,\zeta)\in\mathcal P\times\mathcal A$,
we keep $p$ fixed and take the cell averages $\zeta_{h_j}$.
Lemma~\ref{lem:BV cell averages} and uniform MFS convergence give
$J_{\alpha,h_j,N_j}(p,\zeta_{h_j})\to J_\alpha(p,\zeta)$.
Outside $\mathcal P\times\mathcal A$, the limsup inequality holds
with the constant sequence because $J_\alpha=+\infty$.
The existence and minimizer conclusions now follow as in
Theorems~\ref{thm:inverseexist} and \ref{thm:Gamma}.
\end{proof}

\begin{remark}
\label{rem:prescribed-zeta}
Let $\zeta\in\mathcal A$ be prescribed. Then
$p\mapsto\mathcal F(p,\zeta)$ is continuous on the compact set
$\mathcal P$ and
$\sup_{p\in\mathcal P}\|\mathcal F_N(p,\zeta)-\mathcal F(p,\zeta)\|_{\mathcal Y_{\rm full}}\to0$
as $N\to\infty$. Hence the conclusions of
Proposition~\ref{prop:geometry} hold with $\alpha=0$ for the functionals
$p\mapsto\frac12\|\mathcal F_N(p,\zeta)-d\|_{\mathcal Y_{\rm full}}^2$
on $\mathcal P$. The proof uses only the convergence of the outer
traces. The same statements therefore hold for every observation space
$\mathcal Y_{\rm obs}$ of Section~\ref{sec:setting}.
\end{remark}

\begin{corollary}
\label{cor:full-data-shape}
Assume the hypotheses of Proposition~\ref{prop:geometry} and the
geometric, impedance and wave-number assumptions of Theorem~\ref{inv:support}.
Assume also that the obstacle and its
PEC--impedance partition determine $p$. Let
$(p^\dagger,\zeta^\dagger)\in\mathcal P\times\mathcal A$,
$M_0=\TV(\zeta^\dagger)$, and
$\|d_j-\mathcal F(p^\dagger,\zeta^\dagger)\|_{\mathcal Y_{\rm full}}
\le\delta_j\to0$. For $h_j\to0$ and $N_j\to\infty$, let
$\zeta^\dagger_{h_j}$ be the cell averages on the reference components
and put
\begin{equation}
 e_j=\|\mathcal F_{N_j}(p^\dagger,\zeta^\dagger_{h_j})
            -\mathcal F(p^\dagger,\zeta^\dagger)\|_{\mathcal Y_{\rm full}}.
 \label{eq:shape-approx-error}
\end{equation}
Then $e_j\to0$. Let $(\widehat p_j,\widehat\zeta_j)$ minimize
\eqref{eq:discreteinverse-geometry} with datum $d_j$ and parameters
$(\alpha_j,h_j,N_j)$ up to an error $\xi_j\ge0$ above the global
infimum. If $\alpha_j\downarrow0$ and
\begin{equation}
 \frac{(\delta_j+e_j)^2+\xi_j}{\alpha_j}\longrightarrow0,
 \label{eq:shape-regularization-choice}
\end{equation}
then $\widehat p_j\to p^\dagger$ in $\mathcal P$,
$\widehat\zeta_j\to\zeta^\dagger$ in $L^1(\Gamma_{I,\rm ref})$,
and $\TV(\widehat\zeta_j)\to\TV(\zeta^\dagger)$. 
The boundaries converge
in Hausdorff distance, and each transported PEC--impedance junction
converges to the corresponding junction of the target.
\end{corollary}
\begin{proof}
By Lemma~\ref{lem:BV cell averages}, $\zeta^\dagger_{h_j}\to\zeta^\dagger$
in $L^1$ and $\TV(\zeta^\dagger_{h_j})\le M_0$. Proposition~\ref{prop:geometry}
and continuity of $\mathcal F(p^\dagger,\cdot)$ therefore give $e_j\to0$.
Comparison with $(p^\dagger,\zeta^\dagger_{h_j})$, as in
Corollary~\ref{cor:full-data-recovery}, gives a vanishing data residual
and $\limsup_j\TV(\widehat\zeta_j)\le M_0$. By compactness, every
subsequence has a further subsequence converging in $\mathcal P\times L^1$
to some $(p,\zeta)$. Uniform MFS convergence on
$\mathcal P\times\mathcal K_{M_0+1}$ and joint continuity give
$\mathcal F(p,\zeta)=\mathcal F(p^\dagger,\zeta^\dagger)$. Continuity of the far fields in the incidence and observation directions then gives \eqref{inv:fulldata}. Theorem~\ref{inv:support} identifies the obstacle, its partition and the physical impedance. Hence $p=p^\dagger$. Composing both impedance coefficients with $\Theta_p$ gives $\zeta=\zeta^\dagger$ almost everywhere. This proves convergence of the whole sequence. Lower semicontinuity gives convergence of the variations. Since $\widehat p_j\to p^\dagger$, the maps $\Theta_{\widehat p_j}$ converge uniformly to $\Theta_{p^\dagger}$ on $\partial D_{\rm ref}$. Matching the images of each reference boundary point gives Hausdorff convergence of the boundaries. Applying the same argument to each reference junction gives
convergence to the corresponding target junction.
\end{proof}
The same framework covers a fixed obstacle with moving
PEC--impedance junctions, for example when the junctions
vary along disjoint compact subarcs of smooth boundary
portions away from corners.

\begin{proposition}
\label{prop:arc-family}
Let $\mathcal P\subset\mathbb R^m$ be compact. Let $\Gamma_{\rm ref}$ be
a crack with completion $\partial D_{\rm ref}$ as in
Section~\ref{sec:crack-forward}, with $\overline{D_{\rm ref}}\subset B_R$,
and let $\Theta_p$ be as in Section~\ref{sec:compact-families}, with each
$\Theta_p$ smooth. Put $\Gamma_p=\Theta_p(\Gamma_{\rm ref})$ and
$D_p=\Theta_p(D_{\rm ref})$. Let
$\zeta_p\in L^\infty(\Gamma_{\rm ref};\mathbb R)$ satisfy
$z_*\le\zeta_p\le z^*$, let $p\mapsto\zeta_p$ be continuous from
$\mathcal P$ into $L^1(\Gamma_{\rm ref})$, and prescribe the impedance
$\zeta_p\circ\Theta_p^{-1}$ on the plus face of $\Gamma_p$. Let the
sources $y_{A,n}^\pm(p)$, $n\ge1$, depend continuously on $p$, with
$y_{A,n}^+(p)\in D_p$ and $y_{A,n}^-(p)\notin\overline{D_p}$, and assume
that for each $p$ the MFS pairs \eqref{MFS crack approximations} are
dense in $\mathcal H_C$. Let $U_p^s$ be the crack solution and denote by
$e_p(V)=\mathcal B_{C,z_s}^{\mathrm{comp}}V
-F_C^{\mathrm{comp}}$
the compatible residual in \eqref{C added residual field estimate}
for the configuration corresponding to $p$.
Let $U_{p,N}^s$ minimize its norm over the first $N$ sources
of each family, with the residual measured on the reference
boundary as in Section~\ref{sec:compact-families}.
Set
$\mathcal F(p)=\mathcal O U_p^{s,+}$ and
$\mathcal F_N(p)=\mathcal O U_{p,N}^{s,+}$ in $\mathcal Y_{\rm obs}$.
Then $\mathcal F$ is continuous on $\mathcal P$ and
\[
 \sup_{p\in\mathcal P}
 \|\mathcal F_N(p)-\mathcal F(p)\|_{\mathcal Y_{\rm obs}}
 \longrightarrow0\qquad\text{as }N\to\infty .
\]
For $d\in\mathcal Y_{\rm obs}$ put
$J(p)=\frac12\|\mathcal F(p)-d\|_{\mathcal Y_{\rm obs}}^2$ and
$J_N(p)=\frac12\|\mathcal F_N(p)-d\|_{\mathcal Y_{\rm obs}}^2$. Then $J$
attains its minimum on $\mathcal P$ and
$\inf_{\mathcal P}J_N\to\min_{\mathcal P}J$. If
$J_N(p_N)\le\inf_{\mathcal P}J_N+\xi_N$ with $\xi_N\to0$, then every
accumulation point of $(p_N)$ minimizes $J$. The same conclusions hold if the squared residual norm is augmented by terms $|L_{i,p}(e_p(V))|^2$,
$i=1,\ldots,k$, where $L_{i,p}$ are bounded linear functionals on the residual space with operator norms bounded uniformly in $p$.
\end{proposition}

\begin{proof}
Change variables by $y=\Theta_p(x)$ in
\eqref{C scattered variational problem} and write $\widetilde a_p$ for
the resulting form. Composition with $\Theta_p$ preserves the matching
condition on $\Gamma_0$ and the condition $v_\Sigma^-=0$ on $\Gamma$,
so $\widetilde a_p$ acts on the spaces $\mathcal X^{(C)}$ and
$\mathcal V_0^{(C)}$ of the reference configuration. As in the proof of
Proposition~\ref{prop:geometry}, \eqref{C rotated coercivity} and the
uniform bounds on $\Theta_p$ and $\Theta_p^{-1}$ give coercivity
uniformly in $p$, and
\[
 \|\widetilde a_{p_j}-\widetilde a_p\|
 \le C\bigl(\|\Theta_{p_j}-\Theta_p\|_{C^1(\overline{B_R})}
           +\|\zeta_{p_j}-\zeta_p\|_{L^2(\Gamma_{\rm ref})}\bigr).
\]
The last term tends to zero as $p_j\to p$, since
$\|\zeta_{p_j}-\zeta_p\|_{L^2}^2\le(z^*-z_*)\|\zeta_{p_j}-\zeta_p\|_{L^1}$.
The data in \eqref{C physical incident data}, composed with
$\Theta_p$, depend continuously on $p$ in the corresponding
trace and dual norms. Using a fixed bounded lifting of the
Dirichlet datum on the reference configuration, the uniform
coercivity and continuity of $\widetilde a_p$ imply that
$p\mapsto U_p^s\circ\Theta_p$  is continuous in $[H^1(D_{R,\rm ref})]^2\times[H^1(D_{\rm ref})]^2$, and
$\mathcal F$ is continuous because $\Theta_p$ is the identity near
$\partial B_R$.
The proof of
Proposition~\ref{thm:C added general boundary stability} applies to
$\widetilde a_p$ and gives \eqref{C added general boundary stability}
in the reference norms with constants independent of $p$. 
For the augmented residual, we have
\[
 \|e_p(V)\|^2
 \le \|e_p(V)\|^2+\sum_{i=1}^k|L_{i,p}(e_p(V))|^2
 \le C\|e_p(V)\|^2,
\]
where $C$ is independent of $p$.
Thus, by minimality and
\eqref{C added general boundary stability},
\[
 \|(U_p^s-U_{p,N}^s)\circ\Theta_p\|
 \le C\inf_{V_N\in X_N(p)}
       \|(U_p^s-V_N)\circ\Theta_p\|,
\]
where $X_N(p)$ denotes the corresponding MFS trial space
and both field norms are taken in the reference space.
Fix $p\in\mathcal P$ and $\varepsilon>0$. By density there is a
finite MFS pair $V_p$ with
$\|(U_p^s-V_p)\circ\Theta_p\|<\varepsilon$ in the reference norm. For
$p'$ near $p$ let $V_{p'}$ have the same coefficients and the sources
$y_{A,n}^\pm(p')$. The points $\Theta_{p'}^{-1}(y_{A,n}^+(p'))$ remain in
a compact subset of $D_{\rm ref}$, and the points
$\Theta_{p'}^{-1}(y_{A,n}^-(p'))$ in a closed set disjoint from
$\overline{D_{\rm ref}}$. The chain rule then gives
$V_{p'}\circ\Theta_{p'}\to V_p\circ\Theta_p$ in the reference norm as
$p'\to p$. A finite cover of $\mathcal P$ gives one $N$ for all $p$,
which proves the uniform convergence.

Since $\mathcal F$ is bounded on $\mathcal P$, we have
$\sup_{\mathcal P}|J_N-J|\to0$. This gives
$\inf_{\mathcal P}J_N\to\min_{\mathcal P}J$. If $p_N\to p$ along a
subsequence, then
$J(p)=\lim J(p_N)=\lim J_N(p_N)=\min_{\mathcal P}J$.
\end{proof}

\subsection{Recovery of a radial boundary function}
\label{sec:radial-boundary}
We recover the radial function $\rho$ of an obstacle that is
star-shaped with respect to the origin. Put
$\mathbb T=\mathbb R/2\pi\mathbb Z$, $e(\theta)=(\cos\theta,\sin\theta)$,
and $D_\rho=\{t e(\theta):\theta\in\mathbb T,\ 0\le t<\rho(\theta)\}$.
The PEC and impedance conditions are assigned to fixed angular
intervals with finitely many junctions, as in
\eqref{mixed junction measure}. The impedance is prescribed as a
function of $\theta$ on the impedance intervals and satisfies
\eqref{BV admissible bounded coefficient}.
Karageorghis and Lesnic~\cite[Sec.~5.1]{RadialKarageorghisLesnic}
used radii at fixed angles and a quadratic penalty on successive
differences in acoustic MFS reconstruction.

Fix $0<r_-<r_+<R$ and $K>0$, and set
\begin{equation}
 \mathcal A_{\rm rad}=
 \{\rho\in W^{1,1}(\mathbb T):r_-\le\rho\le r_+,\ \
     \rho'\in BV(\mathbb T),\ \TV(\rho')\le K\}.
 \label{eq:radial-class}
\end{equation}
For each $\rho\in\mathcal A_{\rm rad}$, we use the unique continuous
function that agrees with $\rho$ almost everywhere. Corners are allowed.
The bound on $\TV(\rho')$ is a geometric assumption. The penalty
used below is $\TV(\rho)$. The arclength element can oscillate even when
the radial functions converge uniformly and their total variation
stays bounded. For example, on an interval of slope $b>0$, alternating
slopes $b+c$ and $b-c$ on equal half-cells, with $0<c<b$, leaves the
total variation on that interval unchanged. Strict convexity of
$v\mapsto(\rho^2+v^2)^{1/2}$ gives a larger limiting arclength than
that of the original arc.

For a periodic angular grid of maximum width $h$
denote by $I_h\rho$ the nodal interpolant affine in angle, and by
$\mathcal A_{{\rm rad},h}$ the elements of \eqref{eq:radial-class}
of this form.

\begin{lemma}
\label{lem:radial-compact}
The class $\mathcal A_{\rm rad}$ is compact in $W^{1,1}(\mathbb T)$.
On it $L^1$ convergence implies uniform and $W^{1,1}$ convergence.
Moreover $I_h\rho\in\mathcal A_{{\rm rad},h}$ and
\begin{equation}
 \begin{gathered}
 \|I_h\rho-\rho\|_\infty\le Kh,\quad
 \|(I_h\rho)'-\rho'\|_1\le h\TV(\rho'),\quad
 \TV(I_h\rho)=\sum_j|\rho(\theta_{j+1})-\rho(\theta_j)|\le\TV(\rho).
 \end{gathered}
 \label{eq:radial-interpolation}
\end{equation}
The sum includes the closing interval.
\end{lemma}
\begin{proof}
Since $\rho'$ is periodic with mean zero and $\TV(\rho')\le K$,
we have $\|\rho'\|_\infty\le K$. Thus the radial functions are
uniformly bounded and uniformly Lipschitz. From any sequence in
$\mathcal A_{\rm rad}$ we can extract a uniformly convergent
subsequence whose derivatives converge in $L^1$ by BV compactness.
The limit of the derivatives is the weak derivative of the
uniform limit, and lower semicontinuity of total variation shows
that the limit belongs to $\mathcal A_{\rm rad}$. This proves
compactness in $W^{1,1}$. If the original sequence converges
in $L^1$, every subsequential limit is the same, so the whole
sequence converges uniformly and in $W^{1,1}$.
Write $J_j=(\theta_j,\theta_{j+1})$ for the angular cells and
$x_j(t)=\theta_j+t|J_j|$ for $0<t<1$. The slope of $I_h\rho$
on $J_j$ is $m_j=\int_0^1\rho'(x_j(t))\,dt$. With cyclic indices,
\[
 \TV((I_h\rho)')
 =\sum_j|m_{j+1}-m_j|
 \le\int_0^1\sum_j
    |\rho'(x_{j+1}(t))-\rho'(x_j(t))|\,dt
 \le\TV(\rho').
\]
The last inequality follows because the points $x_j(t)$ are
cyclically ordered for each $t$. Linear interpolation preserves
the bounds $r_-\le I_h\rho\le r_+$, so
$I_h\rho\in\mathcal A_{{\rm rad},h}$.

On each cell, $I_h\rho$ is a convex combination of the endpoint
values of $\rho$. The Lipschitz bound therefore gives
$\|I_h\rho-\rho\|_\infty\le Kh$. Applying the cellwise averaging
estimate from the proof of Lemma~\ref{lem:BV cell averages} to
$\rho'$ gives $\|(I_h\rho)'-\rho'\|_1\le h\TV(\rho')$.

For the last estimate in \eqref{eq:radial-interpolation}, we use
that $I_h\rho$ is monotone on each cell and agrees with $\rho$
at the nodes. Summing its variation over the cells, including
the closing interval, gives
\begin{equation*}
 \TV(I_h\rho)
 =\sum_j|\rho(\theta_{j+1})-\rho(\theta_j)|
 \le\TV(\rho).
\end{equation*}
\end{proof}
We choose $a\in(r_-,r_+)$ and $r_+<R_0<R$. On the reference domain
$\Omega_*=B_R\setminus\overline{B_a}$, the map
$T_\rho(te(\theta))=g_\rho(t,\theta)e(\theta)$ is defined by
\begin{equation}
 g_\rho(t,\theta)=
 \begin{cases}
 \rho(\theta)+(R_0-\rho(\theta))(t-a)/(R_0-a), & a\le t\le R_0,\\
 t, & R_0\le t\le R.
 \end{cases}
 \label{eq:radial-map}
\end{equation}
Fix $0<s<r_-$ and a finite set $\mathcal K\subset(0,1)$. In each
channel, fix a sequence $(\theta_n)_{n\ge1}$ of distinct angles in
$\mathbb T$ and, for each $n$, a rule
$\sigma_n(\rho)\in\{s\}\cup\{\kappa\rho(\theta_n):\kappa\in\mathcal K\}$
that does not depend on $\rho$. The source points are
\begin{equation}
 y_{A,n}(\rho)=\sigma_n(\rho)\,e(\theta_n),\qquad n\ge1.
 \label{eq:radial-sources}
\end{equation}
We assume that the angles $\theta_n$ with $\sigma_n(\rho)=s$, or those
with $\sigma_n(\rho)=\kappa\rho(\theta_n)$ for one fixed
$\kappa\in\mathcal K$, are dense in $\mathbb T$. Then, for every
$\rho\in\mathcal A_{\rm rad}$, the source points are pairwise distinct
and contain a dense subset of a closed Lipschitz curve inside $D_\rho$.
The exterior density proof of
Lemma~\ref{lem:C added scalar H1 density} applies to this curve. It
uses the vanishing of the potential $W$ on the curve and uniqueness
for the interior Dirichlet problem in the Lipschitz domain it encloses.
By the bounds on $\rho$ and $\rho'$,
\begin{equation*}
 \inf_{\rho\in\mathcal A_{\rm rad}}\ \inf_{n\ge1}\
 \dist\bigl(y_{A,n}(\rho),\partial D_\rho\bigr)>0 .
\end{equation*}
The observations of the exact scattered field and of the MFS
minimizer in \eqref{eq:stateLS} are denoted by $\mathcal F(\rho)$
and $\mathcal F_N(\rho)$, respectively. The residual is measured in
the norm of \eqref{MFS compatible PIM exact data} on $\partial B_a$.
Trace values and boundary functionals are transferred as in
Section~\ref{sec:compact-families}, with $T_\rho$ in place of $\Theta_p$.

\begin{proposition}
\label{prop:radial-forward}
Assume \eqref{complex wave numbers}. Let $\rho_j,\rho\in\mathcal A_{\rm rad}$
with $\rho_j\to\rho$ in $L^1(\mathbb T)$. Then the exact scattered
fields satisfy
\[
 U_{\rho_j}^s\circ T_{\rho_j}
 \longrightarrow U_\rho^s\circ T_\rho
 \quad\text{in }[H^1(\Omega_*)]^2.
\]
The observation maps $\mathcal F$ and $\mathcal F_N$ are continuous
on $\mathcal A_{\rm rad}$ in the $L^1(\mathbb T)$ topology for each
fixed $N$. Moreover,
\begin{equation}
 \sup_{\rho\in\mathcal A_{\rm rad}}
      \|\mathcal F_N(\rho)-\mathcal F(\rho)\|_{\mathcal Y_{\rm obs}}
 \longrightarrow0
 \qquad\text{as }N\to\infty.
 \label{eq:radial-MFS}
\end{equation}
The assertions also hold for the full incidence family of
\eqref{eq:fullY}, with the observation norm of $\mathcal Y_{\rm full}$.
\end{proposition}
\begin{proof}
In the orthonormal polar bases at $te(\theta)$ and at
$T_\rho(te(\theta))$, the derivative of \eqref{eq:radial-map} is given almost everywhere by
\[
 DT_\rho=
 \begin{pmatrix}
  \partial_t g_\rho & t^{-1}\partial_\theta g_\rho\\
  0 & t^{-1}g_\rho
 \end{pmatrix}.
\]
The bounds on $\rho$ and $\rho'$ give uniform bounds on the entries,
and the two diagonal entries are uniformly bounded away from zero.
The maps $T_\rho$ and their radial inverses are therefore uniformly
Lipschitz.

We change variables by $T_\rho$ in \eqref{eq:total}. On $\Omega_*$,
the condition $\phi_\Sigma=0$ from
\eqref{common variational spaces PIM} is imposed on the same angular
intervals for all $\rho$. The outer boundary terms are unchanged
because $T_\rho$ is the identity near $\partial B_R$. The coefficients
in the resulting integrals are
\[
 J_\rho=\det DT_\rho,\qquad
 A_\rho=J_\rho(DT_\rho)^{-1}(DT_\rho)^{-T},\qquad
 s_\rho=\sqrt{\rho^2+|\rho'|^2},
\]
where $s_\rho\,d\theta$ is the arclength element on $\partial D_\rho$.
By Lemma~\ref{lem:radial-compact}, these coefficients are uniformly
bounded and converge in measure when $\rho_j\to\rho$ in $L^1(\mathbb T)$.

Let $V_j=U_{\rho_j}^{\rm tot}\circ T_{\rho_j}$ and
$V=U_\rho^{\rm tot}\circ T_\rho$, and denote the corresponding
forms on $\Omega_*$ by $a_j$ and $a$. For a fixed incidence, we subtract the two equations \eqref{eq:total}
and test with $\Phi=V_j-V$. The uniform coercivity estimate
\eqref{common complex coercivity PIM} gives
\[
\begin{aligned}
 \|V_j-V\|_{[H^1(\Omega_*)]^2}
 &\le C\bigl(
       \|(A_{\rho_j}-A_\rho)\nabla V\|_{L^2(\Omega_*)} +\|(J_{\rho_j}-J_\rho)V\|_{L^2(\Omega_*)} +\|(s_{\rho_j}-s_\rho)V|_{\partial B_a}\|_{L^2(\partial B_a)}
       \bigr).
\end{aligned}
\]
Here $s_\rho$ is evaluated at the polar angle on $\partial B_a$.
Each term tends to zero because the coefficient differences
are uniformly bounded, converge in measure, and multiply a fixed
$L^2$ function. The chain rule also gives convergence of the incident
fields composed with $T_{\rho_j}$ in $H^1$. Subtracting these fields
gives convergence of the scattered fields and hence of their
observations. The same argument applies when the incident direction
varies, since the incident fields and the right-hand side
\eqref{eq:outerload} depend continuously on it.

The trace and lifting estimates on $\Omega_*$, together with
uniform coercivity, give \eqref{eq:Buniform} with constants
independent of $\rho$ in the reference norm. Thus, if $X_N(\rho)$
is the span of the first $N$ sources in each channel, minimality
in \eqref{eq:stateLS} gives
\[
 \|(U_\rho^s-U_{\rho,N}^s)\circ T_\rho\|_{[H^1(\Omega_*)]^2}
 \le C\inf_{V_N\in X_N(\rho)}
       \|(U_\rho^s-V_N)\circ T_\rho\|_{[H^1(\Omega_*)]^2}.
\]
Fix finitely many coefficients and let $V_\rho$ be the source sum
with poles \eqref{eq:radial-sources}. If $\rho_j\to\rho$ in
$L^1(\mathbb T)$, then $\rho_j\to\rho$ uniformly by
Lemma~\ref{lem:radial-compact}, so
$y_{A,n}(\rho_j)\to y_{A,n}(\rho)$ for each $n$. The poles stay at a
uniformly positive distance from the exterior domains. The chain rule
then gives $V_{\rho_j}\circ T_{\rho_j}\to V_\rho\circ T_\rho$ in
$[H^1(\Omega_*)]^2$. Hence a finite sum that
approximates the exact field at one shape and incidence also
approximates it at nearby shapes and incidences with the same
coefficients. The finite-cover argument in the proof of
Proposition~\ref{prop:geometry} gives one $N$ for the compact set
$\mathcal A_{\rm rad}\times\{L,R\}\times S^1$. This proves uniform
field convergence and \eqref{eq:radial-MFS}.

For fixed $N$, the boundary data of each source field and the
incident field vary continuously in the reference norm. For the
normal traces of these smooth fields, we use
\[
 n_\rho\,ds=(\rho e-\rho'e')\,d\theta,\qquad
 ds=s_\rho\,d\theta.
\]
The densities in these formulas converge in $L^2(\mathbb T)$ by
Lemma~\ref{lem:radial-compact} and the uniform bounds. The Dirichlet
traces converge by continuity of the trace map on $\Omega_*$.
The finite linear system for the minimizing coefficients in
\eqref{eq:stateLS} has continuous entries and is invertible by
linear independence of the source fields and \eqref{eq:Buniform}.
Its solution, and hence $\mathcal F_N$, depends continuously on
$\rho$. For fixed $N$, the same system depends continuously on the
incident direction through its right-hand side. Compactness
of the incidence set then gives continuity of $\mathcal F_N$
in $\mathcal Y_{\rm full}$.
\end{proof}

On the angular grid, we approximate $\mathcal F(\rho)$ by
$\mathcal F_N(I_h\rho)$. Let $\varepsilon_N$ denote the supremum
in \eqref{eq:radial-MFS}, and let $\omega$ be a modulus of
continuity of $\mathcal F$ on $\mathcal A_{\rm rad}$ in $L^1$.
By \eqref{eq:radial-interpolation},
$\|I_h\rho-\rho\|_{L^1(\mathbb T)}\le 2\pi Kh$.
The triangle inequality then gives
\begin{equation*}
 \sup_{\rho\in\mathcal A_{\rm rad}}\|\mathcal F_N(I_h\rho)-\mathcal F(\rho)\|
 \le\varepsilon_N+\omega(2\pi Kh).
\end{equation*}
For fixed $\alpha>0$ define
\begin{equation}
\begin{alignedat}{2}
 J_\alpha^{\rm rad}(\rho)
 &=\tfrac12\|\mathcal F(\rho)-d\|^2+\alpha\TV(\rho),
   &\enspace& \rho\in\mathcal A_{\rm rad},\\
 J_{\alpha,h,N}^{\rm rad}(\rho)
 &=\tfrac12\|\mathcal F_N(\rho)-d\|^2+\alpha\TV(\rho),
   &\enspace& \rho\in\mathcal A_{{\rm rad},h}.
\end{alignedat}
\label{eq:radial-functional}
\end{equation}
and extend each by $+\infty$ elsewhere in $L^1(\mathbb T)$.

\begin{theorem}
\label{thm:radial-Gamma}
For fixed $\alpha>0$, the functionals $J_\alpha^{\rm rad}$ and
$J_{\alpha,h,N}^{\rm rad}$ in \eqref{eq:radial-functional} attain
their minima. As $h\to0$ and $N\to\infty$, the family
$J_{\alpha,h,N}^{\rm rad}$ is equicoercive and $\Gamma$-converges
to $J_\alpha^{\rm rad}$ in $L^1(\mathbb T)$. Moreover,
$\min J_{\alpha,h,N}^{\rm rad}\to\min J_\alpha^{\rm rad}$,
and every $L^1(\mathbb T)$ accumulation point of approximate
global minimizers with minimization errors tending to zero is a minimizer
of $J_\alpha^{\rm rad}$.

For the full observations \eqref{eq:fullY}, under the assumptions
of Theorem~\ref{inv:support}, let
$d_j\to\mathcal F(\rho^\dagger)$ in $\mathcal Y_{\rm full}$ for
some $\rho^\dagger\in\mathcal A_{\rm rad}$. If $h_j\to0$,
$N_j\to\infty$ and $\alpha_j\downarrow0$, every sequence
$(\widehat\rho_j)$ of approximate global minimizers for
$(d_j,\alpha_j,h_j,N_j)$ with minimization errors tending to zero converges
to $\rho^\dagger$ uniformly and in $W^{1,1}(\mathbb T)$.
Moreover, $\TV(\widehat\rho_j)\to\TV(\rho^\dagger)$ and
$\partial D_{\widehat\rho_j}\to\partial D_{\rho^\dagger}$ in
Hausdorff distance.
\end{theorem}

\begin{proof}
By Lemma~\ref{lem:radial-compact}, $\mathcal A_{\rm rad}$ is compact
in $L^1(\mathbb T)$. For fixed $h$, the class
$\mathcal A_{{\rm rad},h}$ is its intersection with the closed
space of continuous functions that are affine on each angular cell,
so it is compact as well. Continuity of the observation maps and
lower semicontinuity of total variation give attainment of both
minima. All finite sublevel sets lie in $\mathcal A_{\rm rad}$,
which gives equicoercivity.

Let $\rho_j\to\rho$ in $L^1(\mathbb T)$. If the liminf of the
discrete functional values is finite, take a subsequence along
which the values converge to it. Then
$\rho_j\in\mathcal A_{{\rm rad},h_j}$ along this subsequence and
$\rho\in\mathcal A_{\rm rad}$ by compactness.
Proposition~\ref{prop:radial-forward} gives
$\mathcal F_{N_j}(\rho_j)\to\mathcal F(\rho)$. Together with lower
semicontinuity of total variation, this yields
\[
 J_\alpha^{\rm rad}(\rho)
 \le \liminf_{j\to\infty}J_{\alpha,h_j,N_j}^{\rm rad}(\rho_j).
\]
For the limsup inequality at $\rho\in\mathcal A_{\rm rad}$, take
$I_{h_j}\rho$. The estimates in \eqref{eq:radial-interpolation}
give convergence in $L^1$ and
$\TV(I_{h_j}\rho)\le\TV(\rho)$. Uniform MFS convergence and
continuity of $\mathcal F$ give convergence of the observation
term. Outside $\mathcal A_{\rm rad}$, the limsup inequality holds
with the constant sequence because $J_\alpha^{\rm rad}=+\infty$.
Convergence of the minimum values and the assertion for accumulation
points follow as in the proof of Theorem~\ref{thm:Gamma}.

For the full observations, write $J_j$ for
$J_{\alpha_j,h_j,N_j}^{\rm rad}$ with data $d_j$, and let
$\xi_j\to0$ be the minimization errors. Comparing with the
admissible function $I_{h_j}\rho^\dagger$ gives
\[
\begin{aligned}
 \tfrac12\|\mathcal F_{N_j}(\widehat\rho_j)-d_j\|_{\mathcal Y_{\rm full}}^2
 &\le J_j(\widehat\rho_j)
 \le J_j(I_{h_j}\rho^\dagger)+\xi_j
 \le \tfrac12\|\mathcal F_{N_j}(I_{h_j}\rho^\dagger)-d_j\|
                    _{\mathcal Y_{\rm full}}^2
       +\alpha_j\TV(\rho^\dagger)+\xi_j
 \longrightarrow0.
\end{aligned}
\]
The observation term tends to zero by \eqref{eq:radial-MFS},
\eqref{eq:radial-interpolation}, and convergence of the data.
By compactness and uniform MFS convergence, every $L^1$
accumulation point $\rho$ of $(\widehat\rho_j)$ satisfies
$\mathcal F(\rho)=\mathcal F(\rho^\dagger)$. Continuity in the
incidence and observation directions gives \eqref{inv:fulldata}.
Theorem~\ref{inv:support} then gives $D_\rho=D_{\rho^\dagger}$,
and the fixed centre gives $\rho=\rho^\dagger$.
Thus the whole sequence converges in $L^1$, and
Lemma~\ref{lem:radial-compact} gives uniform and $W^{1,1}$ convergence.
Since $\TV(\rho)=\|\rho'\|_{L^1(\mathbb T)}$ for
$\rho\in W^{1,1}(\mathbb T)$, the reverse triangle inequality gives $
 \bigl|\TV(\widehat\rho_j)-\TV(\rho^\dagger)\bigr|
 \le \|\widehat\rho_j'-(\rho^\dagger)'\|_{L^1(\mathbb T)}
 \longrightarrow 0$.
At each angle $\theta$, the boundary points
$\widehat\rho_j(\theta)e(\theta)$ and $\rho^\dagger(\theta)e(\theta)$
are at distance $|\widehat\rho_j(\theta)-\rho^\dagger(\theta)|$.
Matching the points at the same angle bounds the distance from
each point of either boundary to the other boundary. Thus $ 
 d_H(\partial D_{\widehat\rho_j},\partial D_{\rho^\dagger})
 \le \|\widehat\rho_j-\rho^\dagger\|_\infty
 \longrightarrow 0$.
\end{proof}

Compactness of $\mathcal A_{\rm rad}$ in $L^1(\mathbb T)$ follows
from Lemma~\ref{lem:radial-compact} and is independent of $\alpha$.
Thus the recovery result allows $h_j\to0$, $N_j\to\infty$ and
$\alpha_j\downarrow0$ independently.

\section{Boundary rows and local Green identities}
\label{sec:numerics}

\subsection{Continuous residuals and collocation}

Write $\Phi_{A,n}(x)=\Phi_A(x,y_{A,n})$ for the obstacle source fields.
At a perfectly conducting node, the two normalized columns for the $L$
and $R$ coefficients are
\begin{equation}
 \binom{\Phi_{L,n}}{\gamma_L^{-1}\partial_n\Phi_{L,n}},\qquad
 \binom{\Phi_{R,n}}{-\gamma_R^{-1}\partial_n\Phi_{R,n}}.
 \label{MFS perfect elementary vectors}
\end{equation}
At an impedance node they are
\begin{equation}
 \binom{\gamma_L^{-1}\partial_n\Phi_{L,n}+i z_s\Phi_{L,n}}
       {\gamma_L^{-1}\partial_n\Phi_{L,n}+i z_s^{-1}\Phi_{L,n}},\qquad
 \binom{-\gamma_R^{-1}\partial_n\Phi_{R,n}-i z_s\Phi_{R,n}}
       {\gamma_R^{-1}\partial_n\Phi_{R,n}+i z_s^{-1}\Phi_{R,n}}.
 \label{MFS impedance elementary vectors}
\end{equation}
The right-hand side is obtained by applying the same rows to $-U^i$.
In $P$ or $I$ only the corresponding rows are used, in $M$ both sets are
retained on their respective parts. The original matrix rows are recovered
by multiplying the first impedance row by $\lambda^{-1}$ and the second
by $-\lambda$. The rescaled equations have the same exact solutions. In least squares, the rescaling changes the weights of the corresponding
residuals. For $x\ne y$ the kernel derivative is
\begin{equation}
 \partial_{n_x}\Phi_A(x,y)
 =-\frac{i\gamma_A}{4}H_1^{(1)}(\gamma_A|x-y|)
            \frac{\hat n(x)\cdot(x-y)}{|x-y|}.
 \label{add:MFS explicit normal kernel}
\end{equation}
We choose collocation nodes away from corners, boundary-condition
junctions, and coefficient jumps. When using a piecewise constant
impedance approximation, we use $z_{s,h}$ in place of $z_s$ in
the impedance rows.
For the crack, when the data have specified values at the selected
nodes, the equations evaluated at those nodes are
\begin{equation}
 \begin{aligned}
 &U_N^{s,+}-U_N^{s,-}=0,\quad
 S(NU_N^{s,+}-NU_N^{s,-})=0
 &&\text{on }\Gamma_0,\\
 &u_{\Sigma,N}^{s,-}=f_1^{(P)},\quad
 q_{\Delta,N}^{s,-}=f_2^{(P)},\quad
 SNU_N^{s,+}+SBU_N^{s,+}=g_I
 &&\text{on }\Gamma.
 \end{aligned}
 \label{MFS crack collocation equations}
\end{equation}
There are four scalar equations per node on $\Gamma_0$ and four
per node on $\Gamma$, for the four families of MFS coefficients.
The continuous residual minimization for the crack is given in
Corollary~\ref{thm:C added unconditional MFS}.
Minimizing the continuous residual in \eqref{eq:stateLS} gives
the linear system
\begin{equation}
 \sum_{B=L,R}\sum_{m=1}^N c_{B,m}
  (\widehat\psi_{B,m},\widehat\psi_{A,n})_{\widehat{\mathbb Y}_{\mathfrak p}}
   =(\widehat F,\widehat\psi_{A,n})_{\widehat{\mathbb Y}_{\mathfrak p}},
 \qquad A=L,R,\quad 1\le n\le N,
\end{equation}
where the inner product is linear in its first argument.
The coefficient matrix is positive definite by the linear
independence proved in
Theorem~\ref{thm:MFS compatible PIM approximation}.
For the crack, the same construction uses the boundary images
and the data space in
Corollary~\ref{thm:C added unconditional MFS}. For sampled least squares on an obstacle, Corollary~\ref{cor:sampling} gives a sufficient condition
for convergence in the continuous residual norm.

Let $R_N(c)$ denote the residual norm for the MFS field with
coefficients $c$. For the obstacle, $R_N(c)^2$ is the expression
in \eqref{eq:stateLS}. For the crack, $R_N(c)$ is the residual
norm on the right of \eqref{C added residual field estimate}.

For $\alpha_N\ge0$, let $c^N$ minimize
$R_N(c)^2+\alpha_N\|c\|_2^2$. For any coefficient vector
$\widetilde c^{\,N}$ for the same set of MFS sources, minimality gives $ 
 R_N(c^N)^2
 \le R_N(\widetilde c^{\,N})^2+\alpha_N\|\widetilde c^{\,N}\|_2^2$. 
Thus $R_N(c^N)\to0$ if there exists a sequence $(\widetilde c^{\,N})$
with $R_N(\widetilde c^{\,N})\to0$ and
\begin{equation}
 \alpha_N\|\widetilde c^{\,N}\|_2^2\longrightarrow0.
 \label{add:MFS regularization consistency}
\end{equation}

\subsection{Local Green identities at crack tips}
\label{sec:MFS local Green rows}

We use the MFS pairs in \eqref{MFS crack approximations}.
Applying Green's identity near a crack tip and substituting the
prescribed data in \eqref{C normalized conditions} gives linear
equations for the MFS coefficients. In
Proposition~\ref{prop:C bounded local Green rows}, we average these
equations over the radius and add their squared residuals to the
square of the boundary residual norm in
\eqref{C added residual field estimate}.

Fix a tip $p$ and a sufficiently small ball $B_{\rho_+}(p)$ inside
$B_R$ that meets only the incident portions of $\Gamma$ and $\Gamma_0$.
Use a continuous determination of the polar angle $\theta$ on the
locally slit disk, with no cut across $\Gamma_0$. Put $r=|x-p|$ and
\begin{equation}
 w_A(x)=a_A J_\kappa(\gamma_A r)\cos(\kappa\theta),
 \qquad A=L,R,\quad \kappa\ge0,
 \label{C Green Bessel test}
\end{equation}
where $a_A$ are fixed constants, including any normalization.
Let $W^\pm$ be the restrictions of $W=(w_L,w_R)^T$ to the two local
regions. The Bessel equation gives $(\Delta+\gamma_A^2)w_A=0$ in
each. For $\kappa>0$, $W=O(r^\kappa)$ and $\nabla W=O(r^{\kappa-1})$, whereas for $\kappa=0$, $W=(a_L,a_R)^T+O(r^2)$ and $\nabla W=O(r)$
\cite[Sections 10.2 and 10.7]{RefDLMF}. Thus $W$ has finite energy
on each side, and its value and common-normal derivative agree
across $\Gamma_0$ away from $p$.

The straight slit motivates the choice of orders. In the principal
Laplace problem take $\theta=0$ on the impedance face and $\theta=2\pi$
on the conducting face. The Robin terms on the impedance face are of
lower order under dilation. The sum $v_L+v_R$ has a Neumann condition
at $0$ and a Dirichlet condition at $2\pi$, whereas the weighted difference $\gamma_L^{-1}v_L-\gamma_R^{-1}v_R$ has Neumann conditions at both ends.
For the angular factor $\cos(\kappa\theta)$ these give, respectively,
$\cos(2\pi\kappa)=0$ and $\sin(2\pi\kappa)=0$.
This motivates the orders $1/4,3/4$ and $0,1/2$, respectively. The
identity below uses the actual geometry and the separate wave number
in each channel and it requires no singular expansion of the solution.

For $0<\rho<\rho_+$ write $C_\rho^\sigma=\partial B_\rho(p)\cap
\Omega_\sigma$, $\Gamma_\rho=\Gamma\cap B_\rho(p)$ and
$\Gamma_{0,\rho}=\Gamma_0\cap B_\rho(p)$. For a trial pair $V$ let
$q^\pm=SNV^\pm$, $Q^\pm=SNW^\pm$, and let $Q$ denote the common
trace of $Q^\pm$ on $\Gamma_0$. On $\Gamma_0$, write $[q]=q^+-q^-$ and $[V]=V^+-V^-$. Define the circular term bilinearly by
\begin{equation}
 \mathcal C_\rho(V,W)=\sum_{\sigma=\pm}\int_{C_\rho^\sigma}
 \big(W^\sigma\cdot S\partial_r V^\sigma
      -V^\sigma\cdot S\partial_r W^\sigma\big)\,ds.
 \label{C Green circle}
\end{equation}
The radial normal is outward on both circular pieces. On the inner
boundary of $\Omega_+$ the outward normal is $-\hat n$, on
$\partial D$ for $\Omega_-$ it is $\hat n$. Summing the second
Green identities on the two local regions gives the circular term
plus the face and interface contributions
\begin{equation}
 \begin{aligned}
 &\int_{\Gamma_\rho}
 (W^-\cdot q^--V^-\cdot Q^--W^+\cdot q^++V^+\cdot Q^+)\,ds+\int_{\Gamma_{0,\rho}}(-[q]\cdot W+[V]\cdot Q)\,ds.
 \end{aligned}
 \label{C Green patch boundary}
\end{equation}
The sum of \eqref{C Green circle} and \eqref{C Green patch boundary}
is zero. This applies directly to finite MFS pairs by first
removing $B_\varepsilon(p)$ and then letting $\varepsilon\downarrow0$.
The inner-circle terms tend to zero by the bounds on $W$ and the
smoothness of each trial field up to $p$ on its own side. The bilinear
identity uses the same complex wave number for field and test in each
component.

For the exact scattered field $U^s$, the matching conditions in
\eqref{C normalized conditions} make the interface integral in
\eqref{C Green patch boundary} vanish. Substituting the prescribed
boundary data on $\Gamma$ into the remaining integrals gives
$\mathcal G_\rho^W(U^s)=d_\rho^W$, where
\begin{equation}
 \begin{aligned}
 \mathcal G_\rho^W(V)={}&\mathcal C_\rho(V,W)
  +\int_{\Gamma_\rho}\big((SBV^+)\cdot W^++V^+\cdot Q^+\big)\,ds+\tfrac12\int_{\Gamma_\rho}
       (q_\Sigma^-w_\Sigma^- - v_\Delta^-Q_\Delta^-)\,ds,\\
 d_\rho^W={}&\int_{\Gamma_\rho}\big(g_I\cdot W^+
       -\tfrac12 f_2^{(P)} w_\Delta^-+\tfrac12 f_1^{(P)}Q_\Sigma^-\big)\,ds.
 \end{aligned}
 \label{C Green sharp row}
\end{equation}
The flux $q_\Sigma^-$ is not prescribed on the conducting face, so
it remains in the row unless $w_\Sigma^-=0$ there. For finite MFS
fields and physical data, subtracting the full Green identity gives
\begin{equation}
 \begin{aligned}
 \mathcal G_\rho^W(V)-d_\rho^W
 ={}&\int_{\Gamma_{0,\rho}}([q]\cdot W-[V]\cdot Q)\,ds+\int_{\Gamma_\rho}(q^++SBV^+-g_I)\cdot W^+\,ds\\
 &+\tfrac12\int_{\Gamma_\rho}\big(-(q_\Delta^--f_2^{(P)})w_\Delta^-
                  +(v_\Sigma^--f_1^{(P)})Q_\Sigma^-\big)\,ds.
 \end{aligned}
 \label{C Green residual identity}
\end{equation}
Equation~\eqref{C Green residual identity} expresses
$\mathcal G_\rho^W(V)-d_\rho^W$ as weighted integrals of the jumps
on $\Gamma_{0,\rho}$ and of the errors in the face conditions
\eqref{C normalized conditions} on $\Gamma_\rho$.
Proposition~\ref{prop:C bounded local Green rows} shows that
the average of this residual over $\rho$ is well defined for
the weak solution and vanishes there.

\begin{proposition}
\label{prop:C bounded local Green rows}
Let $\chi$ be a smooth nonincreasing cutoff in the radial variable,
equal to one near $0$ and zero near and beyond $\rho_+$.
For the test field $W$ in \eqref{C Green Bessel test}, assume
$a_L+a_R=0$ when $\kappa=0$. Write
$e(V)=\mathcal B_{C,z_s}^{\mathrm{comp}}V-F_C^{\mathrm{comp}}$.
There is a bounded linear functional $L_{\chi,W}$ on
$\mathbb Y_C^{\mathrm{comp}}$ such that, for every MFS pair $V$,
\[
 \int_0^{\rho_+}
 \bigl(\mathcal G_\rho^W(V)-d_\rho^W\bigr)
 \bigl(-\chi'(\rho)\bigr)\,d\rho
 =L_{\chi,W}(e(V)).
\]
For the weak solution $U^s$, the extended average is zero
because $e(U^s)=0$.\\
For a fixed finite family $L_1,\ldots,L_m$ of these functionals,
let $U_N^s$ minimize
\[
 \|e(V)\|_{\mathbb Y_C^{\mathrm{comp}}}^2
 +\sum_{i=1}^m|L_i(e(V))|^2
\]
over the MFS space $X_N$ in \eqref{MFS crack approximations}.
Then $U_N^s$ satisfies \eqref{C Green quasioptimality} and
converges to $U^s$ in $\mathcal H_C$ as $N\to\infty$.
\end{proposition}
\begin{proof}
Averaging \eqref{C Green residual identity} against $-\chi'(\rho)$
replaces each restriction to $B_\rho(p)$ by multiplication by
$\chi(r)$, since $\int_r^{\rho_+}(-\chi'(\rho))\,d\rho=\chi(r)$.
Define the traces on $\partial D$ by
\begin{equation}
 \varphi^+=\chi W^+,\qquad
 \varphi^-=\chi W^--\tfrac12(1,1)^T
                 \widetilde{(\chi w_\Sigma^-|_\Gamma)},
 \label{C Green compatible test}
\end{equation}
where the tilde denotes extension by zero to $\Gamma_0$.

The traces $\chi W^\pm$ belong to $H^{1/2}(\partial D)$
componentwise. In arclength $s$ from $p$ along $\Gamma$,
$\chi w_\Sigma^-$ is $O(s^\beta)$ and its derivative is
$O(s^{\beta-1})$, where $\beta=\kappa$ if $\kappa>0$ and
$\beta=2$ if $\kappa=0$. In the latter case we use $a_L+a_R=0$.
For pairs of points on opposite sides of $p$, the corresponding
part of the squared $H^{1/2}$ seminorm of the zero extension
is bounded by
\[
 C\int_0^\varepsilon\int_0^\varepsilon
    \frac{s^{2\beta}}{(s+t)^2}\,dt\,ds
 \le C\int_0^\varepsilon s^{2\beta-1}\,ds<\infty .
\]
For points on the same side, splitting $0<t<s$ at $t=s/2$ gives
the same integrable bound, using the value estimate for $t<s/2$
and the derivative estimate for $s/2<t<s$. Thus the zero
extension belongs to $H^{1/2}(\partial D)$. The traces in
\eqref{C Green compatible test} agree on $\Gamma_0$ and satisfy
$\varphi_L^-+\varphi_R^-=0$ on $\Gamma$. Hence
$\varphi=(\varphi^+,\varphi^-)\in\mathbb T_C$.
For $(j,d,\ell)\in\mathbb Y_C^{\mathrm{comp}}$, set
\begin{equation}
 L_{\chi,W}(j,d,\ell)=-\ell(\varphi)
        +\tfrac12\int_\Gamma\chi d\,Q_\Sigma^-\,ds
        -\int_{\Gamma_0}\chi j\cdot Q\,ds.
 \label{C Green compatible functional}
\end{equation}
The traces $\chi Q^\pm$ belong to $L^q$ on their respective arcs
for some $q>1$, by the bounds on $\nabla W$. The two integrals
are bounded by H\"older's inequality and the embedding
$H^{1/2}\hookrightarrow L^{q/(q-1)}$ on these arcs. The first
term is bounded by $\|\ell\|_{\mathbb T_C'}\|\varphi\|_{\mathbb T_C}$.

For $e(V)=(j,d,\ell)$, the terms involving the normal traces
and the impedance condition in \eqref{C Green residual identity},
after averaging, give $-\ell(\varphi)$ by
\eqref{C added global natural functional} and
\eqref{C added physical functional}. The terms containing
$v_\Sigma^--f_1^{(P)}$ and $[V]$ give the two integrals in
\eqref{C Green compatible functional}, respectively. Thus the
average equals $L_{\chi,W}(e(V))$. Boundedness gives the extension
to the weak solution, for which $e(U^s)=0$.
Write $Le=(L_1(e),\ldots,L_m(e))$ for the finite family in the
proposition. For $e\in\mathbb Y_C^{\mathrm{comp}}$, we have
\begin{equation}
 \|e\|_{\mathbb Y_C^{\mathrm{comp}}}
 \le \bigl(\|e\|_{\mathbb Y_C^{\mathrm{comp}}}^2+\|Le\|_2^2\bigr)^{1/2}
 \le (1+\|L\|^2)^{1/2}\|e\|_{\mathbb Y_C^{\mathrm{comp}}}.
 \label{C Green norm equivalence}
\end{equation}
The bounded isomorphism in
Proposition~\ref{thm:C added general boundary stability} gives
uniqueness of the minimizer and controls the field error by
$\|e(U_N^s)\|_{\mathbb Y_C^{\mathrm{comp}}}$. Comparing the
minimum with any $V\in X_N$ and using
\eqref{C Green norm equivalence} gives
\begin{equation}
 \|U^s-U_N^s\|_{\mathcal H_C}
 \le C(1+\|L\|^2)^{1/2}
       \inf_{V\in X_N}\|U^s-V\|_{\mathcal H_C}.
 \label{C Green quasioptimality}
\end{equation}
Density of the MFS spaces gives convergence.
\end{proof}

\begin{remark}
\label{rem:C Green sampling scope}
In Section~\ref{sec:numerics arc forward} we use the averaged rows of
Proposition~\ref{prop:C bounded local Green rows}, evaluated as
integrals over $\Gamma$ and $\Gamma_0$ by
\eqref{C Green residual identity}.
For the discrete least-squares problem, $D_Nr$ contains the
differences between the left- and right-hand sides of
\eqref{C normalized conditions} evaluated at points on $\Gamma$
and $\Gamma_0$. If Green rows are included, the vector also
contains the averages $L_i(e(V))$, with the integrals
evaluated numerically. The entries are scaled according to the
weights used in the fit. A sufficient condition
for convergence is
\begin{equation}
 c\|r\|_{\mathbb Y_C^{\mathrm{comp}}}
 \le \|D_Nr\|_2
 \le C\|r\|_{\mathbb Y_C^{\mathrm{comp}}},
 \qquad
 r\in\operatorname{span}\{F_C^{\mathrm{comp}}\}
      +\mathcal B_{C,z_s}^{\mathrm{comp}}X_N,
 \label{C Green discrete sufficient stability}
\end{equation}
with $c,C>0$ independent of $N$. Under
\eqref{C Green discrete sufficient stability}, minimizing
$\|D_Ne(V)\|_2^2$ over $X_N$ gives convergence in $\mathcal H_C$
by the comparison argument in Proposition~\ref{prop:C bounded local Green rows}.
With a coefficient penalty, the comparison uses approximating
coefficients satisfying \eqref{add:MFS regularization consistency}.
\end{remark}

\raggedbottom
\begingroup
\setlength{\intextsep}{7pt plus 2pt minus 2pt}

\pagebreak
\ \\
\section{Numerical examples}
\label{sec:numerical examples}

\emph{Common computational setup.} We set $k=3+0.2i$ and $\beta=0.05$ and use three incident fields $U_j^i=(e^{i\gamma_L x\cdot\widehat d_j},0)$, with directions $20^\circ$, $140^\circ$ and $260^\circ$. We observe the two scattered components on circles of radii $1.20R$ and $1.60R$, where $R=1$. We use each circle separately: 192 equiangular receivers for the fit and a second grid to check the predicted field. A separate boundary
element computation gives the synthetic data. For the noisy tests
$\|d_j^\delta-d_j\|_2=\delta\|d_j\|_2$ with $\delta=0.02$.

On the reference Pac--Man and on the prescribed crack, $\xi$ denotes
normalized arclength. In the Pac--Man shape reconstructions we keep
$\xi$ fixed as a material coordinate: a point retains its fractional
position along the corresponding straight side or circular arc.
The smooth reference law is
\begin{equation}
 Z_0(\xi)=1.8+0.55\cos\bigl(2\pi(\xi-0.40)\bigr)
                        +0.10\sin(4\pi\xi).
 \label{eq:numerics smooth law}
\end{equation}
For each trial parameter $p$, let $A(p)$ and $b_j(p)$
be the weighted boundary matrix and incident right-hand side
obtained using Section~\ref{sec:numerics}, with column scaling
applied to $A(p)$ and the corresponding receiver matrix $C(p)$.
The boundary solve, data prediction and inverse objective are
\begin{equation}
\begin{aligned}
 (A(p)^*A(p)+\eta I)c_j(p)&=A(p)^*b_j(p),\quad
 F_j(p)&=C(p)c_j(p),\quad
 \mathcal J(p)&=\tfrac12\sum_j w_j\|F_j(p)-d_j^\delta\|_2^2+\alpha P(p).
\end{aligned}
\label{eq:numerics forward inverse steps}
\end{equation}
The $w_j$ are fixed data weights for relative least squares, and $P$
is specified below. In the crack tests with local Green identities, the boundary matrix
$A(p)$ also contains the averaged Green rows described in
Section~\ref{sec:numerics arc forward}. The boundary residual is evaluated for the total field, and $F_j$ is the predicted scattered field at the receivers. For the forward tests we compare $\|F_j-d_j\|_2/\|d_j\|_2$ on both grids,
taking the maximum over incidences and grids at the stated radius.

For the mixed obstacle we differentiate the first equation in
\eqref{eq:numerics forward inverse steps} on a fixed nodal layout.
For a real parameter direction and fixed $\eta>0$, this gives
\begin{equation}
\begin{aligned}
 (A^*A+\eta I)c_j'&=A^*(b_j'-A'c_j)+(A')^*(b_j-Ac_j),\qquad
 F_j'&=C'c_j+Cc_j'.
\end{aligned}
 \label{eq:movingmatrix}
\end{equation}
The derivatives account for moving nodes and poles, row weights
and column scalings. The same formula holds for $\eta=0$ under
local full column rank. The state factorization is reused.

We verified \eqref{eq:movingmatrix} by central differences
on fixed nodal layouts, with $\eta=10^{-11}$ and step sizes
between $10^{-3}$ and $10^{-7}$. The relative difference
did not exceed $2.78\times10^{-5}$.

For fixed-layout differentiation and line searches with a fixed
source family, smooth transport maintains positive boundary
clearance. After source enrichment, the objective at both
the current and trial parameters is recomputed before step acceptance.

\subsection{Direct problem: mixed obstacles}
\label{sec:numerics mixed}

\emph{Where to put the sources.}
The obstacle is the sector $0<r<0.92R$, $\pi/4<\theta<7\pi/4$.
We test a smooth coating and its perturbation by a step function.
The conducting and impedance parts are marked in
Figure~\ref{fig:numerics mixed setup}.
Here $\xi=0$ is the notch vertex and arclength first follows the upper
straight edge. The impedance intervals are $(0.04,0.24)$, $(0.36,0.56)$
and $(0.69,0.93)$. The discontinuous law, restricted to these intervals, is
\begin{equation}
 Z_1^{P}(\xi)=Z_0(\xi)+\sum_{j=1}^3 a_j
        \bigl(\mathbf1_{(l_j,r_j)}(\xi)-(r_j-l_j)\bigr),
 \label{eq:numerics pacman law}
\end{equation}
with $(l_j,r_j,a_j)=(0.095,0.30,0.42)$, $(0.46,0.62,-0.44)$ and
$(0.79,0.965,0.46)$. Each channel uses $288$ poles in the fixed-budget source comparison.

\begin{figure}[H]
 \centering
 \includegraphics[width=\linewidth]{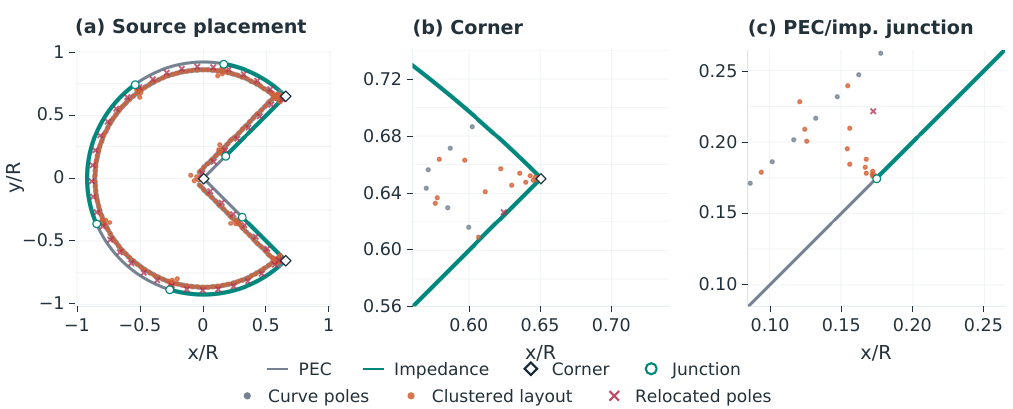}
 \caption{Pac-Man obstacle: source layouts used in the computation.
 The enlargements show the changes near a corner and a
 PEC/impedance junction.}
 \label{fig:numerics mixed setup}
\end{figure}

Pole clustering is motivated by the principal singularity
exponents $1/2$ at smooth PEC--impedance junctions
(for $u_\Sigma$) and $2/3$ at $3\pi/2$ exterior Neumann corners.

We compare three layouts with fixed pole counts and boundary weights.
In the first, all poles lie on an interior curve. In the second, half
the poles are clustered near corners and PEC--impedance junctions $a$
at distances $|y_{a,m}-a|=d_a q_a^m$, with $0<q_a<1$.
For $Z_1^P$, clustering reduces the maximum relative receiver discrepancy
from $1.0170\%$ to $0.1029\%$ at $1.20R$.
The final layout $B^*$ moves some of the remaining curve poles closer
to the boundary without using the coating-jump locations. It gives
discrepancies of $0.1020\%$ at $1.20R$ and $0.0999\%$ at $1.60R$.

We also replaced $Z_1^P$ by its averages on $8$, $16$, $32$ and $64$
equal arclength cells of the impedance arcs, with the layout $B^*$
unchanged. Relative to the MFS field for $Z_1^P$, the receiver error
at $1.20R$ was $1.97\%$, $0.58\%$, $0.057\%$ and $0.025\%$.The rapid decrease in the receiver error illustrates the effectiveness of cell averaging in the setting of Theorem~\ref{thm:BV combined MFS error}. Two of the three jumps lie on cell edges for $32$ and $64$ cells. With $32$ and $64$ cells, the relative receiver discrepancies from the BEM reference are $0.118\%$ and $0.104\%$, respectively, showing that cell averaging preserves the accuracy of the predicted fields at these resolutions.

\emph{Selecting the sources from the residual.}
Following Section~\ref{sec:adaptive-poles}, we start with
$24$ interior-curve poles and successively add common source
locations for all three incidences, with separate channel coefficients.
Let $E_N$ be the weighted residual matrix with normalized
right-hand sides, $Q_N$ an orthonormal basis matrix for the
current boundary columns, and $B_y$ the two candidate columns.
We select
\begin{equation}
 C_N(y)=(I-Q_NQ_N^*)B_y,\qquad
 y_{N+1}\in\arg\max_y
       \|P_{\operatorname{ran}C_N(y)}E_N\|_F^2.
 \label{eq:numerics adaptive source choice}
\end{equation}
Here $P_{\operatorname{ran}C_N(y)}$ is the orthogonal projection onto
the new column directions. For a matrix $M$ with columns $M_j$, we write
$\|M\|_F^2=\sum_j\|M_j\|_2^2$. If $Q_N$ spans the full current
column space and the refit is exact and unpenalized, the score
in \eqref{eq:numerics adaptive source choice} equals the decrease
in the squared sampled residual. Figure~\ref{fig:adaptive pole layouts} shows the resulting locations.

\begin{figure}[htbp]
 \centering
 \includegraphics[width=0.95\linewidth]{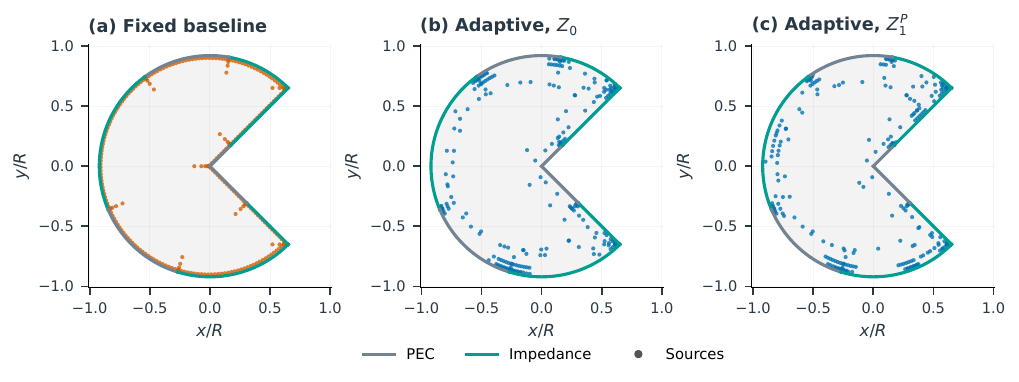}
 \caption{Source selection on the mixed Pac-Man obstacle at $N=288$.
 Left: the fixed layout. Middle and right: the selected layouts for
 the smooth and discontinuous coatings. The search uses the known
 geometry and partition, without the coating-jump positions.}
 \label{fig:adaptive pole layouts}
\end{figure}

The candidate pool and fitting grids use the known corners and
PEC--impedance junctions, without the coating-jump locations. We require
a boundary clearance of at least twice the local fitting-grid spacing
and use zero-ridge SVD with a relative cutoff of $10^{-12}$.

Using $96$--$288$ poles per channel, we compare adaptive
and fixed source layouts, including a closer interior curve
with $72$ clustered poles per channel.
At $N=288$, the maximum relative error with respect to
the BEM reference over both receiver circles decreases from
$1.767\%$ to $0.411\%$ for $Z_0$ and from $1.899\%$ to $0.444\%$
for $Z_1^P$. The boundary residuals on the independent grid
also decrease (Figure~\ref{fig:adaptive forward errors}).

\begin{figure}[!htb]
 \centering
 \includegraphics[width=0.8\linewidth]{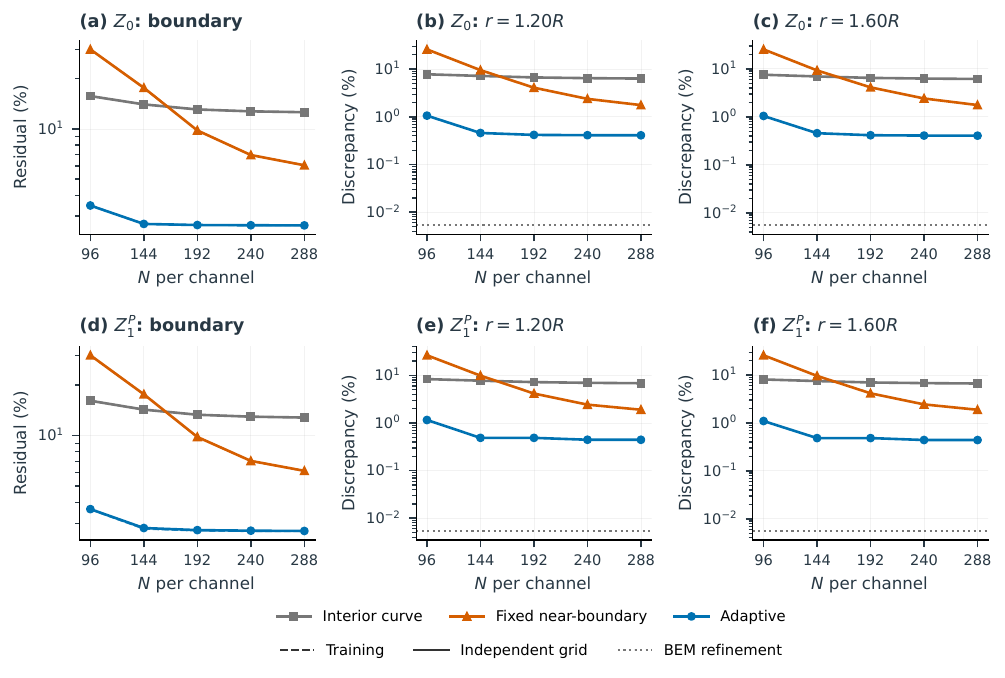}
 \caption{Comparison at equal numbers of sources. Left: training
 (dashed) and independent-grid (solid) boundary residuals. Middle
 and right: receiver discrepancies at the two radii. The grey reference line indicates the change between the last two BEM refinements.}
 \label{fig:adaptive forward errors}
\end{figure}
\FloatBarrier

\subsection{Direct problem: open crack}
\label{sec:numerics arc forward}

Let $\tau=(\cos\theta,\sin\theta)$ and let $\tau^\perp$ be its
counterclockwise rotation by $\pi/2$. We consider the open arc
\begin{equation}
 x(t)=x_0+\ell t\,\tau+h(1-t^2)\tau^\perp,\qquad -1<t<1.
 \label{eq:numerics parabolic arc}
\end{equation}
Its endpoints are $x_0\pm\ell\tau$. Hence $x_0$ is the midpoint
of the chord, $2\ell$ is its length, and $h$ is the signed distance
from the chord to the vertex $x(0)$.
For the target arc we take $x_0/R=(0.06,-0.08)$,
$\ell/R=0.53$, $\theta=25^\circ$ and $h/R=0.13$.
Let $\xi$ denote normalized arclength measured from the $t=-1$ tip.
We test the smooth law $Z_0$ in \eqref{eq:numerics smooth law}
and the discontinuous law
\begin{equation}
 Z_1(\xi)=Z_0(\xi)+0.42\bigl(\mathbf1_{(0.31,0.69)}(\xi)-0.38\bigr).
 \label{eq:numerics arc law}
\end{equation}
Use PEC on the minus face and impedance on the plus face.
Figure~\ref{fig:numerics arc setup} shows the two pole families.
For the exterior field put the poles inside the completion and for
the interior field put them outside. On the artificial arc impose
$[U]=[q]=0$, with the same normal for the two fluxes. On the
physical arc impose the two face conditions. Near the tips the
quadrature weights for flux rows carry an additional factor
proportional to distance to the tip raised to $3/4$.

\begin{figure}[htbp]
 \centering
 \includegraphics[width=0.81\linewidth]{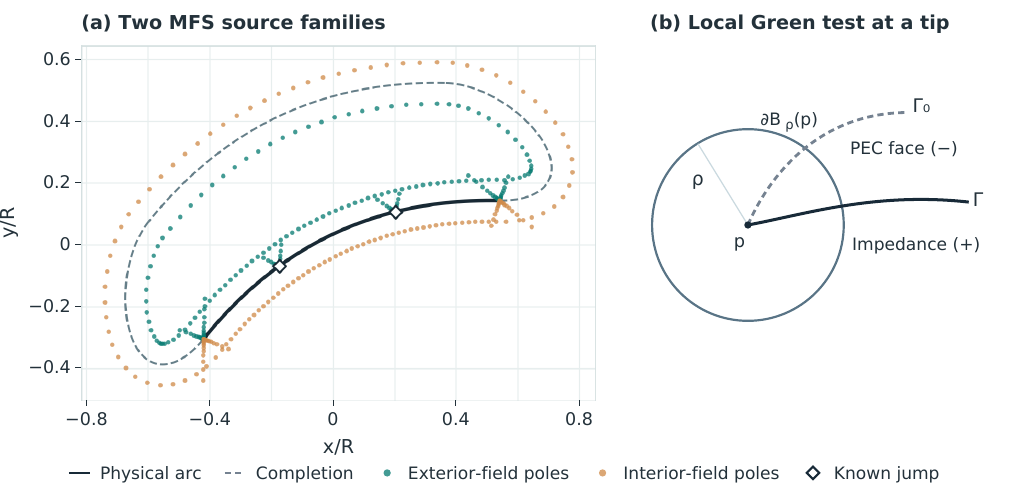}
 \caption{The two-domain representation. Left: computed pole layout
 for the discontinuous coating. Right: schematic enlargement of the
 tip neighborhood used for the local Green equations.}
 \label{fig:numerics arc setup}
\end{figure}

\emph{Effect of the local Green identities.}
At each tip we add to the least squares system four averaged Green
rows of Proposition~\ref{prop:C bounded local Green rows}, with unit
weight. The tests are \eqref{C Green Bessel test} with orders
$1/4,3/4$ for the sum and $0,1/2$ for the weighted difference. The
cutoff $\chi$ equals one for $r\le\rho_+/4$ and zero for
$r\ge\rho_+$, with $\rho_+=0.10R$. By
\eqref{C Green residual identity}, each row is an integral over
$\Gamma$ and $\Gamma_0$ of the boundary residuals with weight $\chi$.
Each row is normalized to unit Euclidean norm. Both systems use the
same poles, collocation rows, column scaling and ridge parameter.

For completion height $H=0.21R$, adding the Green rows reduces the
maximum relative discrepancy from the BEM reference at $1.60R$
from $0.0771\%$ to $0.0065\%$ for $Z_0$ and from $0.0761\%$
to $0.0064\%$ for $Z_1$. For $H=0.14R$ the reduction is from
$0.711\%$ to $0.0068\%$ for $Z_0$ and from $0.191\%$ to $0.0062\%$
for $Z_1$. With Green rows, the receiver fields for $H/R=0.14$ and
$0.21$ differ by at most $0.0033\%$. Across both completions and
receiver circles, the discrepancies from BEM are at most $0.0068\%$
for $Z_0$ and $0.0064\%$ for $Z_1$.

\subsection{Inverse problem: mixed Pac-Man obstacle}
\label{sec:numerics mixed inverse}

\emph{Known shape and partition, unknown impedance.}
The solver is given the geometry and the PEC/impedance partition. The
impedance arcs are divided into $32$ cells in total and
$p=z=(z_{a,m})$ are the cell values, initialized at $1.6$. The jump
locations of the coating are unknown. In
\eqref{eq:numerics forward inverse steps} we take
\begin{equation}
 P(z)=\sum_a\sum_m |z_{a,m+1}-z_{a,m}|,
\label{eq:numerics cell penalties}
\end{equation}
the total variation of the cell function on each impedance arc. Thus
$\mathcal J$ is the sampled form of the discrete functional in
Theorem~\ref{thm:Gamma}. We differentiate the boundary solve by
\eqref{eq:movingmatrix} to obtain $DF_j(z)$ for the coefficient updates.
We also evaluated the gradient of the data term by \eqref{eq:gradient}.
The adjoint field is the complex conjugate of the total field generated
by point sources at the receivers, with the conjugate weighted residuals
as amplitudes, and is computed with the same boundary matrix. At the
constant initial impedance the two gradients differ by $0.05\%$ in the
Euclidean norm. At the final iterate the gradient is $400$ times smaller
and the absolute difference $5$ times smaller, so the relative
difference is $3.9\%$. It is concentrated in the cells adjacent to the
jumps of the recovered impedance and decreases to $3.2\%$ with $384$
poles per channel.

For $Z_1^P$ at $1.60R$ we used $\alpha=10^{-6}$ for clean data and
$\alpha=4\times10^{-6}$ for $2\%$ noise. The relative $L^2$ errors in
$z$ were $2.70\%$ and $3.10\%$, and the relative errors on the
independent clean receivers were $0.10\%$ and $0.16\%$
(Figure~\ref{fig:numerics mixed profiles}). The cell averages of
$Z_1^P$ in Lemma~\ref{lem:BV cell averages} have relative $L^2$ error
$2.06\%$, which is the smallest possible error on these cells. The
distances of the two reconstructions from the cell averages are
therefore $1.7\%$ and $2.3\%$.
\begin{figure}[H]
 \centering
 \includegraphics[width=0.7\linewidth]{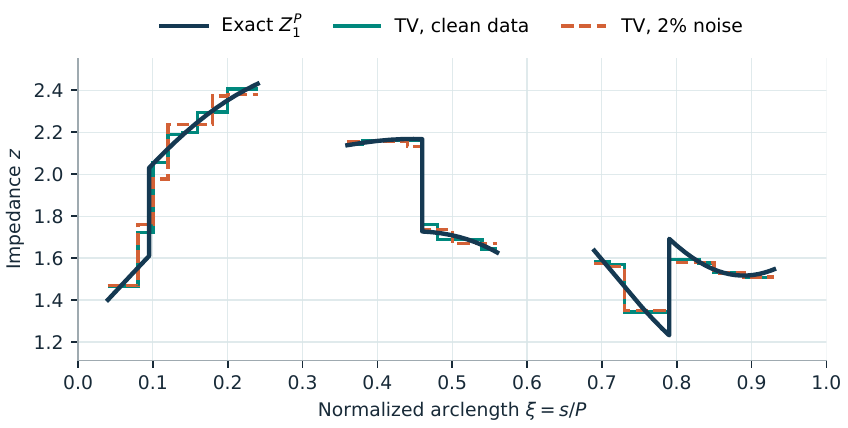}
 \caption{Pac-Man with known shape and partition. The exact law $Z_1^P$
 and the impedance recovered on $32$ cells with the total variation
 penalty, from clean data and from data with $2\%$ noise at $1.60R$.}
 \label{fig:numerics mixed profiles}
\end{figure}

\emph{Recovery of the obstacle with prescribed boundary conditions.}
In polar coordinates let
\begin{equation}
 D(a,\vartheta)=\{(r,\theta):0<r<a,\ \vartheta<\theta<2\pi-\vartheta\}.
 \label{eq:numerics pacman shapes}
\end{equation}
The aperture of the notch is $2\vartheta$. The impedance law and the
six PEC--impedance junctions are prescribed in the material coordinate
$\xi$. Thus they move with the trial boundary. For each trial obstacle
we solve the mixed problem by MFS and fit the predicted fields at the
fixed receivers by \eqref{eq:numerics forward inverse steps}, with $P=0$
(Remark~\ref{rem:prescribed-zeta}).
The numerical reconstructions are obtained by local
minimization using three incident fields.

We first recover $(a,\vartheta)$ for the target $(0.92R,45^\circ)$.
With $2\%$ noise the Hausdorff error was below $5\times10^{-4}R$ in
both realizations for $Z_1^P$ at $1.60R$ and for $Z_0$ at $1.20R$.
For $Z_1^P$, the six starts spanning $0.75\le a/R\le1.05$ and
$30^\circ\le\vartheta\le60^\circ$ gave, for each data set, estimates
differing by less than $5\times10^{-6}R$ in radius and $0.0006^\circ$
in half-aperture. In a separate comparison for $Z_1^P$ at $1.60R$,
the derivative-based and derivative-free fits gave Hausdorff errors of
$5.02\times10^{-4}R$ and $4.98\times10^{-4}R$, respectively, at $2\%$ noise.

We next take $D_p=(c_1,c_2)+Q_\varphi D(a,\vartheta)$, where $Q_\varphi$
denotes rotation through $\varphi$, and recover all five parameters from
new data for $Z_1^P$ at $1.60R$. The target and initial values of
$(a/R,\vartheta,c_1/R,c_2/R,\varphi)$ were, respectively,
$(0.92,45^\circ,0.07,-0.05,12^\circ)$ and $(0.85,40^\circ,0,0,0^\circ)$.
At $2\%$ noise the recovered rotations were $12.028^\circ$ and
$12.003^\circ$. The corresponding Hausdorff errors were
$8.71\times10^{-4}R$ and $4.99\times10^{-4}R$. The maximum relative
field errors on the shifted, noise-free receiver grid were $0.105\%$
and $0.149\%$. Figure~\ref{fig:pacman-pose} shows the first realization.

\begin{figure}[htbp]
 \centering
 \includegraphics[width=0.93\linewidth]{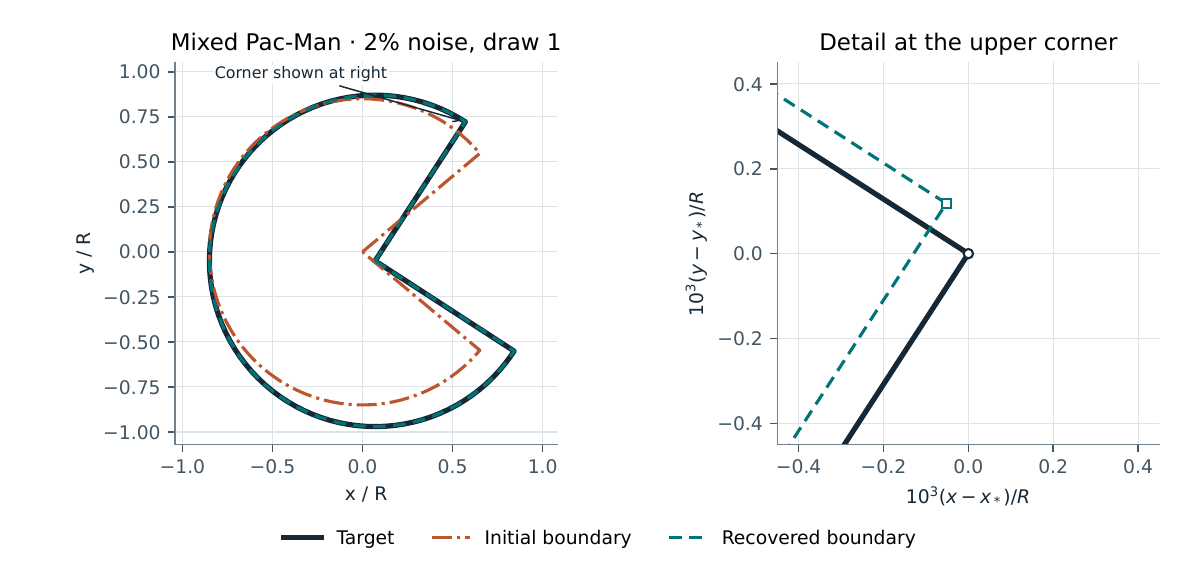}
 \caption{Reconstruction of a translated and rotated mixed obstacle
 at $2\%$ noise, first realization. Left: target, initial and recovered
 boundaries. Right: detail at the upper corner of the target, with
 displacements shown in units of $10^{-3}R$.}
 \label{fig:pacman-pose}
\end{figure}

\emph{Recovery of the partition on a known obstacle.}
Here the geometry and the impedance law are prescribed. For each
admissible number of junctions we fit their ordered positions by
\eqref{eq:numerics forward inverse steps} and compare the objective
values with a penalty on the number of junctions.

Both derivative-based and derivative-free solvers
identified the six junctions. For $Z_0$ at $1.20R$,
the respective localization errors were $0.033\%$
and $3.319\%$ of the perimeter, while for $Z_1^P$
at $1.60R$ they were $0.012\%$ and $3.242\%$.
With a single incident field, for each of the three directions, the
derivative-based fit again selected six junctions, for clean data and
for both noise realizations. At $2\%$ noise the localization errors
were at most $0.56\%$ of the perimeter
(cf.\ Corollary~\ref{inv:oneincidence}).

\subsection{Inverse problem: recovery of a radial boundary}
\label{sec:numerics radial boundary}
We prescribe $z_s(\theta)=Z_0(\theta/(2\pi))$ on the polar intervals
$(0,\pi/3)$, $(2\pi/3,\pi)$ and $(4\pi/3,5\pi/3)$ and the PEC
condition on the remaining arcs. The target is
$\rho^\dagger(\theta)/R=0.76+0.10\cos(3\theta+0.4)+0.04\sin(2\theta-0.2)$.
Starting from the circle $\rho=0.75R$, we fit $32$ radii at equally
spaced angles and interpolate linearly in angle, with
$0.50R\le\rho\le0.98R$ and $\TV(\rho')\le20R$. This is the class
$\mathcal A_{{\rm rad},h}$ of Section~\ref{sec:radial-boundary}. We
use the sources \eqref{eq:radial-sources}, $96$ on the circle of
radius $0.46R$ and $96$ at radius $0.85\rho(\theta)$ per channel,
and the functional \eqref{eq:radial-functional} with
$\alpha=10^{-4}$. For the two realizations of $2\%$ noise on each
observation circle, the relative $L^2$ error in $\rho$ was between
$0.86\%$ and $1.05\%$ and the Hausdorff distance between $0.022R$
and $0.025R$ (Figure~\ref{fig:radial-inverse-smooth-square}).
These are local fits to three incident fields.
Theorem~\ref{thm:radial-Gamma} concerns global minimizers for fixed
$\alpha>0$ and holds for these data.

\begin{figure}[htbp]
  \centering
  \includegraphics[width=0.5\linewidth]{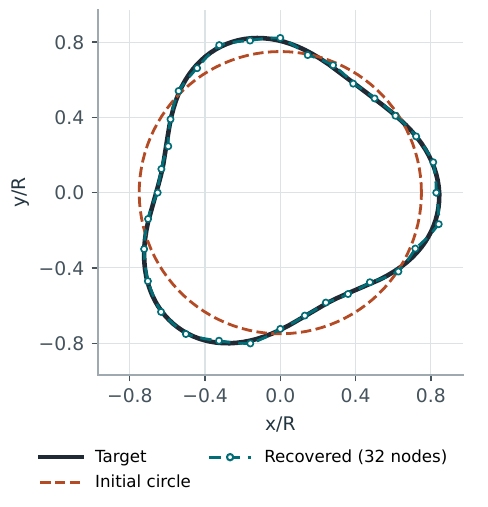}
  \caption{Recovery of the radial boundary from data at $1.20R$ with
  $2\%$ noise and $\alpha=10^{-4}$, with $32$ fitted radii. The target,
  the initial circle and the recovered boundary are shown.}
  \label{fig:radial-inverse-smooth-square}
\end{figure}

\subsection{Inverse problem: open crack}
\label{sec:numerics arc inverse}

\emph{Known coating, unknown arc.}
We prescribe the impedance $Z_0$ in \eqref{eq:numerics smooth law}
on the plus face and the PEC condition on the minus face. We seek
the arc in the family \eqref{eq:numerics parabolic arc}, with
\begin{equation}
 p=(x_0,\ell,\theta,h),\qquad
 |x_{0,1}|,|x_{0,2}|\le0.2R,\quad
 0.40R\le\ell\le0.625R,\quad
 5^\circ\le\theta\le55^\circ,\quad
 |h|\le0.25R .
 \label{eq:numerics arc search}
\end{equation}
The data are the two scattered components on the circle of radius
$1.60R$ for the three incident waves specified above. For each trial
arc we transport the artificial completion and the two sets of MFS
poles with the arc. In each boundary solve, including those for straight segments, we
add the same four averaged Green rows at each tip. We then evaluate
the exterior MFS field at the receivers.

For each data set we choose, among 24 trial segments, the one with
the smallest value of $\mathcal J$, with $P=0$. Starting from this
segment, we minimize $\mathcal J$ by bounded nonlinear least squares,
first with $h=0$ throughout and then with $h$ free. In both fits
the position, chord length and direction are unknown. In coordinates $(u,v)$ along and across the chord, put
$F_p(u,v)=x_0+u\tau+\bigl(v+h(1-u^2/\ell^2)\bigr)\tau^\perp$. The trial
arc is $F_p([-\ell,\ell]\times\{0\})$. Its completion is the image under
$F_p$ of the two semicircles of radius $H$ centred at $(\pm\ell,H)$ and
of the segment $v=2H$ joining them. After a smooth stretching of the
variable $u$ between the tips, all trial configurations are images of
one reference configuration under smooth maps of the plane that depend
continuously on $p$. For the parameters in \eqref{eq:numerics arc search} the completions lie in the disc of radius $1.23R$. Cutting off the generating vector field away from the completions makes these maps equal to the identity near the circle of radius $1.4R$ (cf.\ \cite[Chapter~8]{Hirsch}). The sources are given by formulas that are continuous in $p$, with fixed indices. Thus the geometric hypotheses of Proposition~\ref{prop:arc-family} hold for this family, with the truncation radius $1.4R$ in place of $R$. The proposition provides the continuous residual framework for this reconstruction. The numerical implementation uses sampled residuals, averaged Green rows, a fixed number of sources and local minimization. 

For the two realizations of $2\%$ noise, the recovered values of
$h/R$ were $0.12977$ and $0.12983$, respectively, compared with
the target value $0.13$. The Hausdorff distances between the recovered and target arcs were $7.4\times10^{-4}R$ and $3.4\times10^{-4}R$, compared with $0.087R$ and $0.086R$ for the fitted segments. The relative data residual was $2.00\%$ in both cases, restricting the fit to straight segments gave $18.76\%$. On the shifted receiver grid, comparison with the clean reference fields gave maximum relative errors of $0.108\%$ and $0.102\%$ for the recovered arcs, compared with $20.57\%$ and
$20.61\%$ for the fitted segments. Figure~\ref{fig:numerics arc inverse}
shows the first realization.

\begin{figure}[htbp]
 \centering
 \includegraphics[width=0.5\linewidth]{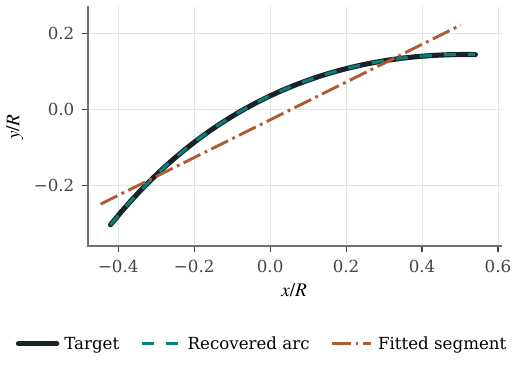}
 \caption{Recovery of the open arc from near-field data at $1.60R$
 with $2\%$ noise. The target, the fitted straight segment and the
 reconstructed arc are shown for the same data and initial segment.}
 \label{fig:numerics arc inverse}
\end{figure}

\endgroup
\flushbottom

\end{document}